\documentclass[english]{amsart}
\usepackage{a4wide}

\newtheorem{theorem}{Theorem}[section]
\newtheorem{lemma}[theorem]{Lemma}

\newtheorem{proposition}[theorem]{Proposition}
\newtheorem{corollary}[theorem]{Corollary}

\theoremstyle{definition}
\newtheorem{definition}[theorem]{Definition}

\theoremstyle{remark}
\newtheorem*{remark}{Remark}

\numberwithin{equation}{section}

\usepackage{graphicx}

\usepackage[fixlanguage]{babelbib}
\selectbiblanguage{english}

\usepackage[shortlabels]{enumitem}

\usepackage{amsfonts,amssymb,amsbsy,amsmath,mathrsfs,amsthm}
\usepackage{bbm}
\usepackage{commath}

\usepackage{hyperref}
\usepackage{url}

\hypersetup{pdfpagemode=UseNone, pdfstartview=FitH,
  colorlinks=true,urlcolor=red,linkcolor=blue,citecolor=black,
  pdftitle={Default Title, Modify},pdfauthor={Your Name},
  pdfkeywords={Modify keywords}}

\RequirePackage{babel}

\newcommand{\dx}{\, d x}

\newcommand{\dt}{\, d t}

\newcommand{\dxi}{\, d \xi}
\newcommand{\dtau}{\, d \tau}

\newcommand{\R}{\mathbb{R}}
\newcommand{\Rn}{\mathbb{R}^{n+1}}
\newcommand{\N}{\mathbb{N}}
\newcommand{\Z}{\mathbb{Z}}

\def\Xint#1{\mathchoice
   {\XXint\displaystyle\textstyle{#1}}%
   {\XXint\textstyle\scriptstyle{#1}}%
   {\XXint\scriptstyle\scriptscriptstyle{#1}}%
   {\XXint\scriptscriptstyle\scriptscriptstyle{#1}}%
   \!\int}
\def\XXint#1#2#3{{\setbox0=\hbox{$#1{#2#3}{\int}$}
     \vcenter{\hbox{$#2#3$}}\kern-.5\wd0}}

\def\dashint{\Xint-}

\DeclareMathOperator*{\esssup}{ess\,sup}
\DeclareMathOperator*{\essinf}{ess\,inf}

\usepackage{cite}
\makeatletter
\newcommand{\citecomment}[2][]{\citen{#2}#1\citevar}
\newcommand{\citeone}[1]{\citecomment{#1}}
\newcommand{\citetwo}[2][]{\citecomment[,~#1]{#2}}
\newcommand{\citevar}{\@ifnextchar\bgroup{;~\citeone}{\@ifnextchar[{;~\citetwo}{]}}}
\newcommand{\citefirst}{\@ifnextchar\bgroup{\citeone}{\@ifnextchar[{\citetwo}{]}}}

\makeatother

\begin{document}

\title{Parabolic reverse median inequalities, Muckenhoupt classes and BMO}

\author{Henri Lahdelma}
\address[H.L.]{Department of Mathematics, School of Science, Aalto University, PO Box 11000, FI-00076 Aalto, Finland,}
\email{henri.lahdelma@aalto.fi}
\thanks{The first author would like to thank Juha Kinnunen for discussions and suggestions that have been helpful in the research project. The first author was supported by the Magnus Ehrnrooth Foundation.}

\author{Antti V. V\"ah\"akangas}
\address[A.V.V.]{University of Jyvaskyla, Department of Mathematics and Statistics, P.O. Box 35, FI-40014 University of Jyvaskyla, Finland} 
\email{antti.vahakangas@iki.fi}




\begin{abstract}
    Given fixed $1\leq q\leq\infty$, we find the precise condition such that a weight $w$ belongs in the parabolic Muckenhoupt $A_q$ class with time-lag in terms of a parabolic reverse median inequality of $w$. Moreover, we iterate the parabolic reverse median inequality to obtain a general reverse median -type estimate. These results are also new in the elliptic setting. As a corollary, the estimate is used to characterize the parabolic BMO and BLO function classes with time-lag via the parabolic reverse median inequality. We apply parabolic dyadic analysis, stopping time arguments and parabolic forward-in-time chaining in our proofs.
\end{abstract}

\maketitle

\section{Introduction} \label{sec: intro}

In recent years there has been interest in the theory of the parabolic Muckenhoupt classes introduced by Kinnunen and Saari \cite{kinnunenSaariParabolicWeighted}. The parabolic theory is motivated by the parabolic $p$-Laplace equations as it has been shown in \cite{kinnunenkuusi} that solutions to these equations satisfy $n+1$ dimensional reverse Hölder's inequalities with time time-lag, that is, parabolic reverse Hölder's inequalities. Certain type of parabolic reverse Hölder's inequalities of the form
\begin{align*}
    \dashint_{R(\gamma)} w \dx\dt \bigg(\dashint_{R^+(\gamma)} w^{\frac{1}{1-q}} \dx\dt\bigg)^{q-1} \leq C
\end{align*}
define the parabolic Muckenhoupt $A_q$ classes with time-lag, that is, $A_q^+(\gamma)$ classes, see Definition \ref{def: Aq}. These weight classes are also characterized by the weighted norm inequalities of the centered and uncentered forward-in-time maximal operator with time-lag \cite{KinnunenMyyry2023, kinnunenSaariMuckenhoupt, saari2018parabolic}. More research about one-sided maximal operators in over the real line and in $n+1$ dimensional space can be found in \cite{kong2026parabolic, ma2023weighted, martin1993a+, martin1990weighted, cruz1995one}.

Our goal has been to find new characterizations for the $A_q^+(\gamma)$ classes and develop new parabolic techniques by applying median-type approaches, which have proven to be capable of solving various problems in similar settings, see \cite{myyrylainen2022median, PolelhuisTorchinsky2012, Pasquariello2025MediansFunctions}. Namely, we show that $A_q^+(\gamma)$ for fixed $1\leq q \leq \infty$ can be characterized by certain reverse median inequality with time-lag. We call this type of reverse median inequality by the median $(q,\theta)$-condition, where $\theta >1$ describes the time-lag. See Definition \ref{def: median condition}, Definition \ref{def: median condition A1} and Definition \ref{def: median condition Ainfty} for each case $1<q<\infty$, $q= 1$ and $q = \infty$ respectively in Section \ref{sec: reverse median}. Our first main result is hence the following.
\begin{theorem} \label{theo: main Aq}
    Let $1\leq q \leq \infty $, $0< \gamma<1$ and $\theta>1$. Suppose $w$ is nonnegative and measurable on $\Rn$. Then, $w \in A_q^+(\gamma) $ if and only if there exists some $\delta>0$ such that $w^{1+\delta}$ satisfies the median $(q,\theta)$-condition. 
\end{theorem}

The proof of Theorem \ref{theo: main Aq} is split into two parts. We prove the case $1\leq q< \infty$ in Theorem \ref{theo: Aq characterization}, see also Section \ref{sec: Aq charact}, while the case $q = \infty$ is proven in Theorem \ref{theo: Ainfty characterization} using higher level tools that we develop. Moreover, the parabolic theory is consistent with the elliptic theory in a sense that any parabolic result has its elliptic counterpart by considering weights constant in time, that is, $w(x,t) = v(x)$. We remark Theorem \ref{theo: main Aq} is also new in the elliptic setting too.

The prior research of the median-type characterizations of $A_q$ classes is rather limited, even in the elliptic setting. Most notable previous research is focused on an application of the medians in terms of distance weights and weakly porous sets. While weakly porous sets have been much studied lately with their ability to characterize $A_1$ distance weights \cite{ALMV24,vasin2005limit, aimar2025one, lahdelma2026parabolic}, their relationship with medians was elaborated in \cite{Pasquariello2025MediansFunctions, GomezVargas2026}. Namely, the concept of weak porosity for $A_q$ distance weights is median porosity, which by name of it indicates a close relation to medians. In particular, it was shown in the aforementioned papers that the median porosity for distance weights is in fact equivalent with the median difference inequality, which can be studied even for general functions beyond powers of distance functions. The median difference inequality for general functions $u$ over a cube $Q$ is
\begin{align}
     M_{r_0}(u,Q) - M_{s_0}(u,Q) \leq C, \label{eq: elliptic median difference}
\end{align}
where $0\leq s_0<r_0<1$. For the definition of medians, see Definition \ref{def: s median}.

However, one can easily demonstrate by substituting $u = \ln f$ that the median difference inequality \eqref{eq: elliptic median difference} implies a reverse median inequality of the from
\begin{align}
     M_{r_0}(f,Q) \leq C_0 M_{s_0}(f,Q). \label{eq: elliptic reverse median inequality}
\end{align}
\noindent The reverse median inequality of \eqref{eq: elliptic reverse median inequality} is indeed a contrast to the natural monotonicity of medians with respect to the parameters $s_0$ and $r_0$, see Lemma \ref{lem: median basics}\ref{item: median basics monotonicity}, much like reverse Hölder's inequality for integrals. Moreover, it was also shown in \cite{Pasquariello2025MediansFunctions} that general functions satisfying \eqref{eq: elliptic median difference} are in BMO, while also considering the limiting case of BLO functions by letting $s_0 = 0$. This property is aligned with our research, precisely due to the logarithmic relation between BMO and $A_q$, and BLO and $A_1$, already demonstrated by Coifman and Rochberg \cite{coifmanrochberg} in the elliptic setting. The relationship holds for the parabolic counterparts as well, namely, for the parabolic BMO with time-lag, introduced in \cite{saari2016parabolic}, and $A_q^+(\gamma)$, see Proposition \ref{prop: BMO coifman}. The parabolic BMO, that is, $\textnormal{PBMO}^-(\gamma)$ consists of functions satisfying
\begin{align*}
    \inf_{c\in \R}\bigg( \dashint_{R(\gamma)} (u-c)_+ \dx\dt + \dashint_{R^+(\gamma)}(c-u)_+\dx \dt \bigg) \leq C,
\end{align*}
where the time-lag is visible by measuring upper and lower oscillation in different moments of time. For more details, see Definition \ref{def: PBMO} and plenty of other research in \cite{KinnunenMyyryYang2022,kinnunenSaariParabolicWeighted, saari2018parabolic, kong2026parabolicbmospacesmuckenhoupt}.

This brings us to our other main results. The parabolic counterpart of \eqref{eq: elliptic reverse median inequality} is a reverse median inequality with time-lag, that is, the parabolic reverse median inequality, see Definition \ref{def: reverse median inequality}, which allows us to study $\textnormal{PBMO}^-(\gamma)$ on the exponential $A_q^+(\gamma)$ side. Our second main result shows that the parabolic reverse median inequality can be iterated to describe the general asymptotic behavior of medians of functions satisfying the parabolic reverse median inequality.
\begin{theorem} \label{theo: omni}
    Suppose $f$ is nonnegative and measurable on $\Rn$. Then, $f$ satisfies a reverse median inequality with positive time-lag if and only if for some $\theta>1$ there exists constants $\alpha,\beta, C>0$ such that 
    \begin{align*}
        M_{r}\big(f,R(\gamma_0)\big) \leq \frac{C}{(1-r)^\alpha s^\beta} M_{s}\big(f,R^\theta(\gamma_0)\big)
    \end{align*}
    for every $0<s<r<1$ and every parabolic rectangle $R(\gamma_0)\subseteq \Rn$ with any $0\leq \gamma_0 \leq 1/2$.
\end{theorem}
\noindent Here again, we point out that the result is applicable in the elliptic setting too by considering functions constant in time. The proof of Theorem \ref{theo: omni} can be found in Section \ref{sec: stopping time}, see Theorem \ref{theo: general reverse median inequality}, and for the definition of the parabolic reverse median inequality, see Definition \ref{def: reverse median inequality}.

Theorem \ref{theo: omni} is powerful since, thanks to the recent advances by Kong et al. \cite{kong2026parabolicbmospacesmuckenhoupt}, it allows us to easily prove the $A_\infty^+(\gamma)$ characterization via the median $(\infty,\theta)$-condition, see Definition \ref{def: Ainfty} and Definition \ref{def: median condition Ainfty}, and  Theorem \ref{theo: Ainfty characterization}. Moreover, we also obtain the $\textnormal{PBMO}^-(\gamma)$ characterization via the parabolic reverse median inequality by using the parabolic version of the Coifman--Rochberg -type characterization \cite{coifmanrochberg,kinnunenSaariParabolicWeighted,kong2026onesidedparabolicblospaces}.
\begin{theorem} \label{theo: main BMO}
    Let $0< \gamma <1$ and suppose a function $f$ is nonnegative and measurable on $\Rn$. Then, $\ln f \in \textnormal{PBMO}^-(\gamma)$ if and only if $f$ satisfies a reverse median inequality with positive time-lag.
\end{theorem}

Our methods can even handle the case of the parabolic version of BLO, that is, $\textnormal{PBLO}^-(\gamma)$, a function class which was recently introduced and studied in \cite{kong2026onesidedparabolicblospaces}, see Definition \ref{def: PBLO}. Our proof relies on a relatively simple limiting argument, which is possible thanks to our careful tracking of dependencies. 
\begin{theorem} \label{theo: main BLO}
    Let $0< \gamma <1$ and suppose a function $f$ is nonnegative and measurable on $\Rn$. Then, $\ln f \in \textnormal{PBLO}^-(\gamma)$ if and only if $f$ satisfies a reverse median inequality with 0-median and positive time-lag.
\end{theorem}
\noindent For the proofs of Theorem \ref{theo: main BMO} and Theorem \ref{theo: main BLO}, see Theorem \ref{theo: PBMO characterization} in Section \ref{sec: BMO characterization}. 

Equivalent statements of Theorem \ref{theo: main BMO} and Theorem \ref{theo: main BLO} are proven in \cite{kong2026medians}. However, instead of working with $A_\infty^+(\gamma)$ and John--Nirenberg -type inequalities, our approach to prove Theorem \ref{theo: main BMO} and Theorem \ref{theo: main BLO} uses the median-type characterization of $A_q^+(\gamma)$ and the known Coifman--Rochberg -type characterizations of $\textnormal{PBMO}^-(\gamma)$ and $\textnormal{PBLO}^-(\gamma)$. While the strategy of using John--Nirenberg -type inequalities has also been used in the one-sided one-dimensional setting for BMO and BLO by Goksan and Uriarte-Tuero \cite{goksan2026onesidedmedianporoussets}, we have demonstrated that the known connections of the Muckenhoupt weights and BMO can be utilized effectively via Theorem \ref{theo: omni}.

The $n+1$ dimensional setting of the parabolic theory poses many extra challenges, which one must overcome. Namely, we apply certain forward-in-time chains, closely studied by Myyryläinen et al. \cite{myyrylainen2025domains}, to prove various shifting results, such as Proposition \ref{prop: median chain} and the time-lag invariance of the median $(q,\theta)$-condition, see Corollary \ref{cor: median condition translation}. The time-lag invariance is indeed one of the distinctive factors of parabolic theory, as demonstrated in \cite{KinnunenMyyry2023}, and is hence an essential part of our $A_q^+(\gamma)$ characterization of Theorem \ref{theo: main Aq}.

Proving Theorem \ref{theo: omni} and the subsequent $A_\infty^+(\gamma)$, $\textnormal{PBMO}^-(\gamma)$ and $\textnormal{PBLO}^-(\gamma)$ characterizations requires iterating the parabolic reverse median inequality. However, the major obstacle is the accumulating time-lag that the parabolic reverse median inequality includes. Fortunately, the techniques for studying weakly porous sets, such as doubling properties of maximal hole functions and stopping time arguments, are applicable for medians, see \cite{GomezVargas2026,ALMV24, Pasquariello2025MediansFunctions}. These approaches combined with the idea uniform shifting estimates, demonstrated in \cite{kong2026parabolicbmospacesmuckenhoupt,lahdelma2026parabolic}, allow us to construct adequate stopping time argument, heavily inspired by the parabolic dyadic methods of \cite{lahdelma2026parabolic}. More details of the iteration scheme of the parabolic reverse median inequality can be found in Section \ref{sec: stopping time}.

\section{Preliminaries} \label{sec: preli}

\subsection{Basic assumptions}
In this paper we define the underlying space as 
\begin{align*}
    \Rn = \big\{(x,t) \, : \, x = (x_1,x_2,\cdots,x_n) \in \R^n, \, t\in \R \big\},
\end{align*}
where $n \in \N$, allowing $n =0$. Moreover, the Lebesgue measure in $\Rn$ is denoted by $|\cdot|$, however, we use the same notation for the Lebesgue measure in $\R$ and $\R^n$ too.

We say that a function $f$ is measurable if $f: \Rn \to \R$ and is Lebesgue measurable on $\Rn$. A function $w$ is a weight if $w \in L_{\textnormal{loc}}^1(\Rn)$ and is nonnegative. Moreover, for any $f\in L_{\textnormal{loc}}^1(\Rn)$ and a bounded $A \subseteq \Rn$ with $0<|A| <\infty$, we denote
\begin{align*}
    \dashint_A f \dx \dt = \frac{1}{|A|} \int_A f \dx \dt.
\end{align*}
Finally, $(\cdot)_+$ denotes the positive part of a function, that is, $(f)_+ = \max\{f,0\}$.

A parabolic rectangle in $\Rn$ for a point $(x,t) \in \Rn$ with a side length $0<L< \infty$ and a truncation of $0\leq  \gamma < 1$ is defined by
\begin{align*}
    R(x,t,L,\gamma) = Q(x,L) \times [t - L^p, t - \gamma L^p).
\end{align*}
Here $Q(x,L) \in \R^n$ is a half open cube centered at $x$ with a side length $L$, and the parameter $p> 1$ is fixed throughout the paper, see \cite{berkovits2011parabolic} for results with $p=1$. We also abbreviate $R(\gamma) = R(x,t,L,\gamma)$, keeping track of the truncation. Furthermore, most of the time we limit the truncation to the range $0 \leq \gamma \leq 1/2$ for practical reasons. Whenever considering this specific range, we prefer to use the symbol $\gamma_0$ instead of $\gamma$ with exceptions when requiring multiple different truncation parameters.

The spatial and temporal side lengths of parabolic rectangles are denoted by $l_x(\cdot)$ and $l_t(\cdot)$ respectively. To demonstrate the parabolic geometry, observe that if $l_x\big(R(\gamma)\big) = L$, then $l_t\big(R(\gamma)\big) = (1-\gamma)L^p$.

For any set $A \subseteq \Rn$, the translation by $(y,s) \in \Rn$ is described by
\begin{align*}
    A + (y,s) = \big\{(x,t) + (y,s) \in \Rn \,:\, (x,t) \in A \big\}.
\end{align*}
Moreover, for any parabolic rectangle $R(\gamma) \subseteq \Rn$ with $0\leq \gamma < 1$ we use the convention
\begin{align*}
    R^\theta(\gamma) = R(\gamma) + \big(0,  \theta l_t\big(R(\gamma)\big)\big),
\end{align*}
where $\big(0,  \theta l_t\big(R(\gamma)\big)\big) \in \Rn$ and $\theta \in \R$ is a translation parameter. If $0< \gamma < 1$ and $\theta = (1+\gamma)(1-\gamma)^{-1} >1$, we write $R^\theta(\gamma) = R^+(\gamma)$, and $R^{2\theta}(\gamma) = R^{++}(\gamma)$.

\subsection{Parabolic function classes}
We rely on the existing theory of the parabolic Muckenhoupt weights, studied in \cite{kinnunenSaariParabolicWeighted, KinnunenMyyry2023}. We shall first give the definition of the parabolic $A_q$ classes for $1\leq q \leq \infty$. Observe that in the parabolic setting the passage of time is visible via the time-lag between $R(\gamma)$ and $R^+(\gamma)$, which has become a distinctive part of the parabolic theory.
\begin{definition} \label{def: Aq}
Let $1<q<\infty$ and $0< \gamma <1$. A weight $w$ belongs to the Muckenhoupt $A_q^+(\gamma)$ class if there exists a constant $C>0$ such that
\begin{align*}
    \dashint_{R(\gamma)} w \dx\dt \bigg(\dashint_{R^+(\gamma)} w^{\frac{1}{1-q}} \dx\dt\bigg)^{q-1} \leq C
\end{align*}
for every parabolic rectangle $R(\gamma) \subseteq \Rn$.
\end{definition}

\noindent The limiting case $q = 1$ is similar to the elliptic setting by having the essential infimum on the right hand side.
\begin{definition} \label{def: A1}
Let $0< \gamma <1$. A weight $w$ belongs to the Muckenhoupt $A_1^+(\gamma)$ class if there exists a constant $C>0$ such that
\begin{align*}
    \dashint_{R(\gamma)} w \dx\dt \leq C \essinf_{(x,t)\in R^+(\gamma)} w(x,t)
\end{align*}
for every parabolic rectangle $R(\gamma) \subseteq \Rn$.
\end{definition}

For the other limiting case $q = \infty$, the recent advances in \cite{kong2026parabolicbmospacesmuckenhoupt} have proven new equivalencies. They showed that the parabolic $A_\infty$ from \cite{kinnunenSaariParabolicWeighted} can be given as the union of the parabolic $A_q$ classes, instead of weights that satisfy the parabolic reverse Jensen's inequality, see \cite[Theorem 1.2(ii)]{kong2026parabolicbmospacesmuckenhoupt}. We take this as our definition.
\begin{definition} \label{def: Ainfty}
Let $0< \gamma <1$. Define the $A_\infty^+(\gamma)$ by
\begin{align*}
    A_\infty^+(\gamma) = \bigcup_{1\leq q <\infty}A_q^+(\gamma).
\end{align*}
\end{definition}

A key property of the parabolic Muckenhoupt classes is the invariance of the time-lag and the truncation of the parabolic rectangles. The next lemma presents this phenomenon, see \cite[Theorem 3.1]{KinnunenMyyry2023}.
\begin{proposition} \label{prop: translation of Aq}
    Let $1<q<\infty$, $0< \gamma<1$ and $\theta>1$. Then, $w \in A^+_q(\gamma)$ if and only if there exists a constant $C>0$ such that
    \begin{align*}
        \dashint_{R(\gamma_0)} w \dx \dt \bigg(\dashint_{R^\theta(\gamma_0)} w^{\frac{1}{1-q}} \dx\dt\bigg)^{q-1}\leq C
    \end{align*}
    for every parabolic rectangle $R(\gamma_0) \subseteq \Rn$ with any $0\leq \gamma_0 \leq 1/2$. Moreover, if $q=1$, then $w \in A_1^+(\gamma)$ if and only if there exists a constant $C>0$ such that 
    \begin{align*}
        \dashint_{R(\gamma_0)} w \dx \dt \leq C \essinf_{(x,t)\in R^\theta(\gamma_0)} w(x,t)
    \end{align*}
    for every parabolic rectangle $R(\gamma_0) \subseteq \Rn$ with any $0\leq \gamma_0 \leq 1/2$.
\end{proposition}
\begin{remark}
    Since the truncation is limited to $0 \leq \gamma_0 \leq 1/2$, the constant $C$ in Proposition \ref{prop: translation of Aq} is uniform for $0 \leq \gamma_0 \leq 1/2$ given fixed time-lag $\theta >1$. However, if $\gamma_0 \rightarrow 1$, then $C \rightarrow \infty$. Moreover, if $\theta \rightarrow 1^+$ or $\theta \rightarrow \infty$, then also $C \rightarrow \infty$.
\end{remark}

Another key property of the parabolic Muckenhoupt classes is the reverse Hölder's inequality, see \cite[Corollary 5.3]{KinnunenMyyry2023}. Our main theorem, Theorem \ref{theo: main Aq} is proven using this property. Similar to Proposition \ref{prop: translation of Aq}, the parabolic reverse Hölder's inequality is also time-lag invariant.
\begin{proposition} \label{prop: reverse hölder}
    Let $1\leq q<\infty$, $0 < \gamma< 1$ and $\theta>1$. If $w \in A^+_q(\gamma)$, then there exist $\delta>0$ and a constant $C>0$ such that
    \begin{align}
        \bigg(\dashint_{R(\gamma_0)}w^{1+\delta}\dx\dt\bigg)^\frac{1}{1+\delta} \leq C \dashint_{R^\theta(\gamma_0)} w\dx\dt \label{eq: reverse hölder inequality}
    \end{align}
    for every parabolic rectangle $R(\gamma_0) \subseteq \Rn$ with any $0\leq \gamma_0 \leq 1/2$.
\end{proposition}

The reverse Hölder's inequality of the parabolic Muckenhoupt weights offers a bridge to the self-improvement of the parabolic $A_q^+(\gamma)$. This property, stated in Proposition \ref{prop: self improvement of Aq}, is also used in the proof of Theorem \ref{theo: main Aq} and arises from the reverse Hölder's inequality. See  \cite[Corollary 5.4]{KinnunenMyyry2023} for reference.
\begin{proposition} \label{prop: self improvement of Aq}
    Let $1<q<\infty$, $0 < \gamma< 1$. If $w \in A^+_q(\gamma)$, then there exists $\varepsilon>0$ such that
    $w \in A^+_{q-\varepsilon}(\gamma)$.
\end{proposition}

\begin{remark}
    The parabolic Muckenhoupt classes naturally satisfy $A_q^+(\gamma) \subseteq A_r^+(\gamma)$ for every $1\leq q \leq r < \infty$ by the Hölder's inequality. See also \cite[Proposition 3.4(i)]{kinnunenSaariParabolicWeighted}.
\end{remark}

The parabolic theory of Muckenhoupt weights is complemented by the parabolic version of BMO. The parabolic BMO introduces the flow of time to the elliptic way of measuring deviation from the integral average, see \cite{kinnunenSaariParabolicWeighted}.
\begin{definition} \label{def: PBMO}
    Let $0 < \gamma < 1$. A function $u \in L_{\textnormal{loc}}^1(\Rn)$ belongs to $\textnormal{PBMO}^-(\gamma)$ if there exists a constant $C>0$ such that
    \begin{align*}
        \inf_{c\in \R}\bigg( \dashint_{R(\gamma)} (u-c)_+ \dx\dt + \dashint_{R^+(\gamma)}(c-u)_+\dx \dt \bigg) \leq C
    \end{align*}
    for every parabolic rectangle $R(\gamma) \subseteq \Rn$.
\end{definition}
\noindent The closely related BLO class has also its parabolic counterpart. The theory of the parabolic version of BLO is closely studied in  \cite{kong2026onesidedparabolicblospaces}.
\begin{definition} \label{def: PBLO}
    Let $0 < \gamma < 1$. A function $u \in L_{\textnormal{loc}}^1(\Rn)$ belongs to $\textnormal{PBLO}^-(\gamma)$ if there exists a constant $C>0$ such that
    \begin{align*}
        \dashint_{R(\gamma)} \big(u-\essinf_{R^+(\gamma)}(u)\big)_+ \dx \dt + \dashint_{R^{++}(\gamma)} \big(\essinf_{R^+(\gamma)}(u) -u\big)_+ \dx \dt \leq C
    \end{align*}
    for every parabolic rectangle $R(\gamma) \subseteq \Rn$.
\end{definition}

$\textnormal{PBMO}^-(\gamma)$ and $\textnormal{PBLO}^-(\gamma)$ satisfy a similar Coifman--Rochberg -type characterization as in the elliptic setting, connecting them to the parabolic Muckenhoupt classes and parabolic maximal functions with time-lag. The following characterization of the $\textnormal{PBMO}^-(\gamma)$ can be found in \cite[Lemma 7.4]{kinnunenSaariParabolicWeighted}, and for $\textnormal{PBLO}^-(\gamma)$ see \cite[Theorem 5.3]{kong2026onesidedparabolicblospaces}.
\begin{proposition} \label{prop: BMO coifman}
    Let $1<q<\infty$ and $0 < \gamma < 1$. Then
    \begin{align*}
        \textnormal{PBMO}^-(\gamma) = \big\{\lambda \ln w \,:\, w \in A_q^+(\gamma),\; 0<\lambda <\infty \big\}
    \end{align*}
    and
    \begin{align*}
        \textnormal{PBLO}^-(\gamma) = \big\{\lambda \ln w \,:\, w \in A_1^+(\gamma),\; 0<\lambda <\infty \big\}.
    \end{align*}
\end{proposition}

\subsection{Parabolic dyadic methods}
In our work, we apply dyadic methods for our proofs. We shall use the specific dyadic construction for parabolic rectangles $R(\gamma_0)\subseteq \Rn$ with $0\leq\gamma_0\leq 1/2$, studied in \cite{lahdelma2026parabolic}. Namely, we shall consider a division rate parameter $d=\lceil4p^{-1}\rceil\geq 1$ fixed for the whole paper along side with $p$. The choice of $d$ is purely technical and does not reflect in the main results.

We shall present the main properties as lemmas. For the proofs and more details, see our previous work \cite{lahdelma2026parabolic}.
\begin{lemma} \label{lem: dyadic m properties}
    Let $R(\gamma_0) \subseteq \Rn$ be a parabolic rectangle with $0 \leq \gamma_0 \leq 1/2$. Then, for any $m \in \N$ there exists a unique collection $\mathcal{D}_{m}\big(R(\gamma_0)\big)$ of parabolic rectangles $P(\alpha) \subseteq R(\gamma_0)$ with $0\leq \alpha \leq 1/2$ satisfying the following:
    \begin{enumerate}[label=(\roman*)]
        \item $\mathcal{D}_{m}\big(R(\gamma_0)\big)$ is a pairwise disjoint cover of $R(\gamma_0)$. \label{item: dyadic m properties covering}
    
        \item If $P(\alpha),Q(\beta) \in \mathcal{D}_{m}\big(R(\gamma_0)\big)$, then $\alpha = \beta$, and $P(\alpha)$ and $Q(\beta)$ are the same up to translation. In particular, $\alpha = \alpha(\gamma_0)$. \label{item: dyadic m properties similarity}

        \item Every $P(\alpha) \in \mathcal{D}_{m}\big(R(\gamma_0)\big)$ satisfies 
        \begin{align*}
            l_x\big(P(\alpha)\big) = 2^{-md}l_x\big(R(\gamma_0)\big)
        \end{align*}
        and
        \begin{align*}
            \frac{1}{2}\cdot 2^{-mdp} l_t\big(R(\gamma_0)\big) \leq l_t\big(P(\alpha)\big) \leq 2\cdot 2^{-mdp} l_t\big(R(\gamma_0)\big).
        \end{align*}
        Moreover,
        \begin{align*}
            \frac{1}{2}\cdot 2^{-md(n+p)} |R(\gamma_0)| \leq |P(\alpha)| \leq 2\cdot 2^{-md(n+p)} |R(\gamma_0)|.
        \end{align*}\label{item: dyadic m properties size}

        \item The rectangles of $\mathcal{D}_{1}\big(R(\gamma_0)\big)$ split $R(\gamma_0)$ into a grid with $2^{d}$ rectangles on each spatial direction and $\lfloor 2^{dp} \rfloor$ or $\lceil 2^{dp} \rceil$ rectangles on the temporal direction, depending on $\gamma_0$. Moreover, the cardinality of $\mathcal{D}_{1}\big(R(\gamma_0)\big)$ is respectively $2^{dn}\cdot\lfloor 2^{dp} \rfloor $ or $2^{dn}\cdot \lceil 2^{dp} \rceil$. \label{item: dyadic m properties cardinality}

        \item The following recursive structure holds: 
        \begin{align*}
            \mathcal{D}_{0}\big(R(\gamma_0)\big) = \big\{R(\gamma_0)\big\}
        \end{align*}
        and
        \begin{align*}
            \mathcal{D}_{m+1}\big(R(\gamma_0)\big) = \bigcup_{P(\alpha) \in \mathcal{D}_{m}(R(\gamma_0))}\mathcal{D}_{1}\big(P(\alpha)\big).
        \end{align*} \label{item: dyadic m properties recursion}
    \end{enumerate}
\end{lemma}

We define the dyadic parent of a parabolic rectangle. If $P(\alpha) \in \mathcal{D}_m \big(R(\gamma_0)\big)$ for an integer $m \geq 1$ and for a parabolic rectangle $R(\gamma_0) \subseteq \Rn$ with $0 \leq \gamma_0 \leq 1/2$, then by Lemma \ref{lem: dyadic m properties}\ref{item: dyadic m properties covering}\ref{item: dyadic m properties recursion} there exists a unique $Q(\beta) \in \mathcal{D}_{m-1}\big(R(\gamma_0)\big)$, such that $P(\alpha) \in \mathcal{D}_1\big(Q(\beta)\big)$. We shall denote $\pi P(\alpha) = Q(\beta)$. Moreover, we define recursively $\pi^0 P(\alpha) = P(\alpha)$ and $\pi^{i+1} P(\alpha) = \pi \big(\pi^iP(\alpha)\big)$ for every $i = 0,1,\dots,m-1$.

We also define the collection of all dyadic rectangles or the dyadic lattice of a parabolic rectangle by
\begin{align*}
    \mathcal{D}\big(R(\gamma_0)\big) = \bigcup_{i =0}^\infty \mathcal{D}_i\big(R(\gamma_0)\big).
\end{align*}
The following lemma applies for the dyadic lattice of a parabolic rectangle. We omit the proof, however, for the details, see again \cite{lahdelma2026parabolic}.
\begin{lemma} \label{lem: dyadic lattice}
    Let $R(\gamma_0) \subseteq \Rn$ be a parabolic rectangle with $0 \leq \gamma_0 \leq 1/2$. Then, the following are true:
    \begin{enumerate}[label=(\roman*)]
        \item For every $P(\alpha) \in \mathcal{D}\big(R(\gamma_0)\big)$ with $0\leq \alpha \leq 1/2$ there exists $m\in \N$ such that $P(\alpha) \in \mathcal{D}_m\big(R(\gamma_0)\big)$ and
    \begin{align*}
        P(\alpha) \subset \pi P(\alpha)\subset \pi^2 P(\alpha) \subset \dots \subset \pi^m P(\alpha) = R(\gamma_0).
    \end{align*}
    In particular, $\pi^i P(\alpha) \in \mathcal{D}_{m-i}\big(R(\gamma_0)\big)$ for every $i = 0,1,\dots,m$. \label{item: dyadic lattice unique chain}

    \item If $P(\alpha),Q(\beta)\in \mathcal{D}\big(R(\gamma_0)\big)$ with $\alpha,\beta \in [0,1/2]$, then $P(\alpha) \subseteq Q(\beta)$, $Q(\beta) \subseteq P(\alpha)$ or $P(\alpha) \cap Q(\beta) = \emptyset$. In particular, if $P(\alpha) \cap Q(\beta) \neq \emptyset$, then $P(\alpha) = \pi^i Q(\beta)$ or $Q(\beta) = \pi^i P(\alpha)$ for some $i \in \N$. \label{item: dyadic lattice nestedness}

    \item For every $(x,t) \in R(\gamma_0)$, there exists a sequence $\{P_i(\alpha_i)\}_{i\in \N}$, $P_i(\alpha_i) \in \mathcal{D}\big(R(\gamma_0)\big)$ with $0\leq \alpha_i\leq 1/2$ such that $|P_i(\alpha_i)| \rightarrow 0$ and $(x,t) \in P_i(\alpha_i)$ for every $i \in \N$. \label{item: dyadic lattice convergence}
    \end{enumerate}
\end{lemma}

In the parabolic setting is it helpful to consider an extension of the dyadic lattice of a parabolic rectangle $R(\gamma_0)$ into a time-strip of $R(\gamma_0)$ by 
\begin{align*}
    \mathcal{D}^\textnormal{ext}\big(R(\gamma_0)\big) = \bigcup_{m=0}^\infty \mathcal{D}_m^\textnormal{ext}\big(R(\gamma_0)\big) = \bigcup_{m=0}^\infty \bigcup_{\theta \in \Z} \mathcal{D}_m\big(R^\theta(\gamma_0)\big).
\end{align*}
Observe that if $P(\alpha) \in \mathcal{D}^\textnormal{ext}\big(R(\gamma_0)\big)$ with $0 \leq \alpha \leq 1/2$, then $P(\alpha) \in \mathcal{D}_m\big(R^{\theta_0}(\gamma_0)\big)$ for some $m \in \N$ and $\theta_0 \in \Z$. If $m \geq 1$, then we can define the translated parent rectangle of $P(\alpha)$, that is, for any $\theta \in \R$, write $\pi_{\theta} P(\alpha) = \pi P(\alpha) + \big(0,\theta l_t\big(\pi P(\alpha)\big)\big)$. In particular, if $\phi \in \Z$, then $\pi_{\phi} P(\alpha) \in \mathcal{D}^\textnormal{ext}\big(R(\gamma_0)\big)$, and $\pi_0 = \pi$. Moreover, define recursively $\pi_\phi^0 P(\alpha) = P(\alpha)$ and $\pi^{i+1}_\phi P(\alpha) = \pi_\phi \big(\pi^i_\phi P(\alpha)\big)$ for every $i =0,1,\dots,m-1$, since the operator $\pi_\phi$ is defined only when $\pi_\phi^i P(\alpha) \in \mathcal{D}_k^{\textnormal{ext}}\big(R(\gamma_0)\big)$ for $k \geq 1$. Finally, the order of operations is $\pi_\theta \pi_\phi P(\alpha) = \pi_\theta\big(\pi_\phi P(\alpha)\big)$.

The higher order translated parent operator $\pi_\phi^i$ alternates applying the parent operator $\pi$ and a translation. However, the following lemma tells us that we can change the order such that we first apply all the parent operators, and then an appropriate translation such that the result would be the same as alternating these operations with a given translation.
\begin{lemma} \label{lem: parent distance}
     Let $\phi \in \Z$ and $R(\gamma_0) \subseteq \Rn$ be a parabolic rectangle with $0\leq \gamma_0 \leq 1/2$, and denote $\sigma = \textnormal{sgn}(\phi)$. Suppose $d=\lceil4p^{-1}\rceil$, then for every $m \in \N$ and $P(\alpha) \in \mathcal{D}_m^\textnormal{ext}\big(R(\gamma_0)\big)$ with $0 \leq \alpha \leq 1/2$ we can write
     \begin{align*}
         \pi^i_\phi P(\alpha) = \pi_{\sigma\theta} \pi^{i-1} P(\alpha)
     \end{align*}
     for every $i = 1,\dots,m$, where $\theta \in \N$ satisfies $0 \leq \theta \leq 2|\phi|$.
\end{lemma}

\begin{proof}
    Let $\phi \in \Z$ and $R(\gamma_0) \subseteq \Rn$ be a parabolic rectangle with $0\leq \gamma_0 \leq 1/2$, and denote $\sigma = \textnormal{sgn}(\phi)$. If $\phi = 0$, then the claim is obviously true as $\sigma = \textnormal{sgn}(\phi) = 0$ and $\pi_0 = \pi$. Therefore, we may assume $|\phi| \geq 1$.
    
    Fix $m \in \N$ and $P(\alpha) \in \mathcal{D}_m^\textnormal{ext}\big(R(\gamma_0)\big)$ with $0 \leq \alpha \leq 1/2$. We show by induction that the claim follows for every $i = 1,2,\dots,m$. For the base case, that is, $i =1$ we have
    \begin{align*}
        \pi_\phi P(\alpha) = \pi_{\sigma|\phi|} \pi^0 P(\alpha),
    \end{align*}
    and clearly $0\leq |\phi| \leq 2 |\phi|$. Observe that if $m = 1$, then we are already done, hence we may assume $m \geq 2$ for the rest of the proof.
    
    Then, fix $i = 1,\dots, m-1$ and assume inductively that
    \begin{align*}
        \pi^i_\phi P(\alpha) = \pi_{\sigma\theta_0} \pi^{i-1} P(\alpha) = \pi^i P(\alpha) + \big(0,\sigma \theta_0 l_t\big(\pi^i P(\alpha)\big)\big),
    \end{align*}
    where $\theta_0 \in \N$ satisfies $0 \leq \theta_0 \leq 2|\phi|$. Moreover, by Lemma \ref{lem: dyadic lattice}\ref{item: dyadic lattice unique chain} we have $\pi^i P(\alpha) \in \mathcal{D}_1\big(Q(\beta)\big)$ for
    \begin{align*}
        Q(\beta) = \pi\big(\pi^iP(\alpha)\big) = \pi^{i+1}P(\alpha)\in \mathcal{D}^{\textnormal{ext}}\big(R(\gamma_0)\big),
    \end{align*}
    where the inclusion follows from the fact that $i \leq m-1$. Since $\pi^i P(\alpha) \subset Q(\beta)$, we have the relationship
    \begin{align*}
        \pi^{i}_\phi P(\alpha) &= \pi^i P(\alpha) + \big(0,\sigma \theta_0 l_t\big(\pi^i P(\alpha)\big)\big) \\
        &\subset  Q(\beta) + \big(0,\sigma \theta_0 l_t\big(\pi^i P(\alpha)\big)\big).
    \end{align*}
    By Lemma \ref{lem: dyadic m properties}\ref{item: dyadic m properties size} we estimate $\theta_0 l_t\big(\pi^i P(\alpha)\big)$ to obtain
    \begin{align*}
        0\leq \theta_0 l_t\big(\pi^i P(\alpha)\big) \leq 4\cdot 2^{-dp}|\phi| l_t\big(Q(\beta)\big) \leq |\phi| l_t\big(Q(\beta)\big),
    \end{align*}
    where we used the fact that $d=\lceil4p^{-1}\rceil$. Thus, $\pi_\phi^i P(\alpha) \subset Q^{\sigma \theta_1}(\beta)$ for some $\theta_1 = 0, \dots, |\phi|$. More precisely, we have $\pi_\phi^i P(\alpha) \in \mathcal{D}_1\big(Q^{\sigma \theta_1}(\beta)\big)$ by the nestedness property of Lemma \ref{lem: dyadic lattice}\ref{item: dyadic lattice nestedness} and by the fact that $\pi_\phi^i P(\alpha),Q^{\theta_1}(\beta) \in \mathcal{D}^{\textnormal{ext}}\big(R(\gamma_0)\big)$. Finally, to conclude the induction observe that
    \begin{align*}
        \pi^{i+1}_\phi P(\alpha) &= \pi \pi_\phi^{i} P(\alpha) + \big(0, \phi l_t\big(\pi \pi_\phi^{i} P(\alpha)\big)\big) \\
        &= Q^{\sigma \theta_1}(\beta) + \big(0, \phi l_t\big(Q^{\theta_1}(\beta)\big)\big) \\
        &= Q(\beta) + \big(0, (\sigma \theta_1+\phi) l_t\big(Q(\beta)\big)\big) \\
        &= \pi^{i+1}P(\alpha) + \big(0,\sigma \theta l_t\big(\pi^{i+1}P(\alpha)\big)\big)\\
        &= \pi_{\sigma\theta} \pi^{i}P(\alpha),
    \end{align*}
    where $0 \leq \theta = \theta_1 +|\phi| \leq 2 |\phi|$, proving the claim.
\end{proof}

\subsection{Medians} 

Our work is based on median approaches that have been utilized in the elliptic setting by \cite{Pasquariello2025MediansFunctions} and in one-dimensional one-sided models by \cite{goksan2026onesidedmedianporoussets}. To conclude the preliminaries, we give a short introduction to medians. For more details, we direct the reader to the aforementioned papers.
\begin{definition} \label{def: s median}
    Given a measurable function $f$ and $A \subseteq \Rn$ with $0<|A|<\infty$, define the upper $s$-median for any $0\leq s < 1$ by
    \begin{align*}
        M_s(f,A) = \sup\big\{\lambda \in \R \,:\, \big|\{(x,t) \in A \,:\, f(x,t)< \lambda\}\big| \leq s |A|\big\}.
    \end{align*}
\end{definition}
\noindent We use the same definition of the upper $s$-median when working with medians of functions defined on sets Lebesgue measurable on $\R$ or $\R^n$. We shall refer to the upper $s$-median by the $s$-median or the median.

The next result presents some basic properties of medians. These properties, apart from few that we prove, are mentioned in a wide range of papers, such as \cite{Pasquariello2025MediansFunctions, PolelhuisTorchinsky2012, goksan2026onesidedmedianporoussets,myyrylainen2022median}.
\begin{lemma} \label{lem: median basics}
    Suppose $f$ is measurable, $A \subseteq \Rn$ with $0<|A|<\infty$. Then, for any $0\leq s<1$ the following hold:
    \begin{enumerate}[label=(\roman*)]
        \item \label{item: median basics median} The $s$-median $M_s(f,A)$ satisfies
        \begin{align*}
            \big|\big\{(x,t) \in A \,:\, f(x,t) < M_s(f,A) \big\}\big| \leq s|A|
        \end{align*}
        and
        \begin{align*}
            \big|\big\{(x,t) \in A\,:\,f(x,t) \leq M_s(f,A) \big\}\big| \geq s|A|.
        \end{align*}
        
        \item \label{item: median basics inf} If $0< s<1$, then
        \begin{align*}
            M_s(f,A) = \inf\big\{\lambda \in \R \,:\, \big|\{(x,t) \in A \,:\, f(x,t)> \lambda\}\big| < (1-s) |A|\big\}.
        \end{align*}

        \item \label{item: median basics monotonicity} If $0\leq s < r < 1$, then
        \begin{align*}
             M_s(f,A) \leq  M_r(f,A).
        \end{align*}

        \item \label{item: median basics M0}  If $s = 0$, then
        \begin{align*}
            M_0(f,A) = \essinf_{(x,t)\in A}f(x,t).
        \end{align*}

        \item \label{item: median basics limits} The $s$-median $M_s(f,A)$ is upper semi-continuous, that is,
         \begin{align*}
            \limsup_{r \rightarrow s} M_{r}(f,A) \leq M_s(f,A).
        \end{align*}
        Moreover,
        \begin{align*}
            \lim_{r \rightarrow 1} M_r(f,A) = \esssup_{(x,t)\in A} f(x,t).
        \end{align*}
        
        \item \label{item: median basics sets limits} The measure of $A$ satisfies
        \begin{align*}
            \begin{split}
            &\phantom{=}\Big|\bigcup_{r \in (0,1)}\big\{(x,t)\in A \,:\, f(x,t) \geq M_{r}(f,A)\big\}\Big| \\
            &=\Big|\bigcup_{r\in [0,1)}\big\{(x,t)\in A \,:\, f(x,t) \leq M_r(f,A)\big\}\Big| = |A|.
            \end{split}
        \end{align*}

        \item \label{item: median basics composition} If $g$ measurable on $\R$ and strictly increasing, then
        \begin{align*}
             g\big(M_s(f, A)\big) =  M_s\big(g \circ f,A\big).
        \end{align*}

        \item \label{item: median basics composition decreasing} If $g$ is measurable on $\R$, strictly decreasing, then
        \begin{align*}
             M_{1-r}\big(g \circ f,A\big) \leq g\big(M_{s}(f, A)\big) \leq  M_{1-s}\big(g \circ f,A\big)
        \end{align*}
        for any $0<s<r<1$.
    \end{enumerate}
\end{lemma}

\begin{proof}
    For items \ref{item: median basics median}, \ref{item: median basics inf}, \ref{item: median basics monotonicity} see \cite[Proposition 2.5]{Pasquariello2025MediansFunctions}.
    For \ref{item: median basics composition} and \ref{item: median basics composition decreasing} see \cite[Lemma 2.12.(i)]{goksan2026onesidedmedianporoussets}.

    For \ref{item: median basics M0} the statement is clear, since by the definition of the $s$-median and the essential infimum, we have
     \begin{align*}
        M_0(f,A) = \sup\big\{\lambda \in \R \,:\, \big|\{(x,t) \in A \,:\, f(x,t)< \lambda\}\big| \leq 0\big\} = \essinf_{(x,t)\in A}f(x,t).
    \end{align*}

    For \ref{item: median basics limits} let $0\leq s < 1$. It follows from the definition of the $s$-median that for every $\varepsilon >0$ there exists $0< \delta \leq 1-s$ such that
    \begin{align*}
        \big|\big\{(x,t) \in A\,:\, f(x,t) < M_s(f,A)+ \varepsilon \big\}\big| = (s+\delta)|A|.
    \end{align*}
    By item \ref{item: median basics median} we have
    \begin{align*}
        &\phantom{=}\big|\big\{(x,t) \in A\,:\, f(x,t) < M_{s+\delta}(f,A) \big\}\big| \\
        &\leq (s+\delta) |A| = \big|\big\{(x,t) \in A\,:\, f(x,t) < M_s(f,A)+ \varepsilon \big\}\big|.
    \end{align*}
    Then apply \ref{item: median basics monotonicity} and the monotonicity of the lower level sets to get
    \begin{align*}
        \limsup_{r\rightarrow s} M_r(f,A) \leq M_{s+\delta}(f,A) \leq M_s(f,A)+ \varepsilon.
    \end{align*}
    By letting $\varepsilon \rightarrow 0 $, we have 
    \begin{align*}
            \limsup_{r \rightarrow s} M_r(f,A) \leq  M_s(f,A).
    \end{align*}

    For the second statement, by the definition of the essential supremum, for every $\varepsilon>0$ there exists $0<\delta \leq 1$ such that
    \begin{align*}
        \big|\big\{(x,t) \in A\,:\, f(x,t) \geq \esssup_{(x,t)\in A} f(x,t) - \varepsilon \big\}\big| = \delta |A|>0.
    \end{align*}
    In other words,
    \begin{align*}
        \big|\big\{(x,t) \in A\,:\, f(x,t) < \esssup_{(x,t)\in A} f(x,t) - \varepsilon \big\}\big| \leq (1-\delta)|A|.
    \end{align*}
    Thus, by the definition of the $s$-median and the monotonicity of the medians, see \ref{item: median basics monotonicity}, we have
    \begin{align*}
        \esssup_{(x,t)\in A} f(x,t) -\varepsilon \leq M_{1-\delta}(f,A) \leq \liminf_{s\rightarrow 1} M_s(f,A).
    \end{align*}
    By letting $\varepsilon \rightarrow 0$, we have 
    \begin{align*}
        \esssup_{(x,t)\in A} f(x,t) \leq \liminf_{s\rightarrow 1} M_s(f,A).
    \end{align*}

    On the other hand, the essential supremum satisfies
    \begin{align*}
        \big|\big\{(x,t) \in A\,:\, f(x,t) > \esssup_{(x,t)\in A} f(x,t) \big\}\big| = 0 < (1-s)|A|
    \end{align*}
    for every $0< s <1$.  Thus, by item \ref{item: median basics inf} we have
    \begin{align*}
        M_s(f,A) \leq \esssup_{(x,t)\in A} f(x,t)
    \end{align*}
    for every $0< s <1$, which implies
    \begin{align*}
        \limsup_{s\rightarrow 1} M_s(f,A) \leq \esssup_{(x,t)\in A} f(x,t).
    \end{align*}
    Therefore, we can conclude that $\lim_{s\rightarrow 1} M_s(f,A)$ exists and
    \begin{align*}
        \lim_{s\rightarrow 1} M_s(f,A) = \esssup_{(x,t)\in A} f(x,t).
    \end{align*}
    
    For the first statement of \ref{item: median basics sets limits} using the properties of the essential infimum and item \ref{item: median basics median}, we can write
    \begin{align*}
        \begin{split}
        |A| &= \big|\big\{(x,t)\in A \,:\, f(x,t) \geq \essinf_{(x,t)\in A} f(x,t)\big\}\big|\\
        &= \big|\big\{(x,t)\in A \,:\, f(x,t) \geq M_{r}(f,A)\big\}\big| \\
        &\phantom{=}+ \big|\big\{(x,t) \in A\,:\,   \essinf_{(x,t)\in A} f(x,t) \leq f(x,t) <  M_{r}(f,A) \big\}\big| \\
        &\leq \Big|\bigcup_{s\in [0,1)}\{(x,t)\in A \,:\, f(x,t) \geq M_s(f,A)\}\Big| + r|A|
        \end{split}
    \end{align*}
    for every $0< r< 1$. By letting $r\rightarrow 0$, we obtain an equality by observing
    \begin{align*}
        |A| \leq \Big|\bigcup_{s\in [0,1)}\big\{(x,t)\in A \,:\, f(x,t) \geq M_s(f,A)\big\}\Big| \leq |A|.
    \end{align*}

    For the second statement, we proceed similarly. Using the properties of the essential supremum and item \ref{item: median basics median}, we can write
    \begin{align*}
        \begin{split}
        |A| &= \big|\big\{(x,t)\in A \,:\, f(x,t) \leq \esssup_{(x,t)\in A} f(x,t)\big\}\big|\\
        &= \big|\big\{(x,t)\in A \,:\, f(x,t) \leq M_{r}(f,A)\big\}\big| \\
        &\phantom{=}+ \big|\big\{(x,t) \in A\,:\,   M_{r}(f,A) <f(x,t) \leq  \esssup_{(x,t)\in A} f(x,t) \big\}\big| \\
        &\leq \Big|\bigcup_{s\in [0,1)}\big\{(x,t)\in A \,:\, f(x,t) \leq M_s(f,A)\big\}\Big| +(1-r)|A|
        \end{split}
    \end{align*}
    for every $0\leq r< 1$. By letting $r\rightarrow 1$, we obtain an equality by observing
    \begin{align*}
        |A| \leq \Big|\bigcup_{s\in [0,1)}\big\{(x,t)\in A \,:\, f(x,t) \geq M_s(f,A)\big\}\Big| \leq |A|,
    \end{align*}
    finishing the proof.
\end{proof}

Finally, we have a result that shows the properties between medians and pairwise disjoint covers. Similar result can be found in \cite[Lemma 2.6(x)]{myyrylainen2022median} using infimum and supremum over the collection $\mathcal{C}$.
\begin{lemma} \label{lem: dyadic median}
    Suppose $f$ is measurable, $A \subseteq \Rn$ with $0<|A|<\infty$ and $\mathcal{C}$ is a pairwise disjoint cover of $A$ such that every $B \in \mathcal{C}$ satisfies $0<|B|<\infty$, $B \subseteq A$. Then, for any $0\leq s <1$ the following are true:
    \begin{enumerate}[label=(\roman*)]
        \item \label{item: dyadic median 1} There exists $B \in \mathcal{C}$ such that
        \begin{align*}
            M_s(f,B) \geq M_s(f,A).
        \end{align*}
        \item \label{item: dyadic median 2} If $\mathcal{C}$ is a finite cover, there exists $B \in \mathcal{C}$ such that
        \begin{align*}
             M_s(f,B) \leq M_s(f,A).
        \end{align*}
    \end{enumerate}
    In particular, the above holds if $A= R(\gamma_0)$ and $\mathcal{C} = \mathcal{D}_m\big(R(\gamma_0)\big)$, where $m\in \N$ and $R(\gamma_0) \subseteq \Rn$ is a parabolic rectangle with $0\leq \gamma_0 \leq 1/2$.
\end{lemma}

\begin{proof}
    \ref{item: dyadic median 1}
    Suppose $A \subseteq \Rn$ with $0<|A|<\infty$ and fix $0\leq s <1$. Assume the opposite that for every $B\in \mathcal{C}$ we have 
    \begin{align*}
        M_s(f,B) < M_s(f,A)
    \end{align*}
    or equivalently
    \begin{align*}
        M_s(f,A) = M_s(f,B) + \varepsilon_B
    \end{align*}
    for $\varepsilon_B>0$. It follows that
    \begin{align*}
        \big|\big\{(x,t) \in A\,:\,f(x,t) < M_s(f,A) \big\}\big| &=
        \Big|\bigcup_{B\in \mathcal{C}} \big\{(x,t)\in B\,:\, f(x,t) < M_s(f,A)\big\} \Big| \\
        &= \sum_{B\in \mathcal{C}} \big|\big\{(x,t)\in B\,:\, f(x,t) < M_s\big(f,A)\big\}\big| \\
        &= \sum_{B\in \mathcal{C}} \big|\big\{(x,t) \in B\,:\,f(x,t) < M_s(f,B) + \varepsilon_B \big\}\big| \\
        &> \sum_{B\in \mathcal{C}} s|B| = s |A|.
    \end{align*}
    where the strict inequality follows from the definition of the $s$-median. However, this is a contradiction by Lemma \ref{lem: median basics}\ref{item: median basics median}, thus
    \begin{align*}
        M_s(f,B) \geq M_s(f,A)
    \end{align*}
    for some $B\in \mathcal{C}$.

    \ref{item: dyadic median 2}
     Since $\mathcal{C}$ is a finite cover, it follows that there exists some $B \in \mathcal{C}$ that minimizes the $s$-median. In other words,
    \begin{align*}
        M_s(f,B) = \min_{C \in \mathcal{C}}M_s(f,C).
    \end{align*}
    It follows that
    \begin{align*}
        \big|\big\{(x,t)\in A\,:\,f(x,t) <  M_s(f,B) \big\}\big| &=
        \big|\bigcup_{C\in \mathcal{C}} \big\{(x,t)\in C\,:\,f(x,t) <  M_s(f,B)\big\} \big| \\
        &= \sum_{C\in \mathcal{C}} \big|\big\{(x,t)\in C\,:\,f(x,t) <  M_s(f,B)\big\}\big| \\
        &\leq \sum_{C\in \mathcal{C}} \big|\big\{(x,t)\in C\,:\,f(x,t) < M_s(f,C)\big\}\big| \\
        &\leq \sum_{C\in \mathcal{C}} s|C| = s |A|,
    \end{align*}
    where the last inequality follows from Lemma \ref{lem: median basics}\ref{item: median basics median}. Now, by the definition of the $s$-median, we must have
    \begin{align*}
        M_s(f,B) \leq M_s(f,A).
    \end{align*}

    Fix then $A = R(\gamma_0)$ and $\mathcal{C}=\mathcal{D}_m\big(R(\gamma_0)\big)$ for $m \in \N$ and a parabolic rectangle $R(\gamma_0) \subseteq \Rn$ with $0 \leq \gamma_0 \leq 1/2$. Then clearly $0<|R(\gamma_0)|<\infty$, and by Lemma \ref{lem: dyadic m properties}\ref{item: dyadic m properties covering}\ref{item: dyadic m properties cardinality}\ref{item: dyadic m properties recursion} the collection $\mathcal{D}_m\big(R(\gamma_0)\big)$ is a finite cover of $R(\gamma_0)$. Thus, the parts \ref{item: dyadic median 1} and \ref{item: dyadic median 2} apply, finishing the proof.
\end{proof}

\section{Reverse median inequalities} \label{sec: reverse median}
\subsection{Parabolic reverse median inequalities}
In this section we introduce the parabolic reverse median inequalities. The reverse median inequalities fully characterize the BMO space in the elliptic setting by \cite[Theorem 1.2]{Pasquariello2025MediansFunctions} as one can switch freely between median difference inequalities of \eqref{eq: elliptic median difference} and reverse median inequalities of \eqref{eq: elliptic reverse median inequality} via Lemma \ref{lem: median basics}\ref{item: median basics composition}.

In the parabolic setting we introduce the flow of time, and to accommodate that, we include a translation parameter $\theta \in \R$. In particular, the most interesting range of values is $\theta >1 $, which matches the positive time-lag. On the other hand, if $\theta <0$, then the flow of time is reversed. In the case of $\theta<-1$ our results would hold for $A_q^-(\gamma)$, $\textnormal{PBMO}^+(\gamma)$ and $\textnormal{PBLO}^+(\gamma)$.

We define the parabolic reverse median inequalities with translation parameter $\theta \in \R$ as follows.
\begin{definition} \label{def: reverse median inequality}
    Let $0\leq s_0<r_0<1$ and $\theta \in \R$. A nonnegative and measurable $f$ satisfies a parabolic reverse median inequality if there exists a constant $C_0>0$ such that
    \begin{align}
        M_{r_0}\big(f,R(\gamma_0)\big) \leq C_0 M_{s_0}\big(f,R^\theta(\gamma_0)\big) \label{eq: reverse median inequality}
    \end{align}
    for every parabolic rectangle $R(\gamma_0)\subseteq\R^n$ with any $0\leq \gamma_0 \leq 1/2$.
\end{definition}

The parabolic reverse median inequality of Definition \ref{def: reverse median inequality} can be iterated to obtain more general type of reverse median inequalities, see Theorem \ref{theo: omni}. This theorem can be used to characterize the $\textnormal{PBMO}^-(\gamma)$ and the special case $\textnormal{PBLO}^-(\gamma)$ via the parabolic reverse median inequality, see Theorem \ref{theo: main BMO} and Theorem \ref{theo: main BLO}. However, as to be expected, the parababolic reverse median inequality will not characterize $A_\infty^+(\gamma)$, see Proposition \ref{prop: counter example}. The Coifman--Rochberg -type characterization \cite{coifmanrochberg,kinnunenSaariParabolicWeighted,kong2026onesidedparabolicblospaces} already demonstrates the finer nature of the Muckenhoupt classes in respect to the BMO/BLO side.

Nevertheless, the following stronger reverse median inequalities rise naturally from the $A_q^+(\gamma)$ condition, offering a full characterization, see Theorem \ref{theo: main Aq}. We have three definitions matching each case $1<q<\infty$, $q=1$ and $q = \infty$.
\begin{definition} \label{def: median condition}
    Let $1<q<\infty$ and $\theta \in \R$. A nonnegative and measurable $f$ satisfies the median $(q,\theta)$-condition if there exists a constant $C>0$ such that
    \begin{align}
        M_r\big(f,R(\gamma_0)\big)\leq  \frac{C}{(1-r)s^{q-1}}M_s\big(f,R^\theta(\gamma_0)\big) \label{eq: median condition}
    \end{align}
    for every $0<s<r<1$ and for every parabolic rectangle $R(\gamma_0) \subseteq \Rn$ with any $0\leq \gamma_0\leq 1/2$.
\end{definition}

\noindent The limiting case $A_1^+(\gamma)$ can also be studied. In this case the presence of the essential infimum is visible in the definition via the 0-median, see Lemma \ref{lem: median basics}\ref{item: median basics M0} for the connection.
\begin{definition} \label{def: median condition A1}
    Let $\theta \in \R$. A nonnegative and measurable $f$ satisfies the median $(1,\theta)$-condition if there exists a constant $C>0$
    \begin{align}
        M_r\big(f,R(\gamma_0)\big)\leq  \frac{C}{1-r}M_0\big(f,R^\theta(\gamma_0)\big) \label{eq: median condition A1}
    \end{align}
    for every $0<r<1$ and for every parabolic rectangle $R(\gamma_0) \subseteq \Rn$ with any $0\leq \gamma_0\leq 1/2$.
\end{definition}

\noindent The other limiting case $A_\infty^+(\gamma)$ generates the following property.
\begin{definition} \label{def: median condition Ainfty}
    Let $\theta \in \R$. A nonnegative and measurable $f$ satisfies the median $(\infty,\theta)$-condition if there exists a constant $C>0$ and $0<s_0<1$ such that
    \begin{align}
        M_r\big(f,R(\gamma_0)\big)\leq  \frac{C}{1-r}M_{s_0}\big(f,R^\theta(\gamma_0)\big) \label{eq: median condition Ainfty}
    \end{align}
    for every $s_0<r<1$ and for every parabolic rectangle $R(\gamma_0) \subseteq \Rn$ with any $0\leq \gamma_0\leq 1/2$.
\end{definition}

\begin{remark}
    By considering weights of the form $w(x,t) = v(x)$, we can extend our results to the elliptic setting. For every $1\leq q \leq \infty$ the weight $v(x)$ belongs to the elliptic $A_q$ if and only if the trivial extension $w(x,t) = v(x)$ satisfies $w \in A_q^+(\gamma)$. The same applies for the parabolic reverse median inequality and the median $(q,\theta)$-condition with respect to their elliptic counterparts using cubes without time-lag $\theta$.
\end{remark}

\begin{remark}
    Observe that in Definition \ref{def: reverse median inequality} and similarly in \ref{def: median condition}, \ref{def: median condition A1} and \ref{def: median condition Ainfty} we are including a specific range of different values of $\gamma_0$, that is, $[0,1/2]$. This is to significantly help applying these properties to dyadic systems of our parabolic rectangles. However, one could show that our definitions are equivalent with $0\leq \gamma_0< 1$ fixed.
\end{remark}

\subsection{Forward-in-time chaining of medians}
It is possible to chain the parabolic reverse median inequality using a forward-in-time link studied in \cite{myyrylainen2025domains}. Without going into the definition, the forward-in-time link is excellently suited for the median shifting argument from \cite{ALMV24, Pasquariello2025MediansFunctions, lahdelma2026parabolic}, which establishes a finite and uniformly bounded estimate for medians. The forward-in-time chain allows us to obtain a reverse median inequality between each member of the chain which can be iterated throughout the chain. This phenomenon is captured in Proposition \ref{prop: median chain}, which will be used in the subsequent results studying time-lag and doubling properties.

We have kept a precise recording of the various dependencies, out of which the lower bound $\rho \leq r_0-s_0$ is the most important one. In general, the reverse median inequalities are the strongest with the difference $r_0-s_0$ being maximal, as one can always apply the monotonicity of medians to make the difference smaller, see Lemma \ref{lem: median basics}\ref{item: median basics monotonicity}. We use these uniform estimates for the other variables too, and this technique can be found for instance in \cite{kong2026parabolicbmospacesmuckenhoupt, lahdelma2026parabolic}. 

Moreover, the direction of time is not relevant as long as the chaining respects the initial direction. We have kept track of this by including the sign function of the initial direction of time.

\begin{proposition} \label{prop: median chain}
    Let $0\leq s_0<r_0<1$ and $\theta \in \R\setminus\{0\}$ with $0<\rho\leq r_0-s_0<1$ and $\sigma = \textnormal{sgn}(\theta)$. Suppose for a nonnegative and measurable $f$ there exists a constant $C_0>0$ such that
    \begin{align}
        M_{r_0}\big(f,R(\gamma_0)\big) \leq C_0 M_{s_0}\big(f,R^\theta(\gamma_0)\big) \label{eq: median chain initial}
    \end{align}
    for every parabolic rectangle $R(\gamma_0) \subseteq \Rn$ with any $0\leq \gamma_0 \leq 1/2$. Then, any pair of parabolic rectangles $R(\gamma_0) \subseteq \Rn$ and $P(\gamma_0) = R(\gamma_0) + (\xi L_x,\sigma\tau L_t)$ satisfies
    \begin{align*}
        M_{r_0}\big(f,R(\gamma_0)\big) \leq C M_{s_0}\big(f,P(\gamma_0)\big),
    \end{align*}
    where $L_x= l_x\big(R(\gamma_0)\big)$, $L_t = l_t\big(R(\gamma_0)\big)$, $\xi \in \R^n$, $\tau > 1$ and $C>0$ is a constant independent of $R(\gamma_0)$ and $\gamma_0$. In particular, if we have $\lVert \xi \rVert_\infty \leq \kappa < \infty$ and $1< \theta_1\leq \tau \leq \theta_2 < \infty$, then $C = C(n,p,|\theta|,\rho,\kappa,\theta_1,\theta_2,C_0)$.
\end{proposition}

\begin{proof}
    Let $0\leq s_0<r_0<1$ and $\theta \in \R \setminus\{0\}$ with $0<\rho \leq r_0-s_0< 1$ and $\sigma = \textnormal{sgn}(\theta)$. Fix a parabolic rectangle $R(\gamma_0)\subseteq \Rn$ and write $L_x= l_x\big(R(\gamma_0)\big)$, $L_t = l_t\big(R(\gamma_0)\big)$ for short. Then, fix $P(\gamma_0) = R(\gamma_0) + (\xi L_x,\sigma\tau L_t)$ for $\lVert\xi \rVert_\infty  \leq \kappa<\infty$ and $1<\theta_2\leq \tau \leq \theta_2< \infty$.

    For some $m \in \N$ yet to be chosen, apply Lemma \ref{lem: dyadic median}\ref{item: dyadic median 1} to find $Q_0(\alpha) \in \mathcal{D}_{m}\big(R(\gamma_0)\big)$ with $0\leq \alpha \leq 1/2$ such that
    \begin{align}
        M_{r_0}\big(f,R(\gamma_0)\big) \leq M_{r_0}\big(f,Q_0(\alpha)\big), \label{eq: median chain r median}
    \end{align}
    and Lemma \ref{lem: dyadic median}\ref{item: dyadic median 2} to find $S(\beta) \in \mathcal{D}_{m}\big(P(\gamma_0)\big)$ with $0\leq \beta \leq 1/2$ such that 
    \begin{align}
        M_{s_0}\big(f,S(\beta)\big) \leq M_{s_0}\big(f,P(\gamma_0)\big). \label{eq: median chain s median}
    \end{align}
    
    Note that both $Q_0(\alpha)$ and $S(\beta)$ are dyadic rectangles of order $m$ of rectangles $R(\gamma_0)$ and $P(\gamma_0)$ respectively. Since $R(\gamma_0)$ and $P(\gamma_0)$ have the same side lengths, by Lemma \ref{lem: dyadic m properties}\ref{item: dyadic m properties similarity}\ref{item: dyadic m properties size} we have $\beta = \alpha$, and
    \begin{align}
        \hat{L}_x = l_x\big(Q_0(\alpha)\big) = l_x\big(S(\alpha)\big) = 2^{-md}L_x \label{eq: median chain lx}
    \end{align}
    and
    \begin{align}
         2^{-mdp-1}L_t \leq \hat{L}_t = l_t\big(Q_0(\alpha)\big ) = l_t\big(S(\alpha)\big)\leq 2^{-mdp +1}L_t. \label{eq: median chain lt}
    \end{align}
    In particular, we can write
    \begin{align*}
        S(\alpha) = Q_0(\alpha) + (\hat{\xi} \hat{L}_x, \sigma \hat{\tau}\hat{L}_t),
    \end{align*}
    where $\hat{\xi}= (\hat{\xi}_1,\dots,\hat{\xi}_n) \in \R^n$ and $\hat{\tau} \in \R$. Since $Q_0(\alpha) \subseteq R(\gamma_0)$ and $S(\alpha) \subseteq P(\gamma_0)$, while there is some time-lag between $R(\gamma_0)$ and $P(\gamma_0)$, recall $\tau >1$, we also have $\hat{\tau} >1$.
    
    We construct a chain of rectangles from $Q_0(\alpha)$ to $S(\alpha)$ by recursively defining
    \begin{align}
        Q_{i+1}(\alpha) = Q_i^{\theta}(\alpha) + (\xi_{i}\hat{L}_x,\sigma \tau_i\hat{L}_t) =Q_i(\alpha) + \big(\xi_i\hat{L}_x,(\theta + \sigma \tau_i)\hat{L}_t\big), \label{eq: median chain recursion}
    \end{align}
    where $\xi_i = (\xi_{i,1},\dots,\xi_{i,n})\in \R^n$ and $\tau_i >1$ for every $i\in \N$. These coefficients are fixed later. Then, we make sure that $Q_{N}^\theta(\alpha) =S(\alpha)$ for some $N \in \N$ yet to be fixed. It follows from \eqref{eq: median chain recursion} that we can write
    \begin{align*}
        Q_{N}^{\theta}(\alpha) &= Q_{N}(\alpha) +(0,\theta \hat{L}_t)\\
        &= Q_0(\alpha) +(0,\theta \hat{L}_t) + \sum_{i=0}^{N-1} \big( \xi_{i}\hat{L}_x, (\theta +\sigma \tau_i)\hat{L}_t \big) \\
        &=Q_0(\alpha) + \bigg(\sum_{i=0}^{N-1} \xi_{i}\hat{L}_x, (N+1)\theta \hat{L}_t + \sigma \sum_{i=0}^{N-1} \tau_i\hat{L}_t\bigg).
    \end{align*}
    On the other hand, recall
    \begin{align*}
        S(\alpha) = Q_0(\alpha) + (\hat{\xi} \hat{L}_x, \sigma \hat{\tau}\hat{L}_t),
    \end{align*}
    thus, we get equations
    \begin{align*}
        \hat{\xi} = \sum_{i=0}^{N-1} \xi_{i}, \quad \text{and} \quad \sigma \hat{\tau} = (N+1)\theta + \sigma \sum_{i=0}^{N-1} \tau_i.
    \end{align*}
    It is straightforward to check that we can solve to above by setting
    \begin{align}
        \xi_{i,k} = \frac{\hat{\xi}_k}{N} \quad \text{and} \quad \tau_i = \frac{\hat{\tau}}{N} - \frac{N+1}{N}|\theta| \label{eq: median chain set variables}
    \end{align}
    for every $k = 1,\dots, n$ and $i =0,\dots,N-1$.
    
    Fix $\varepsilon_{\textnormal{max}} = 1 - (1-\rho)^{1/(n+1)} \in (0,1)$. To make sure that the medians between the consecutive elements of the chain $\big\{Q_i(\alpha)\big\}_{i=0}^N$ are comparable, we limit
    \begin{align}
        \lVert\xi_{i}\rVert_\infty< \varepsilon_{\textnormal{max}}\quad \text{and} \quad 0 \leq \tau_i < \varepsilon_{\textnormal{max}}. \label{eq: median chain correctin boundary}
    \end{align}
    for each $i = 0,\dots,N-1$, where $\varepsilon_{\textnormal{max}} \in (0,1)$. We show that with this choice we can guarantee that the rectangles $Q_i^\theta(\alpha)$ and $Q_{i+1}(\alpha)$ for any $i= 0,\dots,N-1$ overlap enough for the medians to be comparable. By \eqref{eq: median chain recursion} and \eqref{eq: median chain correctin boundary}, we have
    \begin{align*}
            |Q_{i+1}(\alpha) \setminus  Q_{i}^\theta(\alpha)| &= |Q_{i+1}(\alpha)|-(1-\tau_i)\hat{L}_t\prod_{k=1}^{n}\big(1-|\xi_{i,k}|\big)\hat{L}_x \\
            &< |Q_{i+1}(\alpha)|-(1-\varepsilon_{\textnormal{max}})^{n+1}\hat{L}_t \hat{L}_x^n \\
            &= |Q_{i+1}(\alpha)| - (1-\rho)|Q_{i+1}(\alpha)|  \\ 
            &\leq (r_0-s_0)|Q_{i+1}(\alpha)|,
    \end{align*}
    where recall $r_0-s_0 \geq \rho$. Consequently, using the above and Lemma \ref{lem: median basics}\ref{item: median basics median} yields
    \begin{align*}
        \begin{split}\big|Q_{i+1}(\alpha) \cap \big\{f < M_{s_0}\big(f,Q_i^\theta(\alpha)\big) \big\}\big| &\leq |Q_{i+1}(\alpha) \setminus Q_{i}^\theta(\alpha)| \\
        &\phantom{=}+ \big|Q_{i+1}(\alpha) \cap Q_{i}^\theta(\alpha) \cap \big\{f < M_{s_0}\big(f,Q_i^\theta(\alpha)\big) \big\}\big|
        \end{split}\\
        &< (r_0-s_0)|Q_{i+1}(\alpha)| + \big|Q_{i}^\theta(\alpha) \cap \big\{f < M_{s_0}\big(f,Q_i^\theta(\alpha)\big) \big\}\big| \\
        &\leq (r_0-s_0)|Q_{i+1}(\alpha)| + s_0|Q_{i+1}^\theta(\alpha)| \\
        &= r_0|Q_{i+1}(\alpha)|,
    \end{align*}
    which by the definition of the $r$-median implies that
    \begin{align*}
        M_{s_0}\big(f,Q_i^\theta(\alpha)\big) \leq M_{r_0}\big(f,Q_{i+1}(\alpha)\big).
    \end{align*}
    Using \eqref{eq: median chain initial} to $Q_i(\alpha)$ and the previous inequality, we get
    \begin{align*}
        M_{r_0}\big(f,Q_{i}(\alpha)\big) \leq C_0 M_{s_0}\big(f,Q_i^\theta(\alpha)\big) \leq C_0 M_{r_0}\big(f,Q_{i+1}(\alpha)\big).
    \end{align*}
    Recursively applying the above together with \eqref{eq: median chain r median}, \eqref{eq: median chain s median} and \eqref{eq: median chain initial}, we have
    \begin{align}
        \begin{split}
        M_{r_0}\big(f,R(\gamma_0)\big) &\leq M_{r_0}\big(f,Q_0(\alpha)\big) \leq C_0^{N} M_{r_0}\big(f,Q_{N}(\alpha)\big) \\
        &\leq C_0^{N+1}M_{s_0}\big(f,Q_{N}^\theta(\alpha)\big)\\
        &= C_0^{N+1}M_{s_0}\big(f,S(\alpha)\big)\\
        &\leq C_0^{N+1} M_{s_0}\big(f,P(\gamma_0)\big).
        \end{split}\label{eq: median chain link}
    \end{align}

    To complete the proof, we must still fix $N$ in \eqref{eq: median chain link} and show that it is uniformly bounded. Define a new integer
    \begin{align}
        N_1 = \max\bigg\{ \Big\lceil C_1^\frac{p}{p-1}\Big\rceil +1, \bigg\lceil\frac{|\theta|}{ \varepsilon_{\textnormal{max}}} \bigg\rceil \bigg\} \geq 1, \label{eq: median chain N1}
    \end{align}
    where  $C_1 = 2^d (\kappa+1) \varepsilon_{\textnormal{max}}^{-1}\big(4 |\theta|(\theta_1-1)^{-1}\big)^\frac{1}{p} >0$ and fix $m$ such that
    \begin{align}
        m  = \bigg\lceil \frac{1}{dp} \log_2\bigg( 2\cdot \frac{(N_1+1)|\theta|}{\theta_1-1}\bigg)\bigg\rceil. \label{eq: median chain m}
    \end{align}
    Observe first that \eqref{eq: median chain N1} and \eqref{eq: median chain m} imply
    \begin{align*}
        N_1 > C_1N_1^\frac{1}{p}\geq 2^d\frac{\kappa+1}{\varepsilon_{\textnormal{max}}}\Big(2\cdot\frac{(N_1+1)|\theta|}{\theta_1 -1}\Big)^\frac{1}{p} \geq 2^{md}\frac{\kappa+1}{\varepsilon_{\textnormal{max}}}.
    \end{align*}
    Reordering the above and substituting \eqref{eq: median chain lx}  yields
    \begin{align*}
        \varepsilon_{\textnormal{max}} > 2^{md}\frac{\kappa +1}{N_1}= \frac{\kappa +1}{N_1} \frac{L_x}{\hat{L}_x}.
    \end{align*}
    Since $Q_0(\alpha) \subseteq R(\gamma_0)$ and $S(\alpha) \subseteq P(\gamma_0)$, it follows that the spatial distance between $Q_0(\alpha)$ and $S(\alpha)$ has an upper bound, that is,
    \begin{align*}
        \hat{L}_x\lVert \hat{\xi} \rVert_\infty = \lVert \hat{\xi}\hat{L}_x \rVert_\infty \leq \lVert \xi L_x \rVert_\infty + L_x \leq (\kappa+1) L_x,
    \end{align*}
    where  we used the fact that $\lVert \xi \rVert_\infty \leq \kappa$. We restrict $N \geq N_1$, and use \eqref{eq: median chain set variables} to obtain
    \begin{align*}
        \varepsilon_{\textnormal{max}} > \frac{\kappa +1}{N_1} \frac{L_x}{\hat{L}_x} \geq \frac{\lVert \hat{\xi} \rVert_\infty}{N_1} \geq \frac{|\hat{\xi}_k|}{N} = |\xi_{i,k}|
    \end{align*}
    for every $i = 0,\dots,N-1$ and $k = 1,\dots,n$, which confirms that $N$ satisfies \eqref{eq: median chain correctin boundary} for $\xi_{i,k}$.

    On the other hand, \eqref{eq: median chain m} implies
    \begin{align*}
        2\cdot \frac{(N_1+1)|\theta|}{\theta_1-1} \leq 2^{mdp}.
    \end{align*}
    We reorder the above and introduce the factor $\hat{L}_t$, after which we use \eqref{eq: median chain lt} and the fact that $\tau \geq \theta_1$ to have
    \begin{align*}
        (N_1+1)|\theta|\hat{L}_t \leq 2^{mdp-1}(\theta_1-1) \hat{L}_t \leq (\tau-1)L_t \leq \hat{\tau} \hat{L}_t,
    \end{align*}
    where the last inequality follows from the fact that $Q_0(\alpha) \subseteq R(\gamma_0)$ and $S(\alpha) \subseteq P(\gamma_0)$ while there is time-lag between $R(\gamma_0)$ and $P(\gamma_0)$. This means that we can choose the integer $N\geq N_1$ uniquely such that 
    \begin{align}
         (N+1) |\theta| \leq \hat{\tau} < (N+2) |\theta|. \label{eq: median chain N existence}
    \end{align}
    Since $N \geq N_1$, it follows from \eqref{eq: median chain N1} that $N\varepsilon_{\textnormal{max}} \geq |\theta|$. Thus, $\hat{\tau}$ satisfies
    \begin{align*}
          (N +1)|\theta| \leq \hat{\tau} < (N +1)|\theta| +N \varepsilon_{\textnormal{max}}.
    \end{align*}
    Reordering the terms and applying \eqref{eq: median chain set variables} gives
    \begin{align*}
        0 \leq \tau_i =  \frac{\hat{\tau}}{N} - \frac{N+1}{N}|\theta| <\varepsilon_{\textnormal{max}}
    \end{align*}
    for every $i = 0,\dots,N-1$. This confirms that $N$ satisfies \eqref{eq: median chain correctin boundary} for $\tau_{i}$.

    Finally, we derive a uniform upper bound for $N$. Once more, since $Q_0(\alpha) \subseteq R(\gamma_0)$ and $S(\alpha) \subseteq P(\gamma_0)$, we know that the temporal distance between $Q_0(\alpha)$ and $S(\alpha)$ has an upper bound, that is,
    \begin{align*}
        \hat{\tau} \hat{L}_t \leq (\tau +1) L_t \leq  (\theta_2 +1)L_t,
    \end{align*}
    where we used the fact that $\tau \leq \theta_2$. Thus, by \eqref{eq: median chain N existence} we have
    \begin{align*}
        (N+1)|\theta| \hat{L}_t \leq (\theta_2 +1)L_t.
    \end{align*}
    Applying \eqref{eq: median chain lt} and \eqref{eq: median chain m}, we obtain an upper bound
    \begin{align*}
        N &\leq 2^{mdp+1}\frac{\theta_2+1}{|\theta|} -1\\
        &\leq 2^{dp+2}(N_1+1)\frac{\theta_2+1}{\theta_1-1} -1.
    \end{align*}
    Therefore, \eqref{eq: median chain link} can be written as
    \begin{align*}
        M_{r_0}\big(f,R(\gamma_0)\big) \leq C_0^{N+1} M_{s_0}\big(f,P(\gamma_0)\big) = C M_{s_0}\big(f,P(\gamma_0)\big).
    \end{align*}
    where $C(n,p,|\theta|,\rho,\kappa,\theta_1,\theta_2,C_0) = C_0^{N+1}$, finishing the proof.
\end{proof}

The following results of this section heavily relies on Proposition \ref{prop: median chain}. We shall first prove the time-lag invariance of the median $(q,\theta)$-condition. The time-lag invariance is within the initial direction of time for nonzero time-lag, as expected in the parabolic setting.

\begin{corollary} \label{cor: median condition translation}
    Suppose a nonnegative and measurable $f$ satisfies the median $(q,\theta)$-condition for $1\leq q\leq \infty$ and $|\theta|>1$, and denote $\sigma = \textnormal{sgn}(\theta)$. Then, $f$ satisfies the median $(q,\sigma \psi)$-condition for any $\psi >1$.
\end{corollary}

\begin{proof}
    Let $1\leq q\leq \infty$ and $|\theta| >1$, and denote $\sigma = \textnormal{sgn}(\theta)$. If $1<q< \infty$, fix $0<s_0<r_0<1$ and $0 < s<r<1$. The median $(q,\theta)$-condition implies that there exists a constant $C_0 >0$ such that 
    \begin{align*}
        M_{r_0}\big(f,R(\gamma_0)\big) \leq \frac{C_0}{(1-r_0)s_0^{q-1}} M_{s_0}\big(f,R^\theta(\gamma_0)\big)
    \end{align*}
    for every parabolic rectangle $R(\gamma_0) \subseteq \Rn$ with any $0 \leq \gamma_0 \leq 1/2$.
    
    If $q = 1$, then  fix $0<r_0<1$ and $0< r<1$ instead. Then, the median $(1,\theta)$-condition would imply
    \begin{align*}
        M_{r_0}\big(f,R(\gamma_0)\big) \leq \frac{C_0}{1-r_0}M_{0}\big(f,R^\theta(\gamma_0)\big)
    \end{align*}
    for every parabolic rectangle $R(\gamma_0) \subseteq \Rn$ with any $0 \leq \gamma_0 \leq 1/2$. 

    Finally, if $q = \infty$, then fix $0<s_0 <r_0 <1$ and $s_0<r<1$. The median $(\infty,\theta)$-condition then implies  
    \begin{align*}
        M_{r_0}\big(f,R(\gamma_0)\big) \leq \frac{C_0}{1-r_0}M_{s_0}\big(f,R^\theta(\gamma_0)\big)
    \end{align*}
    for every parabolic rectangle $R(\gamma_0) \subseteq \Rn$ with any $0 \leq \gamma_0 \leq 1/2$
    
    In all cases, that is, for our arbitrary $1\leq q <\infty$ we obtain a reverse median inequality, that is,
    \begin{align}
        M_{r_0}\big(f,R(\gamma_0)\big) \leq C_1 M_{s_0}\big(f,R^\theta(\gamma_0)\big)\label{eq: median condition translation reverse median}
    \end{align}
    for every parabolic rectangle $R(\gamma_0) \subseteq \Rn$ with any $0 \leq \gamma_0 \leq 1/2$. Here $0< s_0<1$ if $1<q\leq \infty$, and $s_0 = 0$ if $q = 1$. Also $C_1 = C_0(1-r_0)^{-1}s_0^{1-q}$ if $1 <q<\infty$, and $C_1 = C_0(1-r_0)^{-1}$ if $q=1$ or $q = \infty$.
    
    We shall then fix $R(\gamma_0)$ and $ R^{\sigma\psi}(\gamma_0)$ for $\psi>1$. Moreover, write $L_x= l_x\big(R(\gamma_0)\big)$, $L_t = l_t\big(R(\gamma_0)\big)$ for short. Take $m \in \N$ defined by
    \begin{align}
        m = \bigg\lceil\frac{1}{dp}\log_2\Big(\frac{2|\theta|}{\psi -1}\Big) +1 \bigg\rceil +1. \label{eq: median condition translation m}
    \end{align}
    By Lemma \ref{lem: dyadic median}, there exists $P(\alpha) \in \mathcal{D}_m\big(R(\gamma_0)\big)$ and $Q(\beta) \in \mathcal{D}_m\big(R^{\sigma \psi}(\gamma_0)\big)$ such that
    \begin{align}
        M_r\big(f,R(\gamma_0)\big) \leq M_r\big(f,P(\alpha)\big) \quad \textnormal{and} \quad M_s\big(f,Q(\beta)\big) \leq M_s\big(f,R^{\sigma\psi}(\gamma_0)\big). \label{eq: median condition translation m layer}
    \end{align}
    Note that both $P(\alpha)$ and $Q(\beta)$ are dyadic rectangles of order $m$ from the rectangles $R(\gamma_0)$ and $R^{\sigma\psi}(\gamma_0)$ respectively. Since $R(\gamma_0)$ and $R^{\sigma\psi}(\gamma_0)$ have the same side lengths, by Lemma \ref{lem: dyadic m properties}\ref{item: dyadic m properties similarity}\ref{item: dyadic m properties size} we have $\beta = \alpha$ and
    \begin{align}
        \hat{L}_x = l_x\big(P(\alpha)\big) = l_x\big(Q(\alpha)\big) = 2^{-md}L_x, \label{eq: median condition translation lx}
    \end{align}
    and
    \begin{align}
         2^{-mdp-1}L_t \leq \hat{L}_t = l_t\big(P(\alpha)\big ) = l_t\big(Q(\alpha)\big)\leq 2^{-mdp +1}L_t. \label{eq: median condition translation lt}
    \end{align}
    
    Since $P(\alpha) \subseteq R(\gamma_0)$ and $Q(\alpha) \subseteq R^{\sigma\psi}(\gamma_0)$, while there is some time-lag between $R(\gamma_0)$ and $R^{\sigma\psi}(\gamma_0)$, recall $\psi >1$, we can write
    \begin{align*}
        Q(\alpha) = P(\alpha) + (\xi \hat{L}_x, \sigma \tau \hat{L}_t),
    \end{align*}
    or equivalently
    \begin{align}
        Q^{-\theta}(\alpha) = P^{\theta}(\alpha) + (\xi \hat{L}_x, (\sigma \tau -2\theta) \hat{L}_t) = P^{\theta}(\alpha) + (\xi \hat{L}_x, \sigma (\tau -2|\theta|) \hat{L}_t) \label{eq: median condition translation PQ}
    \end{align}
    for $\xi \in \R^n$ and $\tau >1$. Furthermore, since $P(\alpha) \subseteq R(\gamma_0)$ and $Q(\alpha) \subseteq R^{\sigma\psi}(\gamma_0)$, it follows that the spatial shift is bounded by $ \lVert\xi \hat{L}_x\rVert_\infty \leq L_x$, implying $\lVert\xi\rVert_\infty \leq 2^{md}$ by \eqref{eq: median condition translation lx}. On the other hand, the temporal shift is bounded by
    \begin{align*}
        (\psi-1) L_t + \hat{L}_t \leq \tau \hat{L}_t \leq (\psi+1) L_t.
    \end{align*}
    By \eqref{eq: median condition translation lt} the estimate above implies
    \begin{align*}
        2^{mdp-1}(\psi-1) +1 \leq \tau \leq 2^{mdp+1}(\psi+1).
    \end{align*}
    The upper and lower bounds of $\tau$, and hence the upper and lower bounds of $\tau- 2|\theta|$ depend only on $d,p,|\theta|$ and $\psi$ by \eqref{eq: median condition translation m}. Crucially, the lower bound satisfies
    \begin{align*}
        \tau- 2|\theta| \geq  2^{mdp-1}(\psi-1) +1 - 2|\theta| >1.
    \end{align*}
    Thus, using the estimates for $\xi$ and $\tau$, and \eqref{eq: median condition translation reverse median} as the setting for Proposition \ref{prop: median chain}, which then applied to \eqref{eq: median condition translation PQ} yields
    \begin{align}
        M_{r_0}\big(f,P^\theta(\alpha)\big) \leq C_1 M_{s_0}\big(f,Q^{-\theta}(\alpha)\big) \label{eq: median condition translation chain}
    \end{align}
    for a constant $C_1 = C_1(n,p,|\theta|,r_0-s_0,\psi,C_0)>0$.

    We proceed with the proof by using the median $(q,\theta)$-condition on $P(\alpha)$ and $Q(\alpha)$, while also applying \eqref{eq: median condition translation m layer}, Lemma \ref{lem: median basics}\ref{item: median basics monotonicity} and \eqref{eq: median condition translation chain}. We study the cases $q = 1$, $1<q<\infty$ and $q= \infty$ separately. If $1<q< \infty$, we have
    \begin{align}
        \begin{split}
        M_r\big(f,R(\gamma_0)\big) &\leq  M_{r}\big(f,P(\alpha)\big) \leq M_{\max\{r,(1+r_0)/2\}}\big(f,P(\alpha)\big)\\
        &\leq \frac{C_0}{\big(1-\max\{r,\frac{1+r_0}{2}\}\big)r_0^{q-1}}M_{r_0}\big(f,P^\theta(\alpha)\big) \\
        &\leq \frac{2C_0C_1}{(1-r)(1-r_0)r_0^{q-1}} M_{s_0}\big(f,Q^{-\theta}(\alpha)\big),
        \end{split} \label{eq: median condition translation q split}
    \end{align}
    where observe that $r_0 < \max\{r,(1+r_0)/2\}$ and $1-\max\{r,\frac{1+r_0}{2}\} \geq (1-r)(1-r_0)/2$. 
    
    For the case $q =1$, the same argument yields
    \begin{align}
        M_r\big(f,R(\gamma_0)) \leq \frac{2C_0C_1}{(1-r)(1-r_0)} M_{s_0}\big(f,Q^{-\theta}(\alpha)\big). \label{eq: median condition translation q=1 split}
    \end{align}
    Recall that in this case when $q =1$, we have set $s_0 = 0$. We apply in this case Lemma \ref{lem: median basics}\ref{item: median basics monotonicity}, the median $(1,\theta)$-condition and \eqref{eq: median condition translation m layer} on \eqref{eq: median condition translation q=1 split} which results in
    \begin{align*}
        M_r\big(f,R(\gamma_0)) &\leq \frac{2C_0 C_1}{(1-r)(1-r_0)} M_{s_0}\big(f,Q^{-\theta}(\alpha)\big) \\
        &\leq \frac{2C_0 C_1}{(1-r)(1-r_0)} M_{r_0}\big(f,Q^{-\theta}(\alpha)\big) \\
        &\leq \frac{2C_0^2 C_1}{(1-r)(1-r_0)^2} M_{s_0}\big(f,Q(\alpha)\big) \\
        &\leq \frac{C}{1-r} M_{0}\big(f,R^{\sigma \psi}(\gamma_0)\big),
    \end{align*}
    where $C = 2C_0^2 C_1 (1-r_0)^{-2}$. This shows that $f$ satisfies the median $(1,\sigma\psi)$-condition. 

    For the case $q = \infty$, we still apply the same argument. We obtain
    \begin{align*}
        M_r\big(f,R(\gamma_0)\big) &\leq \frac{2C_0C_1}{(1-r)(1-r_0)} M_{s_0}\big(f,Q^{-\theta}(\alpha)\big)\\
        &\leq \frac{2C_0C_1}{(1-r)(1-r_0)} M_{r_0}\big(f,Q^{-\theta}(\alpha)\big) \\
        &\leq \frac{2C_0C_1}{(1-r)(1-r_0)} M_{r_0}\big(f,Q(\alpha)\big) \\
        &\leq \frac{C}{1-r} M_{r_0}\big(f,R^{\sigma\psi}(\gamma_0)\big),
    \end{align*}
    where $C = 2C_0C_1(1-r_0)^{-1}$, which shows that $f$ satisfies the median $(\infty,\sigma\psi)$-condition.
    
    Then, let us return back to the case $1<q<\infty$ with $s_0>0$ fixed. We apply the median $(q,\theta)$-condition, Lemma \ref{lem: median basics}\ref{item: median basics monotonicity} and \eqref{eq: median condition translation m layer} on \eqref{eq: median condition translation q split} which results in
    \begin{align*}
        M_r\big(f,R(\gamma_0)) &\leq \frac{2C_0 C_1}{(1-r)(1-r_0)r_0^{q-1}} M_{s_0}\big(f,Q^{-\theta}(\alpha)\big)\\
        &\leq \frac{2C_0^2 C_1}{(1-r)(1-r_0)r_0^{q-1}(1-s_0)\big(\min\{s,s_0/2\}\big)^{q-1}} M_{\min\{s,s_0/2\}}\big(f,Q(\alpha)\big)\\
        &\leq \frac{2^qC_0^2 C_1}{(1-r)(1-r_0)r_0^{q-1}(1-s_0)s_0^{q-1}s^{q-1}} M_{s}\big(f,Q(\alpha)\big)\\
        &\leq \frac{C}{(1-r)s^{q-1}} M_{s}\big(f,R^{\sigma \psi}(\gamma_0)\big),
    \end{align*}
    where $C = 2^qC_0^2 C_1\big((1-s_0)(1-r_0)\big)^{-1}(r_0s_0)^{1-q}$. Thus, $f$ satisfies the median $(q,\sigma\psi)$-condition for $1<q< \infty$ too, finishing the proof.
\end{proof}

As another corollary, the time-lag invariance, that is, Corollary \ref{cor: median condition translation} allows us to restrain the median $(q,\theta)$-condition to a sequential limiting version.
\begin{corollary} \label{cor: truncation}
    Let $1 < q <\infty$ and $|\theta|>1$. A nonnegative and measurable $f$ satisfies the median $(q,\theta)$-condition if and only if there exist constants $C_1,C_2,c_1,c_2>0$ and sequences $\{r_i\}_{i\in \N}$, $r_i \rightarrow 1$ and  $\{s_i\}_{i\in \N}$, $s_i \rightarrow 0$ such that $0<s_0<r_0<1$, $1-r_{i}\leq c_1(1-r_{i+1})$, $s_{i} \leq c_2 s_{i+1}$ and
    \begin{align}
        M_{r_i}\big(f,R(\gamma_0)\big)\leq  \frac{C_1}{1-r_i}M_{s_0}\big(f,R^\theta(\gamma_0)\big) \label{eq: truncation 1}
    \end{align}
    and
    \begin{align}
        M_{r_0}\big(f,R(\gamma_0)\big)\leq  \frac{C_2}{s_i^{q-1}}M_{s_i}\big(f,R^\theta(\gamma_0)\big) \label{eq: truncation 2}
    \end{align}
    for every $i\in \N$ and for every parabolic rectangle $R(\gamma_0) \subseteq \Rn$ with any $0\leq \gamma_0\leq 1/2$. Moreover, if $q= 1$ or $q = \infty$, then remove \eqref{eq: truncation 2} and the sequence $\{s_i\}_{i\in \N}$, and set $s_0 = 0$ if $q=1$ and $0<s_0<1$ if $q = \infty$ for the equivalence.
\end{corollary}
\begin{proof}
    The first direction is easy. Suppose $1<q<\infty$ and $|\theta| >1$. Fix $0<s_0<r_0<1$ and choose sequences $s_i = 2^{-i}s_0$ and $r_i = 1- 2^{-i}(1-r_0)$ for every $i \in \N$. These sequences are clearly appropriate for the statement. Now, since $f$ satisfies the median $(q,\theta)$-condition there exists $C>0$ such that
    \begin{align*}
        M_{r_i}\big(f,R(\gamma_0)\big)\leq  \frac{C}{(1-r_i)s_0^{q-1}}M_{s_0}\big(f,R^\theta(\gamma_0)\big) =  \frac{C_1}{1-r_i}M_{s_0}\big(f,R^\theta(\gamma_0)\big)
    \end{align*}
    and
    \begin{align*}
         M_{r_0}\big(f,R(\gamma_0)\big)\leq  \frac{C}{(1-r_0) s_i^{q-1}}M_{s_i}\big(f,R^\theta(\gamma_0)\big) = \frac{C_2}{ s_i^{q-1}}M_{s_i}\big(f,R^\theta(\gamma_0)\big)
    \end{align*}
    for every parabolic rectangle $R(\gamma_0) \subseteq \Rn$ with $0 \leq \gamma_0 \leq 1/2$. Also $C_1 = C s_0^{1-q}$ and $C_2 = C(1-r_0)^{-1}$. For $q = 1$ or $q = \infty$, perform the same steps but discard the sequence $\{s_i\}_{i\in\N}$, set $C_1 = C(1-r_0)^{-1}$ and fix $0=s_0<r_0<1$ if $q = 1$ and $0<s_0<r_0<1$ if $q= \infty$, which finishes the first direction.

    For the other direction, let $1\leq q\leq \infty$, and fix $0<s<r<1$ and a parabolic rectangle $R(\gamma_0) \subseteq \Rn$ with $0 \leq \gamma_0 \leq 1/2$. Since $s_i \rightarrow 0$ and $r_i \rightarrow 1$, it follows that there exists the smallest indices $j,k \in \N$ such that
    \begin{align*}
        s > s_{j+1} \quad \textnormal{and} \quad r < r_{k+1}.
    \end{align*}
    From the definition of $j$ and $k$, it follows that $s\leq s_j$ or $j = 0$ and $s>s_0$, and $r\geq r_k$ or $k = 0$ and $r<r_0$. Consequently, we have
    \begin{align}
         \frac{1}{s_j^{q-1}}\leq \frac{1}{s_0^{q-1} s^{q-1}} \quad \textnormal{and} \quad \frac{1}{1-r_k}\leq \frac{1}{(1-r)(1-r_0)}. \label{eq: truncation jk}
    \end{align}
    
    Then, we estimate the medians using Lemma \ref{lem: median basics}\ref{item: median basics monotonicity},  \eqref{eq: truncation 1}, the fact that $(1-r_{k})\leq c_1(1-r_{k+1})$ and \eqref{eq: truncation jk}. We obtain
    \begin{align}
        \begin{split}
        M_{r}\big(f,R(\gamma_0)\big) &\leq  M_{r_{k+1}}\big(f,R(\gamma_0)\big) \leq\frac{C_1}{1-r_{k+1}}M_{s_0}\big(f,R^\theta(\gamma_0)\big)\\
        &\leq c_1\frac{C_1}{1-r_k}M_{s_0}\big(f,R^\theta(\gamma_0)\big) \\
        &\leq c_1\frac{ C_1}{(1-r)(1-r_0)}M_{s_0}\big(f,R^\theta(\gamma_0)\big).
        \end{split} \label{eq: truncation median estimate}
    \end{align}
    If $q  =1$, then $s_0=0$, and if $q= \infty$, then $0<s_0<1$. In both scenarios we are already done by setting $C = c_1C_1(1-r_0)^{-1}$ and allowing $s_0<r<1$. Thus, we may assume $1<q<\infty$. Apply firstly Lemma \ref{lem: median basics}\ref{item: median basics monotonicity} and \eqref{eq: truncation 2} on  \eqref{eq: truncation median estimate} resulting in
    \begin{align*}
        M_{r}\big(f,R(\gamma_0)\big) &\leq c_1\frac{ C_1}{(1-r)(1-r_0)}M_{s_0}\big(f,R^\theta(\gamma_0)\big) \\
        &\leq c_1\frac{ C_1}{(1-r)(1-r_0)}M_{r_0}\big(f,R^\theta(\gamma_0)\big)\\
        &\leq c_1\frac{C_1C_2}{(1-r)(1-r_0)s_{j+1}^{q-1}}M_{s_{j+1}}\big(f,R^{2\theta}(\gamma_0)\big).
    \end{align*}
    Furthere apply the fact that $s_{j} \leq c_2s_{j+1}$, \ref{lem: median basics}\ref{item: median basics monotonicity} and \eqref{eq: truncation jk}, which gives
    \begin{align*}
         M_{r}\big(f,R(\gamma_0)\big) &\leq c_1\frac{C_1C_2}{(1-r)(1-r_0)s_{j+1}^{q-1}}M_{s_{j+1}}\big(f,R^{2\theta}(\gamma_0)\big)\\
         &\leq c_1c_2\frac{C_1C_2}{(1-r)(1-r_0) s_j^{q-1}}M_{s}\big(f,R^{2\theta}(\gamma_0)\big)\\
         &\leq \frac{C}{(1-r)s^{q-1}}M_{s}\big(f,R^{2\theta}(\gamma_0)\big),
    \end{align*}
    where $C = c_1c_2 C_1C_2(1-r_0)^{-1}s_0^{1-q}$. Therefore, $f$ satisfies the median $(q,2\theta)$-condition, and by Corollary \ref{cor: median condition translation} also the median $(q,\theta)$-condition for $1<q<\infty$, finishing the proof.
\end{proof}

Finally, we show a doubling result for medians, which follows from the parabolic reverse median inequality. The median doubling is somewhat inspired by the doubling properties of weakly porous sets, see \cite{ALMV24,mudarra2025weak,GomezVargas2026}.  We have chosen to use the dyadic version of the doubling property.
\begin{corollary}\label{cor: median doubling}
    Let $0< s_0<r_0<1$ and $|\theta|>1$ with $0<\rho \leq r_0-s_0<1$ and $\sigma = \textnormal{sgn}(\theta)$. Suppose $f$ is nonnegative and measurable, and there exists a constant $C_0>0$ such that
    \begin{align}
        M_{r_0}\big(f,R(\gamma_0)\big) \leq C_0 M_{s_0}\big(f,R^\theta(\gamma_0)\big) \label{eq: median doubling reverse median}
    \end{align}
    for every parabolic rectangle $R(\gamma_0) \subseteq \Rn$ with any $0\leq \gamma_0 \leq 1/2$. Then, for every $1<\theta_1 \leq \psi \leq \theta_2 <\infty$ there exists a doubling constant $C_{\textnormal{d}} >0$ such that
    \begin{align*}
        M_{r_0}\big(f,P(\alpha)\big) \leq C_{\textnormal{d}} M_{s_0}\big(f,R^{\sigma\psi}(\gamma)\big)
    \end{align*}
    for any pair of parabolic rectangles $R(\gamma_0)\subseteq \Rn$ and $P(\alpha) \in \mathcal{D}_1\big(R(\gamma_0)\big)$. In particular, $C_{\textnormal{d}} = C_{\textnormal{d}}(n,p,|\theta|,\rho, \theta_1,\theta_2, C_0)$.
\end{corollary}

\begin{proof}
    Let $0< s_0<r_0<1$ and $|\theta|>1$ with $0<\rho \leq r_0-s_0<1$ and $\sigma = \textnormal{sgn}(\theta)$. Fix $R(\gamma_0), R^{\sigma\psi}(\gamma_0)\subseteq \Rn$ for $1 < \theta_1 \leq \psi \leq \theta_2 <\infty$, and write $L_x= l_x\big(R(\gamma_0)\big)$, $L_t = l_t\big(R(\gamma_0)\big)$ for short. We also fix $P(\alpha) \in \mathcal{D}_1\big(R(\gamma_0)\big)$ with $0 \leq \alpha \leq 1/2$. By Lemma \ref{lem: dyadic median}\ref{item: dyadic median 2}, there exists $Q(\beta) \in \mathcal{D}_1\big(R^{\sigma\psi}(\gamma_0)\big)$ with $0 \leq \beta \leq 1/2$ such that
    \begin{align}
        M_{s_0}\big(f,Q(\beta)\big) \leq M_{s_0}\big(f,R^{\sigma\psi}(\gamma_0)\big). \label{eq: median doubling m layer}
    \end{align}
    Since $R(\gamma_0)$ and $R^{\sigma\psi}(\gamma_0)$ have the same side lengths, by Lemma \ref{lem: dyadic m properties}\ref{item: dyadic m properties similarity}\ref{item: dyadic m properties size} we have $\alpha = \beta$, and 
    \begin{align}
        \hat{L}_x = l_x\big(P(\alpha)\big) = l_x\big(Q(\alpha)\big) = 2^{-d}L_x \label{eq: median doubling Lx}
    \end{align}
    and 
    \begin{align}
        2^{-dp -1} L_t\leq \hat{L}_t = l_t\big(P(\alpha)\big) = l_t\big(Q(\alpha)\big) \leq 2^{-dp +1 }L_t. \label{eq: median doubling Lt}
    \end{align}

    Since $P(\alpha) \subseteq R(\gamma_0)$ and $Q(\alpha) \subseteq R^{\sigma\psi}(\gamma_0)$, while there is time-lag between $R(\gamma_0)$ and $R^{\sigma\psi}(\gamma_0)$, recall $\psi >1$, we can write
    \begin{align}
        Q(\alpha) = P(\alpha) + (\xi \hat{L}_x, \sigma\tau \hat{L}_t) \label{eq: median doubling PQ}
    \end{align}
    for $\xi \in \R^n$ and $\tau \in \R$. Furthermore, it follows that the spatial shift is bounded by $ \lVert\xi \hat{L}_x\rVert_\infty \leq L_x$, and implying $\lVert\xi\rVert_\infty \leq 2^{d}$ by \eqref{eq: median doubling Lx}. On the other hand, since there is time-lag between $R(\gamma_0)$ and $R^{\sigma\psi}(\gamma_0)$, the temporal shift is bounded by
    \begin{align*}
        (\psi-1) L_t + \hat{L}_t \leq  \tau \hat{L}_t \leq (\psi +1)L_t,
    \end{align*}
    and recalling $\theta_1 \leq \psi \leq \theta_2$, we get
    \begin{align*}
        (\theta_1-1)L_t + \hat{L}_t \leq \tau \hat{L}_t \leq (\theta_2 +1)L_t.
    \end{align*}
    By \eqref{eq: median doubling Lt} the estimates above imply
    \begin{align*}
        1<2^{dp-1}(\theta_1 -1) +1 \leq \tau \leq 2^{dp+1}(\theta_2 +1).
    \end{align*}
    Crucially, $\tau >1$, thus, using the estimates for $\xi$ and $\tau$, and \eqref{eq: median doubling reverse median} as the setting for Proposition \ref{prop: median chain}, which applied to \eqref{eq: median doubling PQ} yields
    \begin{align*}
        M_{r_0}\big(f,P(\alpha)\big) \leq C_{\textnormal{d}} M_{s_0}\big(f,Q(\alpha)\big)
    \end{align*}
    for a constant $C_{\textnormal{d}} = C_{\textnormal{d}}(n,p,|\theta|,\rho,\theta_1,\theta_2, C_0)$. Naturally, combining the above with \eqref{eq: median doubling m layer} results in
    \begin{align*}
        M_{r_0}\big(f,P(\alpha)\big) \leq C_{\textnormal{d}} M_{s_0}\big(f,R^{\sigma\psi}(\gamma_0)\big),
    \end{align*}
    finishing the proof.
\end{proof}

\section{Parabolic $A_q$ characterization} \label{sec: Aq charact}

\subsection{Necessity of the median condition}
We shall now study the relationship between the median $(q,\theta)$-condition and the $A_q^+(\gamma)$ classes. We shall first demonstrate that the median $(q,\theta)$-condition naturally rises from the parabolic Muckenhoupt condition. We apply an argument based on basic properties of the medians, similarly as in \cite{GomezVargas2026,Pasquariello2025MediansFunctions, lahdelma2026parabolic} for Muckenhoupt distance weights.

\begin{proposition}\label{prop: Aq => median condition}
    Let $1\leq q\leq \infty$, $0< \gamma<1$ and $\theta>1$. If $w \in A_q^+(\gamma) $, then $w$ satisfies the median $(q,\theta)$-condition.
\end{proposition}

\begin{proof}
    Suppose $w \in A_q^+(\gamma)$ with $1\leq q \leq \infty$ and $0< \gamma <1$. Take any parabolic rectangle $R(\gamma_0) \subseteq \Rn$ with $0\leq \gamma_0\leq 1/2$. Now, for any $0<r<1$, by Lemma \ref{lem: median basics}\ref{item: median basics median} it holds that
    \begin{align}
    \begin{split}
        \dashint_{R(\gamma_0)} w\dx\dt &\geq \frac{1}{|R(\gamma_0)|} \int_{R(\gamma_0)\cap\{w \geq M_r(w,R(\gamma_0))\}} w\dx\dt \\
        &\geq \frac{1}{|R(\gamma_0)|} \int_{R(\gamma_0)\cap\{w \geq M_r(w,R(\gamma_0))\}} M_r\big(w,R(\gamma_0)\big)\dx\dt \\
        &\geq (1-r) M_r\big(w,R(\gamma_0)\big).
        \end{split} \label{eq: Aq => median condition}
    \end{align}
    We shall first consider three cases, that is, $q = 1$, $1<q<\infty$ and $q = \infty$. Start with the case $q =1$. Since $w \in A_1^+(\gamma)$, we apply \eqref{eq: Aq => median condition}, Proposition \ref{prop: translation of Aq}, and Lemma \ref{lem: median basics}\ref{item: median basics M0} resulting
    \begin{align*}
        M_r\big(w,R(\gamma_0)\big) &\leq \frac{1}{1-r}\dashint_{R(\gamma_0)} w\dx\dt  \\
        &\leq \frac{C}{1-r} \essinf_{(x,t)\in R^\theta(\gamma_0)}w(x,t) \\
        &= \frac{C}{1-r} M_0\big(w,R^\theta(\gamma_0)\big),
    \end{align*}
    where $C>0$ is a constant independent of $R(\gamma_0)$, $\gamma_0$ and $r$. This proves that $w$ satisfies the median $(1,\theta)$-condition by Definition \ref{def: median condition A1}.
    
    Then, consider the case $1<q<\infty$. Now, for any $0<s<1$, by Lemma \ref{lem: median basics}\ref{item: median basics median} it holds that
    \begin{align*}
    \dashint_{R^\theta(\gamma_0)}w^\frac{1}{1-q}\dx\dt &\geq \frac{1}{|R^\theta(\gamma_0)|} \int_{R^\theta(\gamma_0)\cap \{w\leq M_s(w,R^\theta(\gamma_0))\}} w^\frac{1}{1-q}\dx\dt \\
    &\geq \frac{1}{|R^\theta(\gamma_0)|} \int_{R^\theta(\gamma_0)\cap \{w\leq M_s(w,R^\theta(\gamma_0))\}} M_s\big(w,R(\gamma_0)\big)^\frac{1}{1-q}\dx\dt\\
    &\geq s M_s(w,R^\theta(\gamma_0)\big)^\frac{1}{1-q}.
    \end{align*}
    We raise the above to the power of $q-1$, and then multiply it and \eqref{eq: Aq => median condition} together. Doing so and applying Proposition \ref{prop: translation of Aq}, since $w \in A_q^+(\gamma)$, implies
    \begin{align*}
        &\phantom{=}(1-r)s^{q-1}M_r\big(w,R(\gamma_0)\big) M_s\big(w,R^\theta(\gamma_0)\big)^{-1} \\
        &\leq \dashint_{R(\gamma_0)} w\dx\dt \bigg( \dashint_{R^\theta(\gamma_0)}w^\frac{1}{1-q}\dx\dt \bigg)^{q-1} \leq C,
    \end{align*}
    where $C>0$ is a constant independent of $R(\gamma_0)$, $\gamma_0$, $s$ and $r$. Rearranging the terms, we obtain the desired
    \begin{align*}
        M_r\big(w,R(\gamma_0)\big)\leq  \frac{C}{(1-r)s^{q-1}}M_s\big(w,R^\theta(\gamma_0)\big).
    \end{align*}
    This shows that $w$ satisfies the median $(q,\theta)$-condition by Definition \ref{def: median condition}

    Finally, consider the case $q = \infty$. By the definition of $A_\infty^+(\gamma)$, see \ref{def: median condition Ainfty}, there exists $1\leq q_1 <\infty$ such that $w \in A_{q_1}^+(\gamma)$. Thus, by the previous part, we have for any fixed $0<s_0< 1$ and any $s_0<r<1$ we have
    \begin{align*}
        M_r\big(w,R(\gamma_0)\big)\leq  \frac{C_1}{(1-r)s_0^{q_1-1}}M_{s_0}\big(w,R^\theta(\gamma_0)\big) = \frac{C}{1-r}M_{s_0}\big(w,R^\theta(\gamma_0)\big),
    \end{align*}
    where $C = C_1s_0^{1-q_1}$, and where $C_1$ is a constant independent of $R(\gamma_0)$, $\gamma_0$, $s_0$ and $r$. By Definition \ref{def: median condition Ainfty} this proves that $w$ satisfies the median $(\infty,\theta)$-condition, finishing the proof.
\end{proof}

The median $(q,\theta)$-condition does not characterize the parabolic $A_q^+(\gamma)$ as such. The following simple example shows this by demonstrating that the median $(q,\theta)$-condition does not require local integrability.

\begin{proposition} \label{prop: counter example}
    There exists a function $f: \Rn \to \R$ that satisfies the median $(q_1,\theta)$-condition for every $1\leq q_1 \leq \infty$ and every $\theta \in \R$, while $f$ is not locally integrable. In particular, $f \notin A_{q_2}^+(\gamma)$ for any $1\leq q_2 < \infty$ and any $0< \gamma<1$.
\end{proposition}

\begin{proof}
    We shall write $x = (x_1,x_2,\dots,x_n) \in \R^n$. We show that $f(x,t) = |x_1|^{-1}$ satisfies \eqref{eq: median condition A1} and \eqref{eq: median condition} for any $1< q_1 <\infty$ and $\theta \in \R$. Take a parabolic rectangle $R(\gamma_0) \subseteq \Rn$ with a side length $0<L<\infty$ and $0 \leq \gamma_0 \leq 1/2$. We can write the first spatial coordinates of $R(\gamma_0)$ as $[a,b)$ for $-\infty < a <b <\infty$ such that $b-a = L$.

    Consider $g: z \mapsto|z|^{-1}$ for $z \in \R\setminus\{0\}$ and the interval $(a,b)$. We shall study the median of $g$ over the interval $(a,b)$ by studying three cases. The cases are $0 \leq a < b $, $a<0<b$ and $a<b\leq 0$. However, by the symmetry of $g$ around the origin, the last case need not to be checked since it follows from the first case.
    
    We begin with the first case, that is $0\leq a < b $. Since $g(z)$ is continuous and decreasing when $z>0$, it follows that
    \begin{align*}
        M_{s}\big(g,(a,b)\big) &= \frac{1}{sa + (1-s)b}
    \end{align*}
    for every $0 \leq s <1$. Substituting $0\leq s<r<1$, we obtain
    \begin{align}
        \begin{split}
        M_r\big(g,(a,b)\big) &= \frac{1}{ra + (1-r)b} \leq \frac{1}{1-r}\frac{1}{b} \\
        &\leq \frac{1}{1-r}\frac{1}{sa + (1-s)b} \\
        &=  \frac{1}{1-r} M_s\big(g,(a,b)\big).
        \end{split} \label{eq: counter example 0<a}
    \end{align}

    Then consider the case $a<0<b$. By the symmetry of $g$ around the origin, we may assume without loss of generality that $a = -\hat{a}$ and $0<\hat{a}<b$. Consider thus the interval $(-\hat{a},b)$. Since the interval $(0,b)$ is longer than the interval $(-\hat{a},0)$, the $s$-median has a phase shift when $s = (b-\hat{a})(b+\hat{a})^{-1}$. Again, arguing with the continuity and the radial monotonicity of $g$, we obtain
    \begin{align*}
        M_s\big(g,(-\hat{a} ,b)\big) = \begin{cases}
             \frac{1}{(1-s)b - s \hat{a}}, \quad s < \frac{b-\hat{a}}{b+\hat{a}}\\
             \frac{2}{(1-s)(b+\hat{a})}, \quad s \geq \frac{b-\hat{a}}{b+\hat{a}}
        \end{cases}
    \end{align*}
    for any $0\leq s<1$. We first estimate the case $0\leq s < \frac{b-\hat{a}}{b+\hat{a}}$. We now have an upper bound
    \begin{align*}
        M_s\big(g,(-\hat{a},b)\big) &=\frac{1}{(1-s)b - s \hat{a}} = \frac{1}{1-s}\frac{1}{b - \frac{s}{1-s} \hat{a}} \\
        &\leq \frac{1}{1-s}\frac{1}{b - \frac{b-\hat{a}}{2a} \hat{a}} \\
        &= \frac{1}{1-s}\frac{2}{b+\hat{a}} \\
        &\leq \frac{2}{1-s} \frac{1}{b},
    \end{align*}
    and a lower bound
    \begin{align*}
                M_s\big(g,(-\hat{a},b)\big) = \frac{1}{(1-s)b - s \hat{a}} \geq \frac{1}{(1-s)b}  \geq \frac{1}{b}.
    \end{align*}
    Similar estimates apply when $s \geq \frac{b-\hat{a}}{b+\hat{a}}$ as we have an upper bound
    \begin{align*}
        M_s\big(g,(-\hat{a},b)\big)= \frac{2}{(1-s)(b+\hat{a})} \leq \frac{2}{1-s} \frac{1}{b}
    \end{align*}
    and a lower bound
    \begin{align*}
        M_s\big(g,(-\hat{a},b)\big) =  \frac{2}{(1-s)(b+\hat{a})} \geq \frac{1}{(1-s)b} \geq \frac{1}{b}.
    \end{align*}
    Since the estimates above hold for any $0\leq s<1$, combining them and substituting $0\leq s<r<1$ yields
    \begin{align*}
         M_r\big(g,(a,b)\big) = M_r\big(g,(-\hat{a},b)\big) \leq \frac{2}{1-r} M_s\big(g,(-\hat{a},b)\big) = \frac{2}{1-r} M_s\big(g,(a,b)\big)
    \end{align*}
    for $a < 0< b$. Therefore, by the above and \eqref{eq: counter example 0<a} we obtain 
    \begin{align}
        M_r\big(g,(a,b)\big)  \leq \frac{2}{1-r} M_s\big(g,(a,b)\big) \label{eq: counter example g estimate}
    \end{align}
    for any $-\infty < a < b < \infty$.

    Finally, observe that for the parabolic rectangle $R^\psi(\gamma_0)$ with any translation $\psi \in \R$ we can write 
    \begin{align*}
        \big|\big\{(x,t) \in R^\psi(\gamma_0) \,:\, f(x,t)< \lambda\big\}\big| &=\big|\big\{(x,t) \in R^\psi(\gamma_0) \,:\,  |x_1|^{-1} < \lambda\big\}\big| \\
        &=\big|\big\{x_1 \in [a,b) \,:\, g(x_1) < \lambda\big\}\big| \cdot (1-\gamma_0)L^{n-1+p}\\
        &=\big|\big\{x_1 \in (a,b) \,:\, g(x_1) < \lambda\big\}\big| \cdot (1-\gamma_0)L^{n-1+p},
    \end{align*}
    while the measure of $R^\psi(\gamma_0)$ satisfies
    \begin{align*}
        |R^\psi(\gamma_0)| = (1-\gamma_0)L^{n+p} = (1-\gamma_0)(b-a)L^{n-1+p}.
    \end{align*}
    Working directly with the definition of the $s$-median and factoring out $(1-\gamma_0)L^{n-1+p}$, we have the relationship
    \begin{align*}
        M_s\big(f,R^\psi(\gamma_0)\big) &= \sup\big\{\lambda \in \R \,:\, \big|\{(x,t) \in R^\psi(\gamma_0) \,:\, f(x,t)< \lambda\}\big| \leq s |R^\psi(\gamma_0)|\big\} \\
        &=\sup\big\{\lambda \in \R \,:\,\big|\{x_1 \in (a,b) \,:\, g(x_1) < \lambda\}\big|\leq s(b-a)\big\} \\
        &= M_s\big(g,(a,b)\big)
    \end{align*}
    for every $0\leq s<1$ and every $\psi \in \R$. Substituting $s= 0$ and the above to \eqref{eq: counter example g estimate} with values  $\psi_1 = 0$ and $\psi_2 = \theta$, we have
    \begin{align*}
        M_r\big(f,R(\gamma_0)\big) \leq \frac{2}{1-r} M_0\big(f,R^\theta(\gamma_0)\big),
    \end{align*}
    proving that $f$ satisfies the median $(1,\theta)$-condition by Definition \ref{def: median condition A1}.
    
    On the other hand, by if we let $0<s<1$, we clearly get
    \begin{align*}
        M_r\big(f,R(\gamma_0)\big) \leq \frac{2}{(1-r)s^{q_1-1}} M_s\big(f,R^\theta(\gamma_0)\big),
    \end{align*}
    proving that $f$ satisfies the median $(q_1,\theta)$-condition for $1<q_1<\infty$ too by Definition \ref{def: median condition}. The median $(\infty,\theta)$-condition also follows by fixing $s = s_0$ and restricting $s_0<r<1$ by Definition \ref{def: median condition Ainfty}.
    
    On the other hand, $f$ is not locally integrable in $\Rn$, hence $f\notin A_{q_2}^+(\gamma)$ for any $1\leq q_2 < \infty$ and any $0< \gamma < 1$, finishing the proof.
\end{proof}

\subsection{Median-type Muckenhoupt characterization}
While the property of Definition \eqref{eq: median condition} does not characterize $A_q^+(\gamma)$, see Proposition \ref{prop: counter example}, by encoding the self-improvement property of the Muckenhoupt weights to the statement, see Proposition \ref{prop: reverse hölder} and Proposition \ref{prop: self improvement of Aq}, we are able to derive a characterizing condition. The first direction follows almost the same way as in Proposition \ref{prop: Aq => median condition}, however, one needs to be slightly more careful. The reverse direction is based on summation technique in \cite{ GomezVargas2026}.

We shall next prove Theorem \ref{theo: main Aq} for $1\leq q <\infty$. The case $q = \infty$ is proven in Theorem \ref{theo: Ainfty characterization}. For the median $(q,\theta)$-condition, see Definition \ref{def: median condition} and Definition \ref{def: median condition A1}.

\begin{theorem} \label{theo: Aq characterization}
    Let $1\leq q < \infty$, $0< \gamma<1$ and $\theta>1$. Then, $w \in A_q^+(\gamma) $ if and only if $w^{1+\delta}$ satisfies the median $(q,\theta)$-condition for some $\delta>0$.
\end{theorem}

\begin{proof}
    We start with the first direction. Suppose $w \in A_q^+(\gamma)$ with $1\leq q<\infty$ and $0< \gamma <1$. Take $0<s<r<1$ and $\theta>1$ and fix a parabolic rectangle $R(\gamma_0) \subseteq \Rn$ with $0\leq \gamma_0\leq 1/2$. 
    
    We start by studying the integral average of $w$. By the reverse Hölder's inequality of the parabolic $A_q^+(\gamma)$, that is Proposition \ref{prop: reverse hölder} and by Lemma \ref{lem: median basics}\ref{item: median basics median}, we have
    \begin{align}
        \begin{split}
        \dashint_{R^\theta(\gamma_0)} w\dx\dt &\geq c\bigg(\dashint_{R(\gamma_0)}w^{1+\delta_0}\dx\dt\bigg)^{\frac{1}{1+\delta_0}} \\
        &\geq c\bigg(\frac{1}{|R(\gamma_0)|} \int_{R(\gamma_0)\cap\{w \geq M_r(w,R(\gamma_0))\}} w^{1+\delta_0}\dx\dt\bigg)^{\frac{1}{1+\delta_0}} \\
        &\geq c\bigg(\frac{1}{|R(\gamma_0)|} \int_{R(\gamma_0)\cap\{w \geq M_r(w,R(\gamma_0))\}} M_r\big(w,R(\gamma_0)\big)^{1+\delta_0}\dx\dt\bigg)^{\frac{1}{1+\delta_0}}\\
        &\geq c (1-r)^{\frac{1}{1+\delta_0}} M_r\big(w,R(\gamma_0)\big) \\
        &\geq c (1-r)^{\frac{1}{1+\delta}} M_r\big(w,R(\gamma_0)\big)
        \end{split} \label{eq: Aq characterization r upper bound}
    \end{align}
    for any $0<\delta\leq \delta_0$, where $\delta_0>0$ is from Proposition \ref{prop: reverse hölder}, and for a constant $c>0$. Both $\delta_0$ and $c$ are independent of $R(\gamma_0)$ and $\gamma_0$.
    
    We shall first consider two cases, that is, $q = 1$ and $1<q<\infty$. First we consider the case $q = 1$. Since $w \in A_1^+(\gamma)$, the following \eqref{eq: Aq characterization r upper bound}, Proposition \ref{prop: translation of Aq} and Lemma \ref{lem: median basics}\ref{item: median basics M0} imply 
    \begin{align*}
        M_r\big(w,R(\gamma_0)\big) &\leq \frac{c^{-1}}{(1-r)^\frac{1}{1+\delta}}\dashint_{R^\theta(\gamma_0)} w\dx\dt  \\
        &\leq \frac{c^{-1} C_0}{(1-r)^\frac{1}{1+\delta}} \essinf_{(x,t)\in R^{2\theta}(\gamma_0)}w(x,t) \\
        &\leq \frac{c^{-1}C_0}{(1-r)^\frac{1}{1+\delta}} M_0\big(w,R^{2\theta}(\gamma_0)\big)
    \end{align*}
    for a constant $C_0>0$ independent of $R(\gamma_0)$ and $\gamma_0$. We raise both sides to the power $1 +\delta$, and using Lemma \ref{lem: median basics}\ref{item: median basics composition}, we obtain
    \begin{align*}
        M_r\big(w^{1+\delta},R(\gamma_0)\big) \leq \frac{C}{1-r} M_0\big(w^{1+\delta},R^{2\theta}(\gamma_0)\big),
    \end{align*}
    where $C = c^{-(1+\delta)}C_0^{1+\delta}$. Thus, $w^{1+\delta}$ satisfies the median $(1,2\theta)$-condition, see Definition \ref{def: median condition A1}, and by Corollary \ref{cor: median condition translation} also the median $(1,\theta)$-condition, proving the first case.

    For the second case, that is, $1<q<\infty$, we choose $\delta$ so small that
    \begin{align}
        (q-\varepsilon-1)(1+\delta) \leq q-1 \label{eq: Aq characterization delta bound}
    \end{align}
    for fixed $\varepsilon >0$ from Proposition \ref{prop: self improvement of Aq} is, that is, $w \in A_{q-\varepsilon}^+(\gamma)$. 
    
    Consider then the second integral in $A_{q-\varepsilon}^+(\gamma)$ condition for $R^\theta(\gamma_0)$ and $R^{2\theta}(\gamma_0)$. Apply Lemma \ref{lem: median basics}\ref{item: median basics median} to obtain
    \begin{align*}
        \dashint_{R^{2\theta}(\gamma_0)}w^\frac{1}{1-q+\varepsilon}\dx\dt &\geq \frac{1}{|R^{2\theta}\gamma_0)|} \int_{R^{2\theta}(\gamma_0)\cap \{w\leq M_s(w, R^{2\theta}(\gamma_0))\}} w^\frac{1}{1-q +\varepsilon}\dx\dt \\
        &\geq \frac{1}{|R^{2\theta}(\gamma_0)|} \int_{R^{2\theta}(\gamma_0)\cap \{w\leq M_s(w, R^{2\theta}(\gamma_0))\}} M_s\big(w,R^{2\theta}(\gamma_0)\big)^\frac{1}{1-q +\varepsilon}\dx\dt\\
        &\geq s M_s\big(w,R^{2\theta}(\gamma_0)\big)^\frac{1}{1-q +\varepsilon}.
    \end{align*}
    Raise the above to the power of $q - \varepsilon -1$ and multiply it together with \eqref{eq: Aq characterization r upper bound}. Then, since $w \in A_{q-\varepsilon}^+(\gamma)$, by Proposition \ref{prop: translation of Aq} we have
    \begin{align*}
        &\phantom{=}c (1-r)^\frac{1}{1+\delta}s^{q-\varepsilon-1}M_r\big(w,R(\gamma_0)\big) M_s\big(w,R^{2\theta}(\gamma_0)\big)^{-1} \\
        &\leq \dashint_{R^{\theta}(\gamma_0)} w\dx\dt \bigg( \dashint_{R^{2\theta}(\gamma_0)}w^\frac{1}{1-q+\varepsilon}\dx\dt \bigg)^{q- \varepsilon-1} \leq C_0,
    \end{align*}
    for a constant $C_0>0$ independent of $R(\gamma_0)$ and $\gamma_0$. Rearranging the terms, we obtain
    \begin{align*}
        M_r\big(w,R(\gamma_0)\big) \leq  \frac{c^{-1}C_0}{(1-r)^\frac{1}{1+\delta}s^{q-\varepsilon-1}}M_s\big(w,R^{2\theta}(\gamma_0)\big).
    \end{align*}
    Raising both sides to the power of $1+\delta$ and applying \eqref{eq: Aq characterization delta bound} yields
    \begin{align*}
        M_r\big(w,R(\gamma_0)\big)^{1+\delta} \leq  \frac{(c^{-1}C_0)^{1+\delta}}{(1-r)s^{q-1}} M_s\big(w,R^{2\theta}(\gamma_0)\big)^{1+\delta}.
    \end{align*}
    We substitute $C = (c^{-1} C_0)^{1+\delta}$, and apply Lemma \ref{lem: median basics}\ref{item: median basics composition} to absorb the exponent inside the medians, resulting in 
    \begin{align*}
         M_r\big(w^{1+\delta},R(\gamma_0)\big) &\leq  \frac{C}{(1-r)s^{q-1}}M_s\big(w^{1+\delta},R^{2\theta}(\gamma_0)\big).
    \end{align*}
    Thus, $w^{1+\delta}$ satisfies the median $(q,2\theta)$-condition, and by Corollary \ref{cor: median condition translation} also the median $(q,\theta)$-condition, finishing the proof of the first direction.
    
    For the second direction, assume $w^{1+\delta}$ satisfies the median $(q,\theta)$-condition for $\delta>0$. If $1 <q< \infty$, by Lemma \ref{lem: median basics}\ref{item: median basics composition} we may write it as 
    \begin{align}
        M_r\big(w,R(\gamma_0)\big) &\leq  \bigg(\frac{C_0}{(1-r)s^{q-1}}\bigg)^\frac{1}{1+\delta}M_s\big(w,R^\theta(\gamma_0)\big) \label{eq: Aq characterization median}
    \end{align}
    for every parabolic rectangle $R(\gamma_0) \subseteq \Rn$ with any $0 \leq \gamma_0\leq 1/2$, where $C_0>0$ is a constant independent of $R(\gamma_0)$ and $\gamma_0$. Similarly, if $q = 1$, then the same argument reads
    \begin{align}
        M_r\big(w,R(\gamma_0)\big) &\leq  \bigg(\frac{C_0}{1-r}\bigg)^\frac{1}{1+\delta}M_0\big(w,R^\theta(\gamma_0)\big) \label{eq: Aq characterization 0 median}
    \end{align}
    for every parabolic rectangle $R(\gamma_0) \subseteq \Rn$ with any $0 \leq \gamma_0\leq 1/2$, where $C_0>0$ is a constant independent of $R(\gamma_0)$ and $\gamma_0$.

    Consider first the case $1 <q <\infty$. Fix a parabolic rectangle $R(\gamma_0) \subseteq \Rn$ with $0 \leq \gamma_0 \leq 1/2$ and $0< s_0< r_0<1$. We choose a sequence $\{r_i\}_{i\in \N}$, $1-r_i = 2^{-i}(1-r_0)$. Observe that $r_i \rightarrow 1$ monotonously, therefore by Lemma \ref{lem: median basics}\ref{item: median basics monotonicity}\ref{item: median basics sets limits} and by the Monotone convergence theorem we can split the first integral of $A_q^+(\gamma)$ condition into
    \begin{align*}
        \begin{split}
        \int_{R(\gamma_0)} w \dx\dt &=\int_{R(\gamma_0)}w\mathbbm{1}_{R(\gamma_0) \cap \bigcup_{i =0}^\infty\{w \leq  M_{r_{i}}(w,R(\gamma_0)) \}} \dx\dt\\
        &= \lim_{i \rightarrow\infty} \int_{R(\gamma_0)} w\mathbbm{1}_{R(\gamma_0) \cap\{w \leq M_{r_{i}}(w,R(\gamma_0)) \}} \dx\dt\\
        &= \lim_{i \rightarrow\infty} \int_{R(\gamma_0)\cap\{w \leq M_{r_{i}}(w,R(\gamma_0)) \}} w \dx\dt\\
        &=\int_{R(\gamma_0)\cap \{w \leq M_{r_0}(w,R(\gamma_0)) \}} w \dx\dt \\
        &\phantom{=}+ \sum_{i=0}^\infty \int_{R(\gamma_0)\cap \{M_{r_i}(w,R(\gamma_0)) < w \leq M_{r_{i+1}}(w,R(\gamma_0)) \}} w \dx\dt.
        \end{split}
    \end{align*}
    Applying \eqref{eq: Aq characterization median} for the first term, we have the following upper bound
    \begin{align*}
         \int_{R(\gamma_0)\cap \{w \leq  M_{r_0}(R(\gamma_0)) \}} w \dx\dt &\leq |R(\gamma_0)|M_{r_0}\big(w,R(\gamma_0)\big) \\
         &\leq \bigg(\frac{C_0}{(1-r_0)s_0^{q-1}}\bigg)^\frac{1}{1+\delta}|R(\gamma_0)| M_{s_0}\big(w,R^\theta(\gamma_0)\big).
    \end{align*}
    Likewise, we apply Lemma \ref{lem: median basics}\ref{item: median basics median} for the sum to get
    \begin{align*}
        &\phantom{=}\sum_{i=0}^\infty \int_{R(\gamma_0)\cap \{M_{r_i}(w,R(\gamma_0)) < w \leq M_{r_{i+1}}(w,R(\gamma_0)) \}} w \dx\dt \\
        &\leq \sum_{i=0}^\infty \int_{R(\gamma_0)\cap \{w > M_{r_i}(w,R(\gamma_0)) \}} M_{r_{i+1}}\big(w,R(\gamma_0)\big) \dx\dt \\
        &\leq \sum_{i=0}^\infty (1-r_i) |R(\gamma_0)| M_{r_{i+1}}\big(w,R(\gamma_0)\big),
    \end{align*}
    and further simplify by applying \eqref{eq: Aq characterization median} to get
    \begin{align*}
        &\phantom{=}\sum_{i=0}^\infty (1-r_i) |R(\gamma_0)| M_{r_{i+1}}\big(w,R(\gamma_0)\big)\\
        &\leq (1-r_0) |R(\gamma_0)| \sum_{i=0}^\infty 2^{-i} \bigg(\frac{C_0}{(1-r_{i+1})s_0^{q-1}}\bigg)^\frac{1}{1+\delta}M_{s_0}\big(w,R^\theta(\gamma_0)\big) \\
        &\leq (1-r_0)\big(C_0s_0^{1-q}\big)^\frac{1}{1+\delta} |R(\gamma_0)| M_{s_0}\big(w,R^\theta(\gamma_0)\big) \sum_{i=0}^\infty 2^{-i}\cdot 2^{\frac{i+1}{1+\delta}}(1-r_0)^\frac{-1}{1+\delta} \\
        &\leq \big(2 C_0 (1-r_0)^\delta s_0^{1-q}\big)^\frac{1}{1+\delta}|R(\gamma_0)| M_{s_0}\big(w,R^\theta(\gamma_0)\big) \sum_{i=0}^\infty 2^{-\frac{\delta}{1+\delta}i} \\
        &= C_1 |R(\gamma_0)| M_{s_0}\big(w,R^\theta(\gamma_0)\big),
    \end{align*}
    where $C_1 = \big(2 C_0(1-r_0)^{\delta} s_0^{1-q}\big)^{1/(1+\delta)} \big(1-2^{-\delta/1+\delta)}\big)^{-1}$. Combining the two estimates results in
    \begin{align}
        \begin{split}
        \dashint_{R(\gamma_0)} w \dx\dt &\leq \bigg(\frac{C_0}{(1-r_0)s_0^{q-1}}\bigg)^\frac{1}{1+\delta} M_{s_0}\big(w,R^\theta(\gamma_0)\big) + C_1 M_{s_0}\big(w,R^\theta(\gamma_0)\big) \\
        &= C_2 M_{s_0}\big(w,R^\theta(\gamma_0)\big),
        \end{split} \label{eq: Aq characterization first estimate}
    \end{align}
    where $C_2 = \big(C_0(1-r_0)^{-1}s_0^{1-q}\big)^\frac{1}{1+\delta} + C_1$.

    For the case $q = 1$, perform the same steps above as for $1<q<\infty$, however, set $s_0 =0$ and apply \eqref{eq: Aq characterization 0 median} instead of \eqref{eq: Aq characterization median}. Doing so results in
     \begin{align}
        \dashint_{R(\gamma_0)} w \dx\dt \leq C_2' M_{0}\big(w,R^\theta(\gamma_0)\big),\label{eq: Aq characterization first estimate q=1}
    \end{align}
    where $C_2' = \big(C_0(1-r_0)^{-1}\big)^\frac{1}{1+\delta} + C_1'$ and $C_1' = \big(2 C_0(1-r_0)^{\delta}\big)^{1/(1+\delta)} \big(1-2^{-\delta/1+\delta)}\big)^{-1}$. Apply Lemma \ref{lem: median basics}\ref{item: median basics M0}, so that \eqref{eq: Aq characterization first estimate} directly reads
    \begin{align*}
        \dashint_{R(\gamma_0)} w \dx\dt \leq C_2' M_{0}\big(w,R^\theta(\gamma_0)\big) = C_2' \essinf_{(x,t)\in R^\theta(\gamma_0)}w(x,t).
    \end{align*}
    Now, by Proposition \ref{prop: translation of Aq} we have shown that $w \in A_1^+(\gamma)$.

    We return to back to the main case, that is, $1<q<\infty$. Fix $0<s_0<r_0$ and consider a sequence $\{s_i\}_{i\in \N}$, $s_i = 2^{-i} s_0$. Consider the integral of the dual of $w$ over $R^{2\theta}(\gamma)$. We proceed similarly as before. Since $s_i \rightarrow 0$ monotonously, applying Lemma \ref{lem: median basics}\ref{item: median basics monotonicity}\ref{item: median basics sets limits} and the Monotone convergence theorem yields
    \begin{align}
        \begin{split}
        \int_{R^{2\theta}(\gamma_0)} w^{\frac{1}{1-q}} \dx\dt &=\int_{R^{2\theta}(\gamma_0)} w^{\frac{1}{1-q}} \mathbbm{1}_{R(\gamma_0)\cap \bigcup_{i=0}^\infty\{w \geq M_{s_i}(w,R^{2\theta}(\gamma_0)) \}} \dx\dt\\
        &= \lim_{i \rightarrow \infty} \int_{R^{2\theta}(\gamma_0)} w^{\frac{1}{1-q}}\mathbbm{1}_{R(\gamma_0)\cap \{w \geq M_{s_i}(w,R^{2\theta}(\gamma_0)) \}} \dx\dt \\
        &= \lim_{i \rightarrow \infty} \int_{R^{2\theta}(\gamma_0)\cap \{w \geq M_{s_i}(w,R^{2\theta}(\gamma_0)) \}} w^{\frac{1}{1-q}} \dx\dt \\
        &= \int_{R^{2\theta}(\gamma_0)\cap \{w \geq M_{s_0}(w,R^{2\theta}(\gamma_0)) \}} w^{\frac{1}{1-q}} \dx\dt \\ &\phantom{=}+\sum_{i=0}^\infty \int_{R^{2\theta}(\gamma_0)\cap \{M_{s_{i+1}}(w,R^{2\theta}(\gamma_0)) \leq w < M_{s_i}(w,R^{2\theta}(\gamma_0)) \}} w^{\frac{1}{1-q}} \dx\dt.
        \end{split}\label{eq: Aq characterization second int}
    \end{align}
     We rewrite \eqref{eq: Aq characterization median} by substituting $R^\theta(\gamma_0)$ and $R^{2\theta}(\gamma_0)$, and by raising both sides to a negative power to obtain
    \begin{align}
        M_s\big(w,R^{2\theta}(\gamma_0)\big)^\frac{1}{1-q} &\leq \bigg(\frac{C_0}{(1-r)s^{q-1}}\bigg)^\frac{1}{(1+\delta)(q-1)} M_r\big(w,R^{\theta}(\gamma_0)\big)^\frac{1}{1-q}. \label{eq: Aq characterization median 2}
    \end{align}
    We can now apply \eqref{eq: Aq characterization median 2} to \eqref{eq: Aq characterization second int}. For the first term we get
    \begin{align*}
         &\phantom{=}\int_{R^{2\theta}(\gamma_0)\cap \{w \geq M_{s_0}(w,R^{2\theta}(\gamma_0)) \}} w^{\frac{1}{1-q}} \dx\dt \\
         &\leq |R(\gamma_0)|M_{s_0}\big(R^{2\theta}(\gamma_0)\big)^{\frac{1}{1-q}} \\
         &\leq  \bigg(\frac{C_0}{(1-r_0)s_0^{q-1}}\bigg)^\frac{1}{(1+\delta)(q-1)} |R(\gamma_0)| M_{r_0}\big(w,R^\theta(\gamma_0)\big)^\frac{1}{1-q}.
    \end{align*}
    Similarly as before, we use Lemma \ref{lem: median basics}\ref{item: median basics median} for the sum of \eqref{eq: Aq characterization second int} to obtain 
    \begin{align*}
        &\phantom{=}\sum_{i=0}^\infty \int_{R^{2\theta}(\gamma_0)\cap \{M_{s_{i+1}}(w,R^{2\theta}(\gamma_0)) \leq w < M_{s_i}(w,R^{2\theta}(\gamma_0)) \}} w^{\frac{1}{1-q}} \dx\dt \\
        &\leq \sum_{i=0}^\infty \int_{R^{2\theta}(\gamma_0)\cap \{w < M_{s_i}(w,R^{2\theta}(\gamma_0)) \}} M_{s_{i+1}}\big(w,R^{2\theta}(\gamma_0)\big)^{\frac{1}{1-q}} \dx\dt \\
        &\leq \sum_{i=0}^\infty s_i |R(\gamma_0)| M_{s_{i+1}}\big(w,R^{2\theta}(\gamma_0)\big)^{\frac{1}{1-q}},
    \end{align*}
    and further simplify by applying \eqref{eq: Aq characterization median 2} to obtain
    \begin{align*}
         &\phantom{=}\sum_{i=0}^\infty s_i |R(\gamma_0)| M_{s_{i+1}}\big(w,R^{2\theta}(\gamma_0)\big)^{\frac{1}{1-q}}\\
        &\leq s_0 |R(\gamma_0)| \sum_{i=0}^\infty 2^{-i} \bigg(\frac{C_0}{(1-r_{0})s_{i+1}^{q-1}}\bigg)^\frac{1}{(1+\delta)(q-1)}M_{r_{0}}\big(w,R^{\theta}(\gamma_0)\big)^\frac{1}{1-q} \\
        &\leq s_0\big(C_0 (1-r_0)^{-1}\big)^\frac{1}{(q-1)(1+\delta)} |R(\gamma_0)| M_{r_{0}}\big(w,R^{\theta}(\gamma_0)\big)^\frac{1}{1-q} \sum_{i=0}^\infty 2^{-i}\cdot 2^{\frac{i+1}{1+\delta}}s_0^{\frac{-1}{1+\delta}} \\
        &\leq \Big(2s_0^\delta\big(C_0 (1-r_0)^{-1}\big)^\frac{1}{q-1}\Big)^{\frac{1}{1+\delta}} |R(\gamma_0)|M_{r_{0}}\big(w,R^{\theta}(\gamma_0)\big)^\frac{1}{1-q} \sum_{i=0}^\infty 2^{-\frac{\delta}{1+\delta}i} \\
        &= C_3 |R(\gamma_0)| M_{r_{0}}\big(w,R^{\theta}(\gamma_0)\big)^\frac{1}{1-q},
    \end{align*}
    where $C_3 = \Big(2s_0^\delta\big(C_0 (1-r_0)^{-1}\big)^\frac{1}{q-1}\Big)^{\frac{1}{1+\delta}}\big(1-2^{-\delta/(1+\delta)}\big)^{-1}$.
    Combining the two estimates results in
    \begin{align*}
        &\phantom{=}\bigg(\dashint_{R^{2\theta}(\gamma_0)} w^{\frac{1}{1-q}} \dx\dt\bigg)^{q-1} \\
        &\leq \Bigg(\bigg(\frac{C}{(1-r_0)s_0^{q-1}}\bigg)^\frac{1}{(1+\delta)(q-1)} M_{r_{0}}\big(w,R^{\theta}(\gamma_0)\big)^\frac{1}{1-q} + C_3 M_{r_{0}}\big(w,R^{\theta}(\gamma_0)\big)^\frac{1}{1-q} \Bigg)^{q-1} \\
        &\leq C_4 M_{r_{0}}\big(w,R^{\theta}(\gamma_0)\big)^{-1},
    \end{align*}
    where $C_4 = 2^{q-1}\Big(\big(C_0 (1-r_0)^{-1}s_0^{1-q}\big)^{1/(1+\delta)} + C_3^{q-1}\Big)$.

    Finally, we multiply the above together with \eqref{eq: Aq characterization first estimate}, and use Lemma \ref{lem: median basics}\ref{item: median basics monotonicity} to obtain
    \begin{align*}
         \dashint_{R(\gamma_0)} w \dx\dt \bigg(\dashint_{R^{2\theta}(\gamma_0)} w^{\frac{1}{1-q}} \dx\dt\bigg)^{q-1} \leq C_2C_4 \frac{M_{s_{0}}\big(w,R^{\theta}(\gamma_0)\big)}{M_{r_{0}}\big(w,R^{\theta}(\gamma_0)\big)} \leq C_2 C_4 < \infty.
    \end{align*}
    By Proposition \ref{prop: translation of Aq} we conclude that $w \in A_q^+(\gamma)$, finishing the proof.
\end{proof}

\section{Iteration of the reverse median inequality} \label{sec: stopping time}

\subsection{Setting up a stopping time argument}
Next we demonstrate what one can obtain by iterating the parabolic reverse median inequality, see Definition \ref{def: reverse median inequality}. Our iteration scheme culminates in Theorem \ref{theo: general reverse median inequality}, a more precise version of our second main result, Theorem \ref{theo: omni}.

Iterating the parabolic reverse median inequality is nontrivial since the inequality includes time-lag that accumulates during iteration. To control the accumulation of the time-lag, we need to apply the parabolic reverse median inequality in a careful manner, with some resemblance to techniques in \cite{GomezVargas2026}. For our iteration scheme, we construct a similar stopping time argument as in \cite{lahdelma2026parabolic} for $A_1^+(\gamma)$ distance weights and parabolic weak porosity.

We track the dependencies carefully throughout the section up to our main result Theorem \ref{theo: general reverse median inequality}, which then allows us to easily prove the rest of our main results, that is $A_\infty^+(\gamma)$ case of Theorem \ref{theo: main Aq}, and $\textnormal{PBMO}^-(\gamma)$ and $\textnormal{PBLO}^-(\gamma)$ characterizations of Theorem \ref{theo: main BMO} and Theorem \ref{theo: main BLO}.

In this section, given a fixed nonnegative and measurable $f$, and a fixed parabolic rectangle $R(\gamma_0) \subseteq \Rn$ with $0 \leq \gamma_0\leq 1/2$, for any $0<r<1$ we write 
\begin{align}
    E_r = E_{r}\big(f,R(\gamma_0)\big) = \big\{(x,t) \in R(\gamma_0) \,:\, f(x,t) \leq M_{r}\big(f,R(\gamma_0)\big)\big\}. \label{eq: Er}
\end{align}
Moreover, for any $0< s_0 < r$, we define a collection of $\mathcal{D}\big(R(\gamma_0)\big)$ by
    \begin{align}
        \hat{\mathcal{F}}_{s_0,r} = \hat{\mathcal{F}}_{s_0,r}\big(f,R(\gamma_0)\big) = \big\{P(\alpha) \in \mathcal{D}\big(R(\gamma_0)\big) \,:\, |P(\alpha) \cap E_r| \leq s_0|P(\alpha)| \big\}, \label{eq: Fs}
    \end{align}
and the subcollection $\mathcal{F}_{s_0,r} = \mathcal{F}_{s_0,r}\big(f,R(\gamma_0)\big)$ to consist of those $P(\alpha) \in \hat{\mathcal{F}}_{s_0,r}$ such that $|\pi^i P(\alpha) \cap E_r| > s_0 |\pi^iP(\alpha)|$ for every $i \geq 1$, given that $\pi^iP(\alpha)$ is defined. In other words, $\pi^i P(\alpha) \notin \hat{\mathcal{F}}_{s_0,r}$ for any $i \geq 1$. The collection $\hat{\mathcal{F}}_{s_0,r}$ and its subcollection $\mathcal{F}_{s_0,r}$ have the following properties.

\begin{lemma} \label{lem: F properties}
    Suppose $f$ is measurable, $0< s_0 < r <1$ and $R(\gamma_0) \subseteq \Rn$ is a parabolic rectangle. Then, the following are true for $\mathcal{F}_{s_0,r} = \mathcal{F}_{s_0,r}\big(f,R(\gamma_0)\big)$ and $\hat{\mathcal{F}}_{s_0,r} = \hat{\mathcal{F}}_{s_0,r}\big(f,R(\gamma_0)\big)$:
    \begin{enumerate}[label=(\roman*)]
        \item $\mathcal{F}_{s_0,r}$ and $\hat{\mathcal{F}}_{s_0,r}$ cover the same set, that is,
        \begin{align*}
            \bigcup_{P(\alpha) \in \mathcal{F}_{s_0,r}} P(\alpha) = \bigcup_{P(\alpha) \in \hat{\mathcal{F}}_{s_0,r}} P(\alpha).
        \end{align*}\label{item: F properties covering}
        \item $\mathcal{F}_{s_0,r}$ is a collection of pairwise disjoint rectangles. \label{item: F properties disjointedness}
        \item If $P(\alpha) \in \mathcal{F}_{s_0,r}$ with $0 \leq \alpha \leq 1/2$ and $P(\alpha) \neq R(\gamma_0)$, then there exists $Q(\alpha) \in \mathcal{D}_1\big(\pi P(\alpha)\big)$ such that $Q(\alpha) \notin \hat{\mathcal{F}}_{s_0,r}$. \label{item: F properties maximal}
    \end{enumerate}
\end{lemma}

\begin{proof}
    Let $0<s_0<r<1$ and fix a parabolic rectangle $R(\gamma_0) \subseteq \Rn$ with $0 \leq \gamma_0\leq 1/2$. Define $E_r = E_r\big(f,R(\gamma_0)\big)$, $\mathcal{F}_{s_0,r} = \mathcal{F}_{s_0,r}\big(f,R(\gamma_0)\big)$ and $\hat{\mathcal{F}}_{s_0,r} = \hat{\mathcal{F}}_{s_0,r}\big(f,R(\gamma_0)\big)$. For \ref{item: F properties covering} clearly
    \begin{align*}
        \bigcup_{P(\alpha) \in \mathcal{F}_{s_0,r}} P(\alpha) \subseteq \bigcup_{P(\alpha) \in \hat{\mathcal{F}}_{s_0,r}} P(\alpha),
    \end{align*}
    since $\mathcal{F}_{s_0,r} \subseteq \hat{\mathcal{F}}_{s_0,r}$. For the inclusion to the other direction, take any $P(\alpha) \in \hat{\mathcal{F}}_{s_0,r}$ with $0\leq \alpha \leq 1/2$. By Lemma \ref{lem: dyadic lattice}\ref{item: dyadic lattice unique chain} the chain of parents of $P(\alpha)$ is finite, so there exists the largest  $k\geq 0$ such that 
    \begin{align*}
        |\pi^kP(\alpha) \cap E_r| \leq s_0|\pi^kP(\alpha)| \quad \textnormal{and} \quad |\pi^{k+i}P(\alpha) \cap E_r| > s_0|\pi^{k+i}P(\alpha)|
    \end{align*}
    for every $i \geq 1$ such that $\pi^{k+i} P(\alpha)$ is defined. Consequently, $\pi^k P(\alpha) \in \mathcal{F}_{s_0,r}$ and $P(\alpha) \subseteq \pi^kP(\alpha)$. This shows
    \begin{align*}
        \bigcup_{P(\alpha) \in \hat{\mathcal{F}}_{s_0,r}} P(\alpha) \subseteq \bigcup_{P(\alpha) \in \mathcal{F}_{s_0,r}} P(\alpha),
    \end{align*}
    proving the claim.

    Item \ref{item: F properties disjointedness} follows easily from the nestedness of the dyadic lattice, see Lemma \ref{lem: dyadic lattice}\ref{item: dyadic lattice nestedness}. If any $P(\alpha),Q(\beta) \in \mathcal{F}_{s_0,r}$, then they are disjoint or one of them is contained in the other. However, the latter would imply that the other could not have been in $\mathcal{F}_{s_0,r}$ in the first place. Hence $\mathcal{F}_{s_0,r}$ is a collection of pairwise disjoint rectangles.

    For \ref{item: F properties maximal} we assume $P(\alpha) \in \mathcal{F}_{s_0,r}$ with $0\leq \alpha \leq 1/2$ and $P(\alpha) \neq R(\gamma_0)$. We prove the claim by contradiction. Suppose for every $Q(\alpha) \in \mathcal{D}_1\big(\pi P(\alpha)\big)$ satisfies $Q(\alpha) \in \hat{\mathcal{F}}_{s_0,r}$, that is,
    \begin{align*}
        |Q(\alpha) \cap E_r| \leq s_0|Q(\alpha)|.
    \end{align*}
    Then, by the covering property of Lemma \ref{lem: dyadic m properties}\ref{item: dyadic m properties covering} we have
    \begin{align*}
        |\pi P(\alpha) \cap E_r| &= \sum_{Q(\alpha) \in \mathcal{D}_1(\pi P(\alpha))}|Q(\alpha) \cap E_r| \\
        &\leq \sum_{Q(\alpha) \in \mathcal{D}_1(\pi P(\alpha))}s_0|Q(\alpha)| \\
        &= s_0|\pi P(\alpha)|.
    \end{align*}
    However, this is a contradiction, since by the definition of $\mathcal{F}_{s_0,r}$ we must have
    \begin{align*}
        |\pi P(\alpha) \cap E_r| > s_0|\pi P(\alpha)|,
    \end{align*}
    proving the claim.
\end{proof}

The subcollection $\mathcal{F}_{s_0,r}$ and the set $E_r$ cover $R(\gamma_0)$ almost everywhere. This relationship is proven in the next lemma.
\begin{lemma} \label{lem: E N union}
    Suppose $f$ is measurable, $0< s_0 < r <1$ and $R(\gamma_0) \subseteq \Rn$ is a parabolic rectangle. Then,
    \begin{align*}
       \Big|R(\gamma_0)\setminus \Big(E_r\big(f,R(\gamma_0)\big) \cup \bigcup_{P(\alpha)\in \mathcal{F}_{s_0,r}} P(\alpha)\Big)\Big| = 0,
    \end{align*}
    where $\mathcal{F}_{s_0,r} = \mathcal{F}_{s_0,r}\big(f,R(\gamma_0)\big)$.
\end{lemma}

\begin{proof}
    Let $0< s_0 < r <1$ and fix a parabolic rectangle $R(\gamma_0) \subseteq \Rn$ with $0 \leq \gamma_0 \leq 1/2$. Denote $E_r = E_{r}\big(f,R(\gamma_0)\big)$ and $\mathcal{F}_{s_0,r} = \mathcal{F}_{s_0,r}\big(f,R(\gamma_0)\big)$ for short, and define the exceptional set 
    \begin{align*}
        N = R(\gamma_0)\setminus \Big(E_r \cup \bigcup_{P(\alpha)\in \mathcal{F}_{s_0,r}} P(\alpha)\Big).
    \end{align*}
    Take any $(x,t) \in N$, and now by Lemma \ref{lem: dyadic lattice}\ref{item: dyadic lattice convergence} there exists a dyadic sequence $P_i(\alpha_i) \in \mathcal{D}\big(R(\gamma_0)\big)$ with $0 \leq \alpha_i \leq 1/2$ such that $|P_i(\alpha_i)| \rightarrow 0$ and $(x,t) \in P_i(\alpha_i)$ for every $i \in \N$. Since $(x,t) \notin \bigcup_{P(\alpha)\in \mathcal{F}_{s_0,r}}P(\alpha)$, we have $|P_i(\alpha_i)\cap E_r| > s_0 |P_i(\alpha_i)|$ for every $i \in \N$, see \eqref{eq: Fs} and the following definition of $\mathcal{F}_{s_0,r}$. As $\mathbbm{1}_N \in L_{\textnormal{loc}}^1(\Rn)$, by the parabolic Lebesgue's differentiation theorem, see \cite[Lemma 2.3]{KinnunenMyyryYang2022}, we have
    \begin{align*}
    \lim_{i\rightarrow \infty} \dashint_{P_i(\alpha_i)\cap E_r} |\mathbbm{1}_N(\xi,\tau) - \mathbbm{1}_N(x,t)| \dxi \dtau =0,
    \end{align*}
    given that $(x,t) \in \Rn\setminus N'$, where $N' \subseteq \Rn$ is the complement of the Lebesgue points of $\mathbbm{1}_N$ in $\Rn$ and satisfies $|N'| = 0$. However, applying the triangle inequality to the above, we obtain 
    \begin{align*}
        1=\mathbbm{1}_N(x,t) &= \lim_{i\rightarrow \infty} \dashint_{P_i(\alpha_i)\cap E_r} \mathbbm{1}_N(\xi,\tau)\dxi\dtau \\
        &\leq \lim_{i\rightarrow \infty} \dashint_{P_i(\alpha_i) \cap E_r} \mathbbm{1}_{R(\gamma_0)\setminus E_r} (\xi,\tau)\dxi\dtau =  0.
    \end{align*}
    This means that $(x,t) \in N'$, implying $N\subseteq N'$, and consequently $|N| = 0$, proving the claim.
\end{proof}

In this and the next section we shall fix the following parameters accordingly. These parameters are fixed for technical reasons to guarantee finite stopping times in the subsequent results. 
\begin{lemma} \label{lem: parameters}
    Given $d = \lceil4p^{-1}\rceil $, there exist integers $\phi,\Phi,\theta_1,\theta_2 \in \N $ such that the following hold:
    \begin{enumerate}[label=(\roman*)]
        \item $\theta_1 \leq \Phi - \phi$ \label{item: parameters 1}
        
        \item $\Phi + \phi \leq \theta_2 $ \label{item: parameters 2}

        \item $1<\theta_1\leq \phi \leq \theta_2$\label{item: parameters 3}
        
        \item $2 \phi \leq \lfloor 2^{dp} \rfloor - 1$\label{item: parameters 6}
        
        \item $4\phi \leq 2^{dp}$ \label{item: parameters 4}
        
        \item $\theta_1 \leq \phi -1 \leq \theta_2$ \label{item: parameters 5}
    \end{enumerate}
\end{lemma}
\begin{proof}
    Fix $\phi = 3$, $\Phi = 5$, $\theta_1 = 2$ and $\theta_2 = 7$. These values satisfy the statement given that $d = \lceil4p^{-1}\rceil$.
\end{proof}

For $0<s_0<1$, $\lambda \in \R$, $\sigma \in \{-1,1\}$, an integer $m \geq 1$ and any $P(\alpha) \in \mathcal{D}_m^{\textnormal{ext}}\big(R(\gamma_0)\big)$ with $0\leq \alpha \leq 1/2$ we define a stopping time
\begin{align} \label{eq: stopping time}
    \tau_{s_0,\lambda,\sigma}\big(f,P(\alpha)\big) = \min\Big\{k=0,1,\dots,m-1 \,:\, \min_{\theta\in[\theta_1 ,\theta_2]}M_{s_0}\big(f,\pi_{\sigma\theta} \pi^{k}_{\sigma\phi} P(\alpha)\big) \leq \lambda \Big\},
\end{align}
where the parameters $\phi,\Phi,\theta_1,\theta_2\in \Z$ are fixed by Lemma \ref{lem: parameters}.

Our next lemma shows that under certain condition the stopping time is well-defined. We shall consider the parameters $\phi,\Phi,\theta_1,\theta_2\in \Z$ fixed according to Lemma \ref{lem: parameters} for the rest of the paper.
\begin{lemma} \label{lem: finite stopping time}
    Suppose $f$ is measurable, $0<s_0<1$, $\sigma \in \{-1,1\}$ and $R(\gamma_0) \subseteq \Rn$ is a parabolic rectangle with $0 \leq \gamma_0 \leq 1/2$. If $P(\alpha) \in \mathcal{D}_m\big(R(\gamma_0)\big)$ with $0 \leq \alpha \leq 1/2$ for some integer $m \geq 1$ and $\lambda \geq M_{s_0}\big(f,R^{\sigma\Phi}(\gamma_0)\big)$, then $\tau_{s_0,\lambda,\sigma}\big(f, \pi^i_{\sigma\phi} P(\alpha)\big) \leq m-1-i$ for every $i = 0,1,\dots m-1$.
\end{lemma}
\begin{proof}
     Let $0<s_0 <1$, $\sigma \in \{-1,1\}$ and $R(\gamma_0) \subseteq \Rn$ be a parabolic rectangle with $0\leq \gamma_0 \leq 1/2$. Take $P(\alpha) \in \mathcal{D}_m\big(R(\gamma_0)\big)$ with $0 \leq \alpha \leq 1/2$ for an integer $m \geq 1$. For any $\theta \in \R$ by Lemma \ref{lem: parent distance} we can write
    \begin{align*}
        \pi_{\sigma\theta}\pi_{\sigma\phi}^{m-1}P(\alpha) &= \pi^m_{\sigma\phi} P(\alpha) +\big(0,\sigma(\theta-\phi)l_t\big(\pi^mP(\alpha)\big)\big) \\
        &=\pi_{\sigma\theta_0} \pi^{m-1} P(\alpha) +\big(0,\sigma(\theta-\phi)l_t\big(R(\gamma_0)\big)\big) \\
        &= R^{\sigma\theta_0}(\gamma_0) +\big(0,\sigma(\theta-\phi)l_t\big(R(\gamma_0)\big)\big) \\
        &= R^{\sigma(\theta +\theta_0-\phi)}(\gamma_0),
    \end{align*}
    where $\theta_0 \in \N$ satisfies $0 \leq \theta_0 \leq 2 \phi$. Consequently, the equation
    \begin{align}
        \pi_{\sigma\theta}\pi_{\sigma\phi}^{m-1}P(\alpha) = R^{\sigma\Phi}(\gamma_0) \label{eq: finite stopping time R}
    \end{align}
    is true if we set $\theta = \Phi +\phi- \theta_0$. Since  $0 \leq \theta_0 \leq 2\phi$ and by Lemma \ref{lem: parameters}\ref{item: parameters 1}\ref{item: parameters 2}, we have
    \begin{align*}
        \theta = \Phi + \phi - \theta_0  \in \big[\Phi - \phi, \Phi+\phi \big] \subseteq \big[\theta_1 ,\theta_2 \big].
    \end{align*}
    Hence, by \eqref{eq: finite stopping time R} we have
    \begin{align*}
        M_{s_0}\big(f,\pi_{\sigma\theta} \pi_{\sigma\phi}^{m-1} P(\alpha)\big) = M_{s_0}\big(f,R^{\sigma\Phi}(\gamma_0)\big) \leq \lambda.
    \end{align*}
    Naturally, for any $i = 0,1,\dots m-1$ we can write $\pi_{\sigma\theta}\pi_{\sigma\phi}^{m-1} P(\alpha) =  \pi_{\sigma\theta}\pi_{\sigma\phi}^{m-1 -i} \big(\pi^i_{\sigma\phi} P(\alpha)\big)$, which by \eqref{eq: stopping time} implies $\tau_{s_0,\lambda,\sigma}\big(f,\pi^i_{\sigma\phi} P(\alpha)\big) \leq m -1-i$, finishing the proof.
\end{proof}

The next component of the stopping time argument is a lemma that describes how the stopping time decreases when the stopping level $\lambda$ increases. This is important since that allows us to have some control over the lengths of chains of translated parents up to the stopping time. Namely, the chains of the translated parent rectangles may escape outside of $R(\gamma_0)$, but not too far.
\begin{lemma} \label{lem: intermediate space}
    Let $0< s_0<r_0<1$ and $|\theta|>1$ with $0<\rho \leq r_0-s_0<1$ and $\sigma = \textnormal{sgn}(\theta)$. Suppose for a nonnegative and measurable $f$ there exists a constant $C_0 >0$ such that
    \begin{align}
        M_{r_0}\big(f,R(\gamma_0)\big) \leq C_0 M_{s_0}\big(f,R^\theta(\gamma_0)\big) \label{eq: intermediate space initial}
    \end{align}
    for every parabolic rectangle $R(\gamma_0) \subseteq \Rn$ with any $0 \leq \gamma_0\leq 1/2$. Then, there exists constants  $\mu = \mu(n,p,|\theta|,\rho,C_0) >0$ and $K = K(n,p,|\theta|,\rho,C_0)>0$ such that given $R(\gamma_0)$, $m \geq 1$ and $\lambda = C_1 M_{s_0}\big(f,R^{\sigma\Phi}(\gamma_0)\big)$ for $C_1 \geq 1$, every $P(\alpha) \in \mathcal{D}_m\big(R(\gamma_0)\big)$ with any $0\leq \alpha \leq 1/2$ satisfies
    \begin{align*}
        \bigcup_{i=0}^{\tau_P} \pi^i_{\sigma\phi} P(\alpha) \subseteq \bigcup_{\psi \in [0,K C_1^{-\mu}]}R^{\sigma\psi}(\gamma_0),
    \end{align*}
    where $\tau_P = \tau_{s_0,\lambda,\sigma}\big(f,P(\alpha)\big)$.
\end{lemma}
\begin{proof}
     Let $0< s_0<r_0<1$ and $|\theta|>1$ with $0<\rho \leq r_0-s_0<1$ and $\sigma = \textnormal{sgn}(\theta)$. Fix a parabolic rectangle $R(\gamma_0) \subseteq \Rn$ with $0\leq \gamma_0 \leq 1/2$, and take $P(\alpha) \in \mathcal{D}_m\big(R(\gamma_0)\big)$ with $0 \leq \alpha \leq 1/2$ for an integer $m \geq 1$, and denote $\sigma = \textnormal{sgn}(\theta)$. Define $\lambda_0 = M_{s_0}\big(f,R^{\sigma \Phi}(\gamma_0)\big)$ and $\lambda = C_1\lambda_0 = C_1 M_{s_0}\big(f,R^{\sigma\Phi}(\gamma_0)\big)$ for $C_1 \geq 1$. Now, by Lemma \ref{lem: finite stopping time} and \eqref{eq: stopping time} we have
     \begin{align*}
         0 \leq \tau_{s_0,\lambda_0,\sigma}\big(f,\pi^{m-1}_{\sigma\phi} P(\alpha)\big) \leq m -1 -(m-1)= 0,
     \end{align*}
    hence $\tau_{s_0,\lambda_0,\sigma}\big(f,\pi^{m-1}_{\sigma\phi} P(\alpha)\big) = 0$, which by \eqref{eq: stopping time} results in
     \begin{align}
        M_{s_0}\big(f,\pi_{\sigma\theta}\pi^{m-1}_{\sigma\phi} P(\alpha)\big) \leq \lambda_0 \label{eq: intermediate space m term}
     \end{align}
     for some $\theta \in [\theta_1,\theta_2]$.

    If $m = 1$, then $\tau_P = \tau_{s_0,\lambda_0,\sigma}\big(f, P(\alpha)\big) =0$ and clearly
    \begin{align*}
        \pi_{\sigma\phi}^\tau P(\alpha) = \pi_{\sigma\phi}^i P(\alpha) = P(\alpha) \subseteq R(\gamma_0)
    \end{align*}
    for every $i =0,\dots, \tau_P$, proving the statement. Therefore, we may assume $m\geq 2$ for now on.

    Since we have \eqref{eq: intermediate space initial} and $\theta_1 >1$ by Lemma \ref{lem: parameters}\ref{item: parameters 3}, we apply Corollary \ref{cor: median doubling} to find a constant $C_{\textnormal{d}}(n,p,|\theta|,\rho,C_0)>0$ such that
    \begin{align}
        M_{r_0}\big(f,Q(\beta)\big) \leq C_{\textnormal{d}} M_{s_0}\big(f, \pi_{\sigma \psi'}Q(\beta)\big) \label{eq: intermediate space doubling}
    \end{align}
    for every $\psi' \in [\theta_1,\theta_2]$, integer $k\geq 1$ and a parabolic rectangle $Q(\beta) \in \mathcal{D}_k^{\textnormal{ext}}\big(R(\gamma_0)\big)$ with $0 \leq \beta \leq 1/2$. Without loss of generality, we may assume $C_{\textnormal{d}} \geq 2$. Moreover, we shall define $\mu = dp\ln 2 (\ln C_{\textnormal{d}})^{-1}>0$ and $K = 4\cdot 2^{dp} C_{\textnormal{d}}^\mu\phi >0$.
    
    We study two cases. In the first case assume $1\leq C_1 < C_{\textnormal{d}}$. Now, by \eqref{eq: intermediate space m term} we have
    \begin{align*}
         M_{s_0}\big(f,\pi_{\sigma \theta} \pi^{m-1}_{\sigma\phi} P(\alpha)\big) \leq \lambda_0 \leq C_1 \lambda_0 = \lambda
    \end{align*}
    for $\theta \in [\theta_1,\theta_2]$. Consequently, by \eqref{eq: stopping time} we must also have $\tau_P \leq m-1$. Observe that by Lemma \ref{lem: parent distance} we can write
    \begin{align*}
        \pi^{m-1-i}_{\sigma\phi} P(\alpha) &= \pi_{\sigma\psi}\pi^{m-2-i} P(\alpha) \\
        &= \pi^{m-1-i}P(\alpha) + \big(0,\sigma \psi l_t\big( \pi^{m-1-i} P(\alpha)\big)\big) \\
        & \subseteq  R(\gamma_0) + \big(0,\sigma \psi l_t\big( \pi^{m-1-i} P(\alpha)\big)\big),
    \end{align*}
    for every $i =0,\dots,m-2$, where $0\leq \psi \leq 2\phi $. By the choice of $K$ and $\mu$, Lemma \ref{lem: dyadic m properties}\ref{item: dyadic m properties size} and the fact that $C_1 < C_{\textnormal{d}}$, the following estimate holds
    \begin{align*}
        \psi l_t\big(\pi^{m-1-i} P(\alpha)\big) &\leq 2^{-(i+1)dp +1}\psi l_t\big(R(\gamma_0)\big) \\
        &\leq 4\cdot \phi l_t\big(R(\gamma_0)\big) \\
        &\leq 4\cdot 2^{dp}\phi C_{\textnormal{d}}^\mu C_1^{-\mu}l_t\big(R(\gamma_0)\big) \\
        &= K C_1^{-\mu} l_t\big(R(\gamma_0)\big).
    \end{align*}
    Since $\tau_P \leq m-1$ and $P(\alpha) \subseteq R(\gamma_0)$, it follows that 
    \begin{align*}
        \bigcup_{i=0}^{\tau_P}  \pi^i_{\sigma\phi} P(\alpha) \subseteq \bigcup_{i=0}^{m-1}  \pi^i_{\sigma\phi} P(\alpha) \subseteq \bigcup_{\psi \in [0,K C_1^{-\mu}]}R^{\sigma\psi}(\gamma_0),
    \end{align*}
    proving the claim in the first case.

    For the second case, assume $C_1\geq C_{\textnormal{d}} \geq 2$, and set
    \begin{align}
        j = \min \big\{\big\lfloor\log_{C_{\textnormal{d}}} C_1 \big\rfloor,m-1 \big\}.\label{eq: intermediate space j}
    \end{align}
    Observe that now $j = 1,\dots,m-1$, which means that the translated parent $\pi^{m-j +1}_{\sigma\phi} P(\alpha)$ is defined. Since $\phi \in [\theta_1,\theta_2]$ by Lemma \ref{lem: parameters}\ref{item: parameters 3}, we can apply by Lemma \ref{lem: median basics}\ref{item: median basics monotonicity} and \eqref{eq: intermediate space doubling} to obtain
    \begin{align*}
        M_{s_0}\big(f,\pi^{m-j}_{\sigma\phi} P(\alpha)\big) &\leq M_{r_0}\big(f,\pi^{m-j}_{\sigma\phi} P(\alpha)\big) \leq C_{\textnormal{d}} M_{s_0}\big(f,\pi_{\sigma\phi} \pi^{m-j}_{\sigma\phi} P(\alpha)\big)\\
        &= C_{\textnormal{d}} M_{s_0}\big(f,\pi^{m-(j-1)}_{\sigma\phi} P(\alpha)\big)\\
        &\leq C_{\textnormal{d}}^{j-1} M_{s_0}\big(f,\pi^{m-1}_{\sigma\phi} P(\alpha)\big),
    \end{align*}
    where the last inequality comes from iterating the previous. Recall $\theta \in [\theta_1, \theta_2]$, thus, we apply \eqref{eq: intermediate space doubling}, \eqref{eq: intermediate space j} and \eqref{eq: intermediate space m term} to get 
    \begin{align*}
        M_{s_0}\big(f,\pi_{\sigma\phi}\pi^{m-1-j}_{\sigma\phi} P(\alpha)\big) &= M_{s_0}\big(f,\pi^{m-j }_{\sigma\phi} P(\alpha)\big) \leq  C_{\textnormal{d}}^{j-1} M_{s_0}\big(f,\pi^{m-1}_{\sigma\phi} P(\alpha)\big) \\
        &\leq  C_{\textnormal{d}}^{j-1} M_{r_0}\big(f,\pi^{m-1}_{\sigma\phi} P(\alpha)\big) \leq C_{\textnormal{d}}^{j}M_{s_0}\big(f,\pi_{\sigma\theta}\pi^{m-1}_{\sigma\phi} P(\alpha)\big) \\
        &\leq C_1 \lambda_0 = \lambda.
    \end{align*}
    Thus, by \eqref{eq: stopping time} we have an upper bound $\tau_P \leq m-1-j$, since $\phi \in [\theta_1,\theta_2]$.

    Suppose $j = m-1$ by \eqref{eq: intermediate space j}. Then clearly $\pi_{\sigma\phi}^{m-1-j}P(\alpha) = P(\alpha) \subseteq R(\gamma_0)$, proving the claim. Thus, we may assume $j = \big\lfloor\log_{C_{\textnormal{d}}} C_1 \big\rfloor \leq m-2$. By Lemma \ref{lem: parent distance} we have
    \begin{align*}
        \pi^{m-1-j-i}_{\sigma\phi}  P(\alpha) &= \pi_{\sigma \psi}\pi^{m-2-j-i}  P(\alpha)\\
        &=\pi^{m-1-j+i} P(\alpha) + \big(0,\sigma\psi l_t\big( \pi^{m-1-j-i} P(\alpha)\big)\big) \\
        &\subseteq  R(\gamma_0) + \big(0,\sigma\psi l_t\big(\pi^{m-1-j-i} P(\alpha)\big)\big),
    \end{align*}
    for every $i=0,\dots, m-2-j$, where $0\leq \psi \leq 2\phi$. Use \eqref{eq: intermediate space j}, the choice of $K$ and $\mu$ combined with the fact that $j = \big\lfloor\log_{C_{\textnormal{d}}} C_1 \big\rfloor \leq m-1$ and Lemma \ref{lem: dyadic m properties}\ref{item: dyadic m properties size} to obtain the following estimate
    \begin{align*}
        \psi l_t\big( \pi^{m-1-j-i} P(\alpha)\big) &\leq 2^{-(1+j+i)dp +1}\psi l_t\big(R(\gamma_0)\big)\\
        &\leq 2\cdot 2^{-jdp}\phi l_t\big(R(\gamma_0)\big) \\
        &\leq 4\cdot 2^{dp}\phi C_1^{-dp \frac{\ln 2}{\ln C_{\textnormal{d}}}} l_t\big(R(\gamma_0)\big)\\
        &\leq 4\cdot 2^{dp}\phi C_{\textnormal{d}}^{\mu} C_1^{-dp \frac{\ln 2}{\ln C_{\textnormal{d}}}} l_t\big(R(\gamma_0)\big) \\
        &= K C_1^{-\mu} l_t\big(R(\gamma_0)\big).
    \end{align*}
    Since $\tau_P\leq m-1-j$, it follows that 
    \begin{align*}
        \bigcup_{i=0}^{\tau_P} \pi^i_{\sigma\phi} P(\alpha) \subseteq \bigcup_{i=0}^{m-1-j} \pi^i_{\sigma\phi} P(\alpha) \subseteq \bigcup_{\psi \in [0,K C_1^{-\mu}]}R^{\sigma\psi}(\gamma_0),
    \end{align*}
    finishing the proof.
\end{proof}

The following component of the stopping time argument describes the relation between the rectangles in $\mathcal{F}_{s_0,r_0}\big(f,R(\gamma_0)\big)$ and their translated parents. In short, the translated parents are always contained in rectangles of $\mathcal{F}_{s_0,r_0}\big(f,R(\gamma_0)\big)$, or they have escaped outside of $R(\gamma_0)$.
\begin{lemma} \label{lem: stopping time F}
    Let $0<s_0<r <1$ and $\sigma \in \{-1,1\}$. Suppose for a nonnegative and measurable $f$ there exists a constant $C_1\geq 1$ such that
    \begin{align}
        M_{r}\big(f,R(\gamma_0)\big) \leq C_1 M_{s_0}\big(f,R^{\sigma\Phi}(\gamma_0)\big) \label{eq: stopping time F initial}
    \end{align}
    for every parabolic rectangle $R(\gamma_0)\subseteq\Rn$ with any $0\leq \gamma_0 \leq 1/2$. Then, given $R(\gamma_0)$, $\lambda = C_1M_{s_0}\big(f,R^{\sigma\Phi}(\gamma_0)\big)$ and $P(\alpha) \in \mathcal{F}_{s_0,r}$ with $0 \leq \alpha \leq 1/2$, where $\mathcal{F}_{s_0,r} = \mathcal{F}_{s_0,r}\big(f,R(\gamma_0)\big)$, the following are true:
    \begin{enumerate}[label=(\roman*)]
        \item There exists an integer  $m_P \geq 1$ such that $P(\alpha) \in \mathcal{D}_{m_P}\big(R(\gamma_0)\big)$ and $\tau_{s_0,\lambda,\sigma}\big(f,P(\alpha)\big) \leq m_P-1$. \label{item: stopping time F FsubsetG}

        \item For any $i = 0,1,\dots, \tau_{s_0,\lambda,\sigma}\big(f,P(\alpha)\big)$, there exists $S(\gamma) \in \mathcal{F}_{s_0,r}$ with $0\leq \gamma \leq 1/2$ such that $\pi_{\sigma\phi}^{i}P(\alpha) \subseteq S(\gamma)$, or $\pi_{\sigma\phi}^{i}P(\alpha) \cap R(\gamma_0) = \emptyset$. \label{item: stopping time F GsubsetF}
    \end{enumerate}
\end{lemma}

\begin{proof}
    For \ref{item: stopping time F FsubsetG} let $0<s_0< r<1$ and $\sigma = \{-1,1\}$, and fix a parabolic rectangle $R(\gamma_0) \subseteq \Rn$ with $0\leq \gamma_0 \leq 1/2$. Consider $E_r = E_r\big(f,R(\gamma_0)\big)$ and $\mathcal{F}_{s_0,r} = \mathcal{F}_{s_0,r}\big(f,R(\gamma_0)\big)$. Take $P(\alpha) \in \mathcal{F}_{s_0,r}$ with $0 \leq \alpha \leq 1/2$ and write $\tau_P = \tau_{s_0,\lambda,\sigma}\big(f,P(\alpha)\big)$ for $\lambda = C_1 M_{s_0}\big(f,R^{\sigma\Phi}(\gamma_0)\big)$. 
    
    Observing that by Lemma \ref{lem: median basics}\ref{item: median basics median} and definition of $E_r$, see \eqref{eq: Er}, we have
    \begin{align*}
        |R(\gamma_0) \cap E_r| = |E_r| \geq r|R(\gamma_0)| > s_0|R(\gamma_0)|.
    \end{align*}
    Thus, $R(\gamma_0) \notin \mathcal{F}_{s_0,r}$ by \eqref{eq: Fs}, and hence for any $P(\alpha) \in \mathcal{F}_{s_0,r}$ with $0 \leq \alpha \leq 1/2$ there exists $m_P\geq 1$ such that $P(\alpha) \in \mathcal{D}_{m_P}\big(R(\gamma_0)\big)$. Since $\lambda \geq M_{s_0}\big(f,R^{\sigma\Phi}(\gamma_0)\big)$, by Lemma \ref{lem: finite stopping time} it follows that $\tau_P \leq m_P -1$. This proves item \ref{item: stopping time F FsubsetG}.

    For \ref{item: stopping time F GsubsetF} take $P(\alpha) \in \mathcal{F}_{s_0,r}$ with $0 \leq \alpha \leq 1/2$. By item \ref{item: stopping time F FsubsetG} we have $\tau_P \leq m_P-1$ for some integer $m_P\geq 1$. We shall fix $i = 0,1,\dots, \tau_P$ and consider $\pi_{\sigma\phi}^i P(\alpha)$. By the grid structure of $\mathcal{D}^{\textnormal{ext}}\big(R(\gamma_0)\big)$, we have either $\pi_{\sigma\phi}^i P(\alpha) \subseteq R(\gamma_0)$ or $\pi_{\sigma\phi}^i P(\alpha) \cap R(\gamma_0) = \emptyset$. In the case of the latter, there is nothing to prove. Thus, we may assume $\pi_{\sigma\phi}^i P(\alpha) \subseteq R(\gamma_0)$. 
    
    Since  $\pi_{\sigma\phi}^i P(\alpha) \in \mathcal{D}\big(R(\gamma_0)\big)$ and $\mathcal{F}_{s_0,r} \subseteq \mathcal{D}\big(R(\gamma_0)\big)$, by Lemma \ref{lem: dyadic lattice}\ref{item: dyadic lattice nestedness} we have three possible cases. Either
    \begin{align}
        \pi_{\sigma\phi}^i P(\alpha) \cap S(\gamma) = \emptyset \label{eq: stopping time F emptyset}
    \end{align}
    for every $S(\gamma) \in \mathcal{F}_{s_0,r}$ or
    \begin{align*}
        S(\gamma) \subset \pi_{\sigma\phi}^i P(\alpha) \quad \textnormal{or} \quad \pi_{\sigma\phi}^i P(\alpha) \subseteq S(\gamma)
    \end{align*}
    for some $S(\gamma) \in \mathcal{F}_{s_0,r}$.
    
    We shall first prove that \eqref{eq: stopping time F emptyset} is not possible. Suppose \eqref{eq: stopping time F emptyset} holds, which means that now we must have $i \geq 1$, since $\pi_{\sigma\phi}^0 P(\alpha) = P(\alpha) \in \mathcal{F}_{s_0,r} \subseteq\mathcal{D}\big(R(\gamma_0)\big)$. On the other hand, by Lemma  \ref{lem: F properties}\ref{item: F properties covering} and \eqref{eq: stopping time F emptyset} we have
    \begin{align*}
        \pi_{\sigma\phi}^i P(\alpha) \cap \bigcup_{S(\gamma) \in \hat{\mathcal{F}}_{s_0,r}}S(\gamma) = \pi_{\sigma\phi}^i P(\alpha) \cap \bigcup_{S(\gamma) \in \mathcal{F}_{s_0,r}}S(\gamma) = \emptyset.
    \end{align*}
    Consequently, then $\pi_{\sigma\phi}^i P(\alpha) \notin \hat{\mathcal{F}}_{s_0,r}$. But by \eqref{eq: Fs} this means that 
    \begin{align*}
        \big|\big\{(x,t)\in \pi_{\sigma\phi}^i P(\alpha) \,:\, f(x,t) \leq M_r\big(f,R(\gamma_0)\big) \big\}\big| = |\pi_{\sigma\phi}^i P(\alpha) \cap E_r| > s_0|\pi_{\sigma\phi}^i P(\alpha)|.
    \end{align*}
    Now, by considering the complement of the lower level set, Lemma \ref{lem: median basics}\ref{item: median basics inf} and \eqref{eq: stopping time F initial} imply
    \begin{align*}
        M_{s_0} \big(f,\pi_{\sigma\phi}\pi_{\sigma\phi}^{i-1} P(\alpha)\big) = M_{s_0} \big(f,\pi_{\sigma\phi}^i P(\alpha)\big) \leq M_r\big(f,R(\gamma_0)\big) \leq C_1 M_{s_0}\big(f,R^{\sigma\Phi}(\gamma_0)\big) = \lambda.
    \end{align*}
    Since $\phi \in [\theta_1,\theta_2]$ by Lemma \ref{lem: parameters}\ref{item: parameters 3}, then by \eqref{eq: stopping time} and the fact that $i \leq \tau_P$, we must have
    \begin{align*}
         \tau_P \leq i-1 \leq \tau_P -1,
    \end{align*}
    which is a contradiction.

    We then rule out the case $S(\gamma) \subset \pi_{\sigma\phi}^i P(\alpha)$. Observe first that the strict subset means that $i\geq 1$ and that by Lemma \ref{lem: dyadic lattice} we can write $\pi_{\sigma\phi}^i P(\alpha) = \pi^{j} S(\gamma)$ for an integer $j \geq 1$. However, $S(\gamma)$ is a rectangle in $\mathcal{F}_{s_0,r}$, that is, $\pi^{k} S(\gamma) \notin \hat{\mathcal{F}}_{s_0,r}$ for every integer $k \geq 1$ such that the parent is defined. This means that $\pi_{\sigma\phi}^i P(\alpha) \notin \hat{\mathcal{F}}_{s_0,r}$, which we already showed to lead to a contradiction. This means that $\pi_{\sigma\phi}^i P(\alpha) \subseteq S(\gamma)$ is the only possible case, finishing the proof.
\end{proof}

The next result is the final component needed for the stopping time argument so that we can properly iterate the parabolic reverse median inequality. While the following result is technical, it states that we can cover however large portion of the chains generated by the translated parent operator from the rectangles in $\mathcal{F}_{s_0,r}\big(f,R(\gamma_0)\big)$. In particular, we can choose our cover to only consist of those rectangles that are close to the end of the chain of translated parent rectangles. In the following result recall that $(\tau_P-H)_+ = \max\{\tau_P-H,0\}$.

\begin{lemma} \label{lem: exponential decay}
    Let $0<s_0<r <1$ and $\sigma \in \{-1,1\}$. Suppose for a nonnegative and measurable $f$ there exists a constant $C_1\geq 1$ such that
    \begin{align}
        M_{r}\big(f,R(\gamma_0)\big) \leq C_1 M_{s_0}\big(f,R^{\sigma\Phi}(\gamma_0)\big) \label{eq: exponential decay initial}
    \end{align}
    for every parabolic rectangle $R(\gamma_0)\subseteq\Rn$ with any $0\leq \gamma_0 \leq 1/2$. Then, there exists $\eta = \eta(n,p) \in (0,1)$ such that given $R(\gamma_0)$ as above, every $H \in \N$ satisfies
    \begin{align*}
        \Big|\bigcup_{P(\alpha) \in \mathcal{F}_{s_0,r}}\bigcup_{i= (\tau_P-H)_+}^{\tau_P}\pi^i_{\sigma\phi} P(\alpha)\Big| \geq \frac{1-\eta}{1-\eta+\eta^{H+1}} \Big|\bigcup_{P(\alpha) \in \mathcal{F}_{s_0,r}}\bigcup_{i= 0}^{\tau_P}\pi^i_{\sigma\phi} P(\alpha)\Big|,
    \end{align*}
    where $\mathcal{F}_{s_0,r} = \mathcal{F}_{s_0,r}\big(f,R(\gamma_0)\big)$, $\tau_P = \tau_{s_0,\lambda,\sigma}\big(f,P(\alpha)\big)$ and $\lambda = C_1 M_{s_0}\big(f,R^{\sigma\Phi}(\gamma_0)\big)$.
\end{lemma}

\begin{proof}
    Let $0<s_0< r<1$ and $\sigma = \{-1,1\}$, and fix a parabolic rectangle $R(\gamma_0) \subseteq \Rn$ with $0\leq \gamma_0 \leq 1/2$. Consider $E_r = E_r\big(f,R(\gamma_0)\big)$, $\mathcal{F}_{s_0,r} = \mathcal{F}_{s_0,r}\big(f,R(\gamma_0)\big)$ and $\lambda = C_1 M_{s_0}\big(f,R^{\sigma\Phi}(\gamma_0)\big)$, and fix $H \in \N$.
    
    To prove the statement, it is better to divide the collections $\bigcup_{P(\alpha) \in \mathcal{F}_{s_0,r}}\bigcup_{i= (\tau_P-H)_+}^{\tau_P} \{\pi^i_{\sigma\phi} P(\alpha)\}$ into layers. For any $k \in \N$ define
    \begin{align*}
        \mathcal{G}_k = \big\{ P(\alpha) \in \mathcal{D}^{\textnormal{ext}}\big(R(\gamma_0)\big)\,:\, P(\alpha) = \pi_{\sigma \phi}^{\tau_S-k} S(\gamma),\, S(\gamma) \in \mathcal{F}_{s_0,r}, \, \tau_S = \tau_{s_0,\lambda, \sigma}\big(f,S(\gamma)\big) \geq k\big\}.
    \end{align*}
    Since the stopping time $\tau_S$ is well-defined by Lemma \ref{lem: stopping time F}\ref{item: stopping time F FsubsetG}, the collections $\mathcal{G}_k$ are well-defined. Observe that if $P(\alpha) \in \mathcal{G}_k$ for any $k= 0,\dots, H$, then $P(\alpha) = \pi_{\sigma\phi}^i S(\gamma)$ with $0 \leq \beta \leq 1/2$ for
    \begin{align*}
         i = \tau_S - k = (\tau_S-H)_+,\dots, \tau_S 
    \end{align*}
    and $S(\gamma) \in \mathcal{F}_{s_0,r}$ with $0\leq \gamma \leq 1/2$. On the other hand, if we take any rectangle in the collection $\bigcup_{P(\alpha) \in \mathcal{F}_{s_0,r}}\bigcup_{i= (\tau_P-H)_+}^{\tau_P} \{\pi^i_{\sigma\phi} P(\alpha)\}$, then for any $i = (\tau_P-H)_+,\dots, \tau_P$ we may write $\pi_{\sigma\phi}^{i} P(\alpha) = \pi_{\sigma\phi}^{\tau_P- k} P(\alpha)$, where $P(\alpha) \in \mathcal{F}_{s_0,r}$ and
    \begin{align*}
        k = \tau_P -i = 0,\dots, \min\{H,\tau_P\}.
    \end{align*}
    Thus, the collections $\mathcal{G}_k$ and the translated parents of rectangles in $\mathcal{F}_{s_0,r}$ have the following relationship
    \begin{align}
        \bigcup_{k=0}^{H} \mathcal{G}_k = \bigcup_{P(\alpha) \in \mathcal{F}_{s_0,r}}\bigcup_{i= (\tau_P-H)_+}^{\tau_P} \big\{\pi^i_{\sigma\phi} P(\alpha)\big\} \label{eq: exponential decay GkH}
    \end{align}
    for every $H \in \N$. Moreover, for the limiting case we have
    \begin{align}
        \bigcup_{k=0}^{\infty} \mathcal{G}_k = \bigcup_{P(\alpha) \in \mathcal{F}_{s_0,r}}\bigcup_{i= 0}^{\tau_P} \big\{\pi^i_{\sigma\phi} P(\alpha)\big\}. \label{eq: exponential decay Gkinfty}
    \end{align}

     Observe that if $P(\alpha) \in \mathcal{G}_{k+1} \subseteq \mathcal{D}^{\textnormal{ext}}\big(f,R(\gamma_0)\big)$ with $0\leq \alpha \leq 1/2$, then there exists $S(\gamma) \in \mathcal{F}_{s_0,r}$ with $0\leq \gamma \leq 1/2$ such that $ P(\alpha) = \pi_{\sigma\phi}^{\tau_S -k -1} S(\gamma)$, where $\tau_S \geq k+1$. On the other hand, by Lemma \ref{lem: stopping time F} there exists $m_S\geq 1$ such that $S(\gamma) \in \mathcal{D}_{m_S}\big(S(\gamma)\big)$ and $\tau_S \leq m_S-1$. This means that $\tau_S - k - 1 \leq \tau_S -1 \leq m_S -2$. Consequently, the parent of $P(\alpha)$ exists, and we may define then the parent collection of $\mathcal{G}_{k+1} \subseteq \mathcal{D}^{\textnormal{ext}}\big(R(\gamma_0)\big)$, that is, 
    \begin{align*}
        \pi\mathcal{G}_{k+1} = \{\pi P(\alpha)\,:\, P(\alpha) \in \mathcal{G}_{k+1}, \}
    \end{align*}
    and the translated parent collection of $\mathcal{G}_{k+1}\subseteq \mathcal{D}^{\textnormal{ext}}\big(R(\gamma_0)\big)$, that is,
    \begin{align*}
        \pi_{\sigma\phi}\mathcal{G}_{k+1} = \{\pi_{\sigma\phi} P(\alpha)\,:\, P(\alpha) \in \mathcal{G}_{k+1} \}.
    \end{align*}
    Moreover, we also have 
    \begin{align*}
        \pi_{\sigma\phi}P(\alpha) = \pi_{\sigma\phi}\big(\pi_{\sigma\phi}^{\tau_S -k-1} S(\gamma)\big) = \pi_{\sigma\phi}^{\tau_S -k} S(\gamma),
    \end{align*}
    and since $\tau_S \geq k +1 $, then obviously $\tau_S \geq k$ and hence $\pi_{\sigma\phi}P(\alpha) \in \mathcal{G}_{k}$, which shows that
    \begin{align}
        \pi_{\sigma\phi}\mathcal{G}_{k+1} \subseteq \mathcal{G}_k. \label{eq: exponential decay Gk subset}
    \end{align}

    To prove our statement, we shall concentrate on proving the following exponential decay
    \begin{align}
        |G_{k+1}| = \Big|\bigcup_{P(\alpha) \in \mathcal{G}_{k+1}} P(\alpha)\Big| \leq \eta \Big| \bigcup_{P(\alpha) \in \mathcal{G}_k} P(\alpha) \Big| = \eta |G_k| \label{eq: exponential decay GK estimate}
    \end{align}
    for every $k \in \N$, where $\eta = \eta(n,p) \in (0,1)$. To prove this, fix $k \in \N$ and consider
    \begin{align}
        \begin{split}
        |G_{k+1}| &\leq \sum_{P(\alpha)\in \mathcal{G}_{k+1}} |P(\alpha)| = \sum_{Q(\beta)\in \pi \mathcal{G}_{k+1}} \sum_{S(\alpha)\in \mathcal{D}_1(Q(\beta))\cap \mathcal{G}_{k+1}} |S(\alpha)| \\
        &=\sum_{Q(\beta)\in \pi \mathcal{G}_{k+1}}  \frac{\big|\mathcal{D}_1\big(Q(\beta)\big)\cap \mathcal{G}_{k+1}\big|}{\big|\mathcal{D}_1\big(Q(\beta)\big)\big|}|Q(\beta)|,
        \end{split}\label{eq: exponential decay Gk1}
    \end{align}
    where $|\cdot|$ is used to denote the cardinality of the collections $\mathcal{D}_1\big(Q(\beta)\big)\cap \mathcal{G}_{k+1}$ and $\mathcal{D}_1\big(Q(\beta)\big)$. Note that by Lemma \ref{lem: dyadic m properties}\ref{item: dyadic m properties cardinality}\ref{item: dyadic m properties recursion} the cardinality of $\mathcal{D}_1\big(Q(\beta)\big)$ is indeed finite. We shall show that $|\mathcal{D}_1\big(Q(\beta)\big)\cap \mathcal{G}_{k+1}| \leq |\mathcal{D}_1\big(Q(\beta)\big)| -1$ for every $Q(\beta) \in \pi\mathcal{G}_{k+1}$.
    
    To prove this claim we assume the opposite, that is,
    \begin{align}
        \mathcal{D}_1\big(Q(\beta)\big) \cap \mathcal{G}_{k+1} = \mathcal{D}_1\big(Q(\beta)\big) \label{eq: exponential decay missing one}
    \end{align}
    for a fixed $Q(\beta) \in \pi\mathcal{G}_{k+1}$ with $0\leq \beta \leq 1/2$. Observe first that there has to exist at least one $P(\alpha)\in \mathcal{D}_1\big(Q(\beta)\big) \cap \mathcal{G}_{k+1}$ with $0\leq \alpha \leq 1/2$ such that $P(\alpha) \notin \mathcal{F}_{s_0,r}$, since if $P(\alpha) \in \mathcal{F}_{s_0,r}$, then by Lemma \ref{lem: F properties}\ref{item: F properties maximal} there would exist $\hat{P}(\alpha) \in \mathcal{D}_1\big(Q(\beta)\big) \setminus \hat{\mathcal{F}}_{s_0,r}$. Consequently, then $\hat{P}(\alpha) \notin \mathcal{F}_{s_0,r} \subseteq \hat{\mathcal{F}}_{s_0,r}$, and by \eqref{eq: exponential decay missing one} then $\hat{P}(\alpha) \in \mathcal{D}_1\big(Q(\beta)\big) \cap \mathcal{G}_{k+1}$. Therefore, we may assume $P(\alpha) \notin \mathcal{F}_{s_0,r}$.
    
    Since $P(\alpha) \in \mathcal{G}_{k+1}$, there exists $P_0(\alpha_0) \in \mathcal{F}_{s_0,r}$ such that
    \begin{align*}
        P(\alpha) = \pi_{\sigma\phi}^{\tau_0-k-1}P_0(\alpha_0),
    \end{align*}
    where $\tau_0 = \tau_{s_0,\lambda,\sigma}\big(f,P_0(\alpha_0)\big) \geq k+1$. However, we cannot have  $\tau_0 = k+1$, since then we would have 
    \begin{align*}
        P(\alpha) = \pi_{\sigma\phi}^{\tau_0-k-1}P_0(\alpha_0) = P_0(\alpha_0) \in \mathcal{F}_{s_0,r},
    \end{align*}
    which would be a contradiction. Thus, we have $\tau_0 \geq k+2$.

    Applying Lemma \ref{lem: stopping time F}\ref{item: stopping time F GsubsetF} on $P_0(\alpha)$ with index $\tau_0-k-1$, we have $P(\alpha) \cap R(\gamma_0) = \emptyset$ or there exists $S(\gamma) \in \mathcal{F}_{s_0,r}$ with $0\leq \gamma \leq 1/2$ such that $P(\alpha) \subset S(\gamma)$, where the strict subset follows from the fact that $P(\alpha) \notin \mathcal{F}_{s_0,r}$. In the first case, that is, $P(\alpha) \cap R(\gamma_0) = \emptyset$, it follows from the definition of $\mathcal{D}^{\textnormal{ext}}\big(R(\gamma_0)\big)$ and Lemma \ref{lem: dyadic lattice}\ref{item: dyadic lattice nestedness} that $\pi^j P(\alpha) = R^{\theta_0}(\gamma_0)$ for some integer $j \geq 1$ and $\theta_0 \in \Z\setminus\{0\}$. Thus,
    \begin{align*}
         Q(\beta) \cap R(\gamma_0) = \pi P(\alpha) \cap R(\gamma_0) = \emptyset,
    \end{align*}
    and it is then clear that $\mathcal{F}_{s_0,r} \cap \mathcal{D}_1\big(Q(\beta)\big) = \emptyset$, since $\mathcal{F}_{s_0,r} \subseteq \mathcal{D}\big(R(\gamma_0)\big)$. On the other hand, if $P(\alpha) \subset S(\gamma)$, we can write $S(\gamma) = \pi^j P(\alpha)$ for some integer $j \geq 1$, see Lemma \ref{lem: dyadic lattice}\ref{item: dyadic lattice nestedness}. By Lemma \ref{lem: F properties}\ref{item: F properties disjointedness} we must have then $\mathcal{F}_{s_0,r} \cap \mathcal{D}_1\big(Q(\beta)\big) = \emptyset$, since $S(\gamma)$ intersects every rectangle in $\mathcal{D}_1\big(Q(\beta)\big)$.

    Knowing that  $\mathcal{F}_{s_0,r} \cap \mathcal{D}_1\big(Q(\beta)\big) = \emptyset$, by \eqref{eq: exponential decay missing one} we can fix $P(\alpha) \in \mathcal{D}_1\big(Q(\beta)\big) \cap \mathcal{G}_{k+1}$ satisfying $P(\alpha) \notin \mathcal{F}_{s_0,r}$ anywhere in $\mathcal{D}_1\big(Q(\beta)\big)$. In particular, depending on $\sigma$ we choose $P(\alpha)$ from the upper or lower edge of $Q(\beta)$, that is, $P(\alpha)$ satisfies
    \begin{align}
        P^{-\sigma\psi}(\alpha) \in \mathcal{D}_1\big(Q(\beta)\big), \label{eq: exponential decay -psi1}
    \end{align}
    whenever  $0\leq \psi  \leq \lfloor 2^{dp} \rfloor - 1$ or $0\leq \psi \leq \lceil 2^{dp} \rceil - 1$ for $\psi \in \N$, depending on the number of dyadic rectangles along the temporal axis, see Lemma \ref{lem: dyadic m properties}\ref{item: dyadic m properties cardinality}. 
    
    Using Lemma \ref{lem: parent distance} we estimate the distance between $P(\alpha)$ and $P_0(\alpha_0)$ with
    \begin{align*}
        P(\alpha) = \pi_{\sigma\phi}^{\tau_0-k-1}P_0(\alpha_0) = \pi_{\sigma \psi} \pi^{\tau_0 -k-2}P_0(\alpha_0),
    \end{align*}
    where recall $\tau_0 \geq k +2$, or equivalently 
    \begin{align*}
        \pi^{\tau_0 -k-1}P_0(\alpha_0) = P^{-\sigma\psi}(\alpha),
    \end{align*}
    where $0 \leq \psi \leq 2\phi$ and $\psi \in \N$. However, because $2 \phi \leq \lfloor 2^{dp} \rfloor - 1$ by Lemma \ref{lem: parameters}\ref{item: parameters 6}, then \eqref{eq: exponential decay -psi1} and the above imply that
    \begin{align*}
        P_0(\alpha_0) \subseteq \pi^{\tau_0 -k-1}P_0(\alpha_0) = P^{-\sigma\psi}(\alpha) \in  \mathcal{D}_1\big( Q(\beta)\big).
    \end{align*}
    Since $P_0(\alpha_0) \in \mathcal{F}_{s_0,r} \subseteq \mathcal{D}\big(R(\gamma_0)\big)$, it follows by the above and Lemma \ref{lem: dyadic lattice}\ref{item: dyadic lattice unique chain} that $Q(\beta) \subseteq R(\gamma_0)$, implying $P(\alpha) \subseteq R(\gamma_0)$. Now, similarly as before, applying Lemma \ref{lem: stopping time F}\ref{item: stopping time F GsubsetF} on $P_0(\alpha_0)$ with index $\tau_0-k-1 $, we must have 
    \begin{align*}
        P(\alpha) = \pi_{\sigma\phi}^{\tau_0-k-1} P_0(\alpha) \subset S(\gamma)
    \end{align*}
    for some $S(\gamma) \in \mathcal{F}_{s_0,r}$, since $P(\alpha) \cap R(\gamma_0) = \emptyset$ is not possible, and recall $P(\alpha) \notin \mathcal{F}_{s_0,r}$, so we must also have a strict subset. In particular, by Lemma \ref{lem: dyadic lattice}\ref{item: dyadic lattice nestedness} we have $S(\gamma) = \pi^j P(\alpha)$ for some $j \geq 1$. However, now by Lemma \ref{lem: dyadic lattice}\ref{item: dyadic lattice unique chain} we have $Q(\beta) \subseteq S(\gamma)$, which in turn by \eqref{eq: exponential decay -psi1} implies 
    \begin{align*}
        P_0(\alpha_0) \subseteq \pi^{\tau_0 -k-1}P_0(\alpha_0) = P^{-\sigma\phi}(\alpha) \subset Q(\beta) \subseteq S(\gamma).
    \end{align*}
    This is a contradiction since $\mathcal{F}_{s_0,r}$ is a collection of pairwise disjoint rectangles by Lemma \ref{lem: F properties}\ref{item: F properties disjointedness}, while $P_0(\alpha_0),S(\gamma) \in \mathcal{F}_{s_0,r}$. Therefore, the assumption $\mathcal{D}_1\big(Q(\beta)\big) \cap \mathcal{G}_{k+1} = \mathcal{D}_1\big(Q(\beta)\big)$ is false, and we must have
     \begin{align}
         \big|\mathcal{D}_1\big(Q(\beta)\big)\cap \mathcal{G}_{k+1}\big| \leq \big|\mathcal{D}_1\big(Q(\beta)\big)\big| -1. \label{eq: exponential decay finite cardinality}
     \end{align}

    We can now make progress on proving \eqref{eq: exponential decay GK estimate}. Using \eqref{eq: exponential decay finite cardinality} and Lemma \ref{lem: dyadic m properties}\ref{item: dyadic m properties cardinality} on \eqref{eq: exponential decay Gk1} gives us
    \begin{align*}
        |G_{k+1}| &=\sum_{Q(\beta)\in \pi \mathcal{G}_{k+1}}  \frac{\big|\mathcal{D}_1\big(Q(\beta)\big)\cap \mathcal{G}_{k+1}\big|}{|\mathcal{D}_1\big(Q(\beta)\big)|}|Q(\beta)| \\
        &\leq\sum_{Q(\beta)\in \pi \mathcal{G}_{k+1}}  \bigg(1-\frac{1}{\big|\mathcal{D}_1\big(Q(\beta)\big)\big|}\bigg) |Q(\beta)|\\
        &\leq \sum_{Q(\beta)\in \pi \mathcal{G}_{k+1}}  \Big(1-\frac{1}{2^{dn}\cdot \lceil2^{dp} \rceil}\Big) |Q(\beta)|\\
        &= \eta \sum_{Q(\beta)\in \pi \mathcal{G}_{k+1}}  |Q(\beta)|,
    \end{align*}
    where $\eta = 1-\big(2^{dn} \lceil2^{dp}\rceil\big)^{-1} \in (0,1)$. Since every $Q(\beta) \in \pi_{\sigma\phi} \mathcal{G}_{k+1}$ can be uniquely written as $Q(\beta) = \hat{Q}(\beta) + \big(0,\sigma\phi l_t\big(\hat{Q}(\beta)\big)\big)$ for some $\hat{Q}(\beta) \in \pi \mathcal{G}_{k+1}$, and vice versa, and since the measure the Lebesgue measure is translation invariant, we have
    \begin{align}
        |G_{k+1}| \leq \eta \sum_{Q(\beta)\in \pi \mathcal{G}_{k+1}}  |Q(\beta)| =\eta \sum_{Q(\beta)\in \pi_{\sigma\phi} \mathcal{G}_{k+1}}  |Q(\beta)|. \label{eq: exponential decay Gk2}
    \end{align}

    Next, show that $\pi_{\sigma\phi}\mathcal{G}_{k+1}$ is a collection of pairwise disjoint rectangles. Therefore, let us assume the opposite, that is, there exist $P(\alpha),Q(\beta) \in \pi_{\sigma\phi}\mathcal{G}_{k+1}$  with $\alpha,\beta\in[0,1/2]$ such that $P(\alpha) \cap Q(\beta) \neq \emptyset$ while $P(\alpha) \neq Q(\beta)$. By Lemma \ref{lem: dyadic lattice}\ref{item: dyadic lattice nestedness} we may assume without loss of generality that $P(\alpha) = \pi^j Q(\beta)$ for integer $j \geq 1$. On the other hand, since $P(\alpha),Q(\beta) \in \pi_{\sigma\phi}\mathcal{G}_{k+1}$, we can write
    \begin{align*}
        P(\alpha) = \pi_{\sigma\phi}\big(\pi_{\sigma\phi}^{\tau_0 - k-1} P_0(\alpha_0)\big) = \pi_{\sigma\phi}^{\tau_0 - k} P_0(\alpha_0)
    \end{align*}
    for $P_0(\alpha_0) \in \mathcal{F}_{s_0,r}$, where $\tau_0 = \tau_{s_0,\lambda,\sigma}\big(f,P_0(\alpha_0)\big)\geq k+1$ and
    \begin{align*}
        Q(\beta) = \pi_{\sigma\phi}\big(\pi_{\sigma\phi}^{\tau_1 - k-1} Q_0(\beta_0)\big) = \pi_{\sigma\phi}^{\tau_1 - k} Q_0(\beta_0)
    \end{align*}
    for $Q_0(\beta_0) \in \mathcal{F}_{s_0,r}$, where  and $\tau_1 = \tau_{s_0,\lambda,\sigma}\big(f,Q_0(\beta_0)\big) \geq k+1$.

    By Lemma \ref{lem: parent distance} we have
    \begin{align*}
        Q(\beta) = \pi_{\sigma\psi} \pi^{\tau_1 -k -1}Q_0(\beta_0)
    \end{align*}
    for $0 \leq \psi \leq 2\phi$, which means that 
    \begin{align*}
        \pi^{\tau_1-k}Q_0(\beta_0) &=  Q^{-\sigma\psi}(\beta) = Q(\beta) + \big(0,-\sigma\psi l_t\big(Q(\beta)\big)\big) \\
        &\subseteq P(\alpha) + \big(0,-\sigma\psi l_t\big(Q(\beta)\big)\big).
    \end{align*}
    Then, by Lemma \ref{lem: dyadic m properties}\ref{item: dyadic m properties size} and Lemma \ref{lem: parameters}\ref{item: parameters 4} the temporal translation is limited by
    \begin{align*}
        \psi l_t\big(Q(\beta)\big) \leq 2 \cdot 2^{-jdp+1}\phi l_t\big(\pi^jQ(\beta)\big) \leq l_t\big(P(\alpha)\big).
    \end{align*}
    This means that by the grid structure of $\mathcal{D}^\textnormal{ext}\big(R(\gamma_0)\big)$ and the nestedness property of Lemma \ref{lem: dyadic lattice}\ref{item: dyadic lattice nestedness} the rectangle $\pi^{\tau_1-k}Q_0(\beta_0)$ is either contained in $P(\alpha)$ or $P^{-\sigma}(\alpha)$. To be more precise, we have
    \begin{align*}
        P^{-\sigma \theta_0}(\alpha) = \pi^{\tau_1 -k +j'}Q_0(\beta_0),
    \end{align*}
    for some $j'\in\N$, where $\theta_0\in \{0,1\}$.

    Since $Q_0(\beta_0)$ is a rectangle in $\mathcal{F}_{s_0,r}$, then $\pi^{\tau_1 -k+j'}Q_0(\beta_0) \notin\hat{\mathcal{F}}_{s_0,r}$, since $\tau_1 -k+j' \geq 1$. Thus, by \eqref{eq: Er} and \eqref{eq: Fs} we get
    \begin{align*}
        \big|\big\{(x,t)\in P^{-\sigma \theta_0}(\alpha) \,:\, f(x,t) \leq M_r\big(f,R(\gamma_0)\big) \big\}\big| &=|P^{-\sigma \theta_0}(\alpha) \cap E_r| \\
        &= |\pi^{\tau_1-k+j'}Q_0(\beta_0) \cap E_r| \\
        &> s_0 |\pi^{\tau_1 -k+j'}Q_0(\beta_0)| \\
        &= s_0 |P^{-\sigma \theta_0}(\alpha)|.
    \end{align*}
    Now, by considering the complement of the lower level set, Lemma \ref{lem: median basics}\ref{item: median basics inf} and \eqref{eq: exponential decay initial} imply
    \begin{align*}
        M_{s_0} \big(f,P^{-\sigma \theta_0}(\alpha)\big) \leq M_r\big(f,R(\gamma_0)\big) \leq C_1 M_{s_0}\big(f,R^{\sigma\Phi}(\gamma_0)\big) = \lambda.
    \end{align*}
    On the other hand, we can express $P^{-\sigma \theta_0}(\alpha)$ as
    \begin{align*}
        P^{-\sigma \theta_0}(\alpha) &= P(\alpha) + \big(0,-\sigma\theta_0l_t\big(P(\alpha)\big)\big) \\
        &= \pi_{\sigma\phi}^{\tau_0 - k} P_0(\alpha_0) + \big(0,-\sigma\theta_0l_t\big(\pi^{\tau_0-k}P_0(\alpha_0)\big)\big) \\
        &= \pi_{\sigma(\phi-\theta_0)} \pi_{\sigma\phi}^{\tau_0 - k -1} P_0(\alpha_0)
    \end{align*}
    Since $\phi -\theta_0 \in [\theta_1,\theta_2]$ by Lemma \ref{lem: parameters}\ref{item: parameters 3}\ref{item: parameters 5}, then \eqref{eq: stopping time} implies
    \begin{align*}
        \tau_0 = \tau_{s_0,\lambda,\sigma}\big(f,P_0(\alpha_0)\big) \leq \tau_0 - k-1 \leq \tau_0 -1,
    \end{align*}
    which is a contradiction. Hence $\pi_{\sigma\phi}\mathcal{G}_{k+1}$ is a collection of pairwise disjoint rectangles.

    We can finally finish proving \eqref{eq: exponential decay GK estimate}. We use the fact that  $\pi_{\sigma\phi}\mathcal{G}_{k+1}$ is a collection of pairwise disjoint rectangles and \eqref{eq: exponential decay Gk subset} on \eqref{eq: exponential decay Gk2}, giving us the desired
    \begin{align*}
        |G_{k+1}| &\leq \eta \sum_{Q(\beta)\in \pi_{\sigma\phi} \mathcal{G}_{k+1}}  |Q(\beta)| \\
        &= \eta \Big|\bigcup_{Q(\beta)\in \pi_{\sigma\phi} \mathcal{G}_{k+1}} Q(\beta)\Big| \\
        &\leq \eta \Big|\bigcup_{Q(\beta)\in \mathcal{G}_{k}} Q(\beta)\Big| \\
        &= \eta |G_k|.
    \end{align*}
    Iterating the above, we obtain an exponential estimate for the measures of the unions of $G_k$ as 
    \begin{align*}
        \Big|\bigcup_{i=H+1}^{\infty} G_i \Big| \leq \sum_{i=H+1}^\infty |G_i|\leq \sum_{i=H+1}^\infty \eta^i |G_0| \leq \frac{\eta^{H+1}}{1-\eta}\Big|\bigcup_{i=0}^{H} G_i\Big|
    \end{align*}
    for any fixed $H \in \N$. Since the tail of the union has an upper bound, we naturally have a lower bound for the front end of the union. We have
    \begin{align*}
        \Big|\bigcup_{i=0}^{\infty} G_i\Big| &\leq \Big|\bigcup_{i=0}^{H} G_i \Big|+\Big|\bigcup_{i=H+1}^{\infty} G_i \Big| \leq \Big(1+ \frac{\eta^{H+1}}{1-\eta}\Big)\Big|\bigcup_{i=0}^{H} G_i\Big|,
    \end{align*}
    where the coefficient depending on $\eta$ can be transferred to the other side, resulting in.
    \begin{align*}
         \Big|\bigcup_{i=0}^{H} G_i \Big| \geq \frac{1-\eta}{1-\eta+\eta^{H+1}} \Big|\bigcup_{i=0}^{\infty} G_i\Big|.
    \end{align*}
    Using the definition of $G_i$ and substituting \eqref{eq: exponential decay GkH} and \eqref{eq: exponential decay Gkinfty} we have
    \begin{align*}
        \Big|\bigcup_{P(\alpha) \in \mathcal{F}_{s_0,r}}\bigcup_{i= (\tau_P-H)_+}^{\tau_P}\pi^i_{\sigma\phi} P(\alpha)\Big| \geq \frac{1-\eta}{1-\eta+\eta^{H+1}}  \Big|\bigcup_{P(\alpha) \in \mathcal{F}_{s_0,r}}\bigcup_{i= 0}^{\tau_P}\pi^i_{\sigma\phi} P(\alpha)\Big|,
    \end{align*}
    finishing the proof.
\end{proof}

\subsection{Iteration scheme}
The preliminary work for the stopping time argument can now be used to iterate the parabolic median inequality of Definition \ref{def: reverse median inequality} without accumulating the time-lag. Our iteration scheme for the reverse median inequality is based on the following self-improvement property of the parabolic reverse median inequality, which we obtain by gathering the preliminary results of Section \ref{sec: stopping time}.

While the improved reverse median inequality uses the fixed translation of $\Phi$, this is not an issue thanks to the time-lag invariance of the median $(q,\theta)$-condition, see Corollary \ref{cor: median condition translation}.

\begin{lemma} \label{lem: reverse median self improvement}
    Let $0<s_0<r_0 \leq r<1$ and $|\theta|>1$ such that $0<\rho\leq r_0-s_0<1$ and $\sigma = \textnormal{sgn}(\theta)$. Suppose for a nonnegative and measurable $f$ there exist constants $C_0,C_1 >0$ such that
    \begin{align}
        M_{r_0}\big(f,R(\gamma_0)\big) \leq C_0 M_{s_0}\big(f,R^\theta(\gamma_0)\big)\label{eq: reverse median self improvement initial1}
    \end{align}
    and
    \begin{align}
        M_{r}\big(f,R(\gamma_0)\big) \leq C_1 M_{s_0}\big(f,R^{\sigma\Phi}(\gamma_0)\big) \label{eq: reverse median self improvement initial2}
    \end{align}
    for every parabolic rectangle $R(\gamma_0)\subseteq\Rn$ with any $0\leq \gamma_0 \leq 1/2$. If 
    \begin{align}
        KC_1^{-\mu} \leq \frac{1}{2}\rho(1-r), \label{eq: reverse median self improvement initial3}
    \end{align}
    where $K,\mu>0$ are constants from Lemma \ref{lem: intermediate space}, then there exist constants $c = c(\rho,r_0) \in (0,1)$ and $C_\iota \geq c^{-1/\mu} $ such that
    \begin{align*}
        M_{r'}\big(f,R(\gamma_0)\big) \leq C_\iota C_1 M_{s_0}\big(f,R^{\sigma\Phi}(\gamma_0)\big)
    \end{align*}
    for every parabolic rectangle $R(\gamma_0) \subseteq \Rn$ with any $0 \leq \gamma_0\leq 1/2$, where $r<r'<1$ satisfies $1-r' = c(1-r)$. In particular, then $C_\iota = C_\iota(n,p,|\theta|,\rho,C_0)$.
\end{lemma}

\begin{proof}
    Let $0<s_0<r_0\leq r<1$ and $|\theta| >1$ such that $0<\rho\leq r_0-s_0<1$ and $\sigma = \textnormal{sgn}(\theta)$. Fix a parabolic rectangle $R(\gamma_0) \subseteq \Rn$ with $0\leq \gamma_0 \leq 1/2$, and write $E_r = E_r\big(f,R(\gamma_0)\big)$ and $\mathcal{F}_{s_0,r} = \mathcal{F}_{s_0,r}\big(f,R(\gamma_0)\big)$ for short. Furthermore, we write
    \begin{align*}
        F = \bigcup_{P(\alpha)\in \mathcal{F}_{s_0,r}}P(\alpha),
    \end{align*}
    and define the exceptional set 
    \begin{align*}
        N = R(\gamma_0)\setminus (E_r \cup F).
    \end{align*}
    By Lemma \ref{lem: E N union} we also know that $|N| = 0$.
    
    The definition of $N$ implies the following three statements
    \begin{align}
        R(\gamma_0) \setminus (E_r\cup N) \subseteq F \quad \textnormal{ and}\quad E_r\cup F = R(\gamma_0)\setminus N \quad \textnormal{and} \quad R(\gamma_0) \setminus F \subseteq E_r \cup N. \label{eq: self improvement E and complement}
    \end{align}
    Since $|N| = 0$, with the first of \eqref{eq: self improvement E and complement} we can further write
    \begin{align*}
        |F| &= \big|(E_r\cup N) \cap F\big| + \big|\big(R(\gamma_0)\setminus (E_r\cup N)\big) \cap F\big| \\
        &= |E_r \cap F| + \big|R(\gamma_0)\setminus E_r\big| \\
        &\leq s_0|F| + (1-r)|R(\gamma_0)|,
    \end{align*}
    where the last inequality comes from the definitions \eqref{eq: Er} and \eqref{eq: Fs} and from Lemma \ref{lem: median basics}\ref{item: median basics median}. Absorbing the term $s_0|F|$ to the left hand side, gives us the estimate
    \begin{align}
        |F| \leq \frac{1-r}{1-s_0}|R(\gamma_0)|, \label{eq: self improvement F upper estimate}
    \end{align}
    which is equivalent with
    \begin{align}
        |R(\gamma_0)\setminus F| \geq \frac{r-s_0}{1-s_0}|R(\gamma_0)|. \label{eq: self improvement F lower estimate}
    \end{align}

    Consider then the following unions of rectangles 
    \begin{align*}
       S_H = \bigcup_{P(\alpha) \in \mathcal{F}_{s_0,r}}\bigcup_{i= (\tau_P-H)_+}^{\tau_P}\pi^i_{\sigma\phi} P(\alpha) \subseteq S  \quad \textnormal{and} \quad S = \bigcup_{P(\alpha) \in \mathcal{F}_{s_0,r}}\bigcup_{i= 0}^{\tau_P}\pi^i_{\sigma\phi} P(\alpha)
    \end{align*}
    for $H \in \N$ yet to be fixed, where $\tau_P = \tau_{s_0,\lambda,\sigma}\big(f,P(\alpha)\big)$ and $\lambda = C_1M_{s_0}\big(f,R^{\sigma\Phi}(\gamma_0)\big)$. Observe that by Lemma \ref{lem: stopping time F}\ref{item: stopping time F FsubsetG} using the second reverse median inequality \eqref{eq: reverse median self improvement initial2} as its setting, the sets $S$ and $S_H$ are well-defined, since each $P(\alpha) \in \mathcal{F}_{s_0,r}$ with $0\leq \alpha \leq 1/2$ has a finite stopping time. Moreover, we have $P(\alpha) = \pi_{\sigma_\phi}^0 P(\alpha) \subseteq S$, hence, $F \subseteq R(\gamma_0) \cap S$. On the other hand, apply Lemma \ref{lem: intermediate space} using \eqref{eq: reverse median self improvement initial1} as the setting to obtain
    \begin{align*}
        S \subseteq \bigcup_{0\leq \psi \leq KC_1^{-\mu}} R^\psi(\gamma_0).
    \end{align*}
    for constants $\mu = \mu(n,p,|\theta|,
    \rho,C_0) >0$ and $K = K(n,p,|\theta|,\rho,C_0)>0$. Consequently, the measure of $S\setminus R(\gamma_0)$ satisfies
    \begin{align}
        \begin{split}
        |S\setminus R(\gamma_0)| \leq \Big|\Big(\bigcup_{0\leq \psi \leq KC_1^{-\mu}} R^\psi(\gamma_0)\Big) \setminus R(\gamma_0)\Big| = KC_1^{-\mu} |R(\gamma_0)|.
        \end{split} \label{eq: self improvement S interim space}
    \end{align}
    Finally, by Lemma \ref{lem: exponential decay} the measures of $S$ and $S_H$ have the following relationship
    \begin{align}
        |S_H| \geq \frac{1-\eta}{1-\eta+\eta^{H+1}}|S| \label{eq: self improvement S decay}
    \end{align}
    for $\eta = \eta(n,p) \in (0,1)$.

    Define a constant $h = (1-r_0)(1-s_0)^{-1} \in (0,1)$ and
    \begin{align*}
        F_h = R(\gamma_0) \cap S_H,
    \end{align*}
    where we fix $H\in \N$ to be the smallest number satisfying
    \begin{align}
        \frac{\eta^{H+1}}{1-\eta+\eta^{H+1}} &\leq \frac{1}{2}\rho. \label{eq: self improvement H estimate}
    \end{align}
    Such $H$ indeed exists since $\eta^{H+1}(1-\eta+\eta^{H+1})^{-1} \rightarrow 0$, when $H \rightarrow \infty$. By Lemma \ref{lem: stopping time F}\ref{item: stopping time F GsubsetF} we have the following relation
    \begin{align}
        F_h = R(\gamma_0) \cap S_H \subseteq R(\gamma_0) \cap S  \subseteq F. \label{eq: self improvement SH subset F}
    \end{align}
    Moreover, define a constant $C_\iota \geq C_{\textnormal{d}}^{H+1} \geq 1$ yet to be fixed, where $C_{\textnormal{d}} = C_{\textnormal{d}}(n,p,|\theta|,\rho,\theta_1,\theta_2,C_0) \geq 2$ is the doubling constant from Corollary \ref{cor: median doubling} with the reverse median inequality \eqref{eq: reverse median self improvement initial1} as the setting. Since $\theta_1$ and $\theta_2$ are fixed in Lemma \ref{lem: parameters}, we could omit them from the dependencies, however, for the following argument they indicate the translation interval where the doubling property applies. Without loss of generality we can also require $C_{\textnormal{d}} \geq \big((1+\eta)\eta^{-1}\big)^{1/\mu}$. Consequently, $C_\iota = C_\iota(n,p,|\theta|,\rho,C_0)$, where the dependencies are inherited from $H$, $C_{\textnormal{d}}$ and $\mu$.

    We claim that
    \begin{align}
        M_{r_0}(f,F_h) \leq C_{\textnormal{d}}^{H+1}\lambda \leq C_\iota \lambda. \label{eq: self improvement doubling}
    \end{align}
    To prove \eqref{eq: self improvement doubling}, consider the collection
    \begin{align*}
        \hat{\mathcal{C}}_H = \bigcup_{P(\alpha) \in \mathcal{F}_{s_0,r}}\bigcup_{i= (\tau_P-H)_+}^{\tau_P} \big\{\pi^i_{\sigma\phi} P(\alpha) \cap R(\gamma_0)\big\}.
    \end{align*}
    Note that $\pi^i_{\sigma\phi} P(\alpha) \in \mathcal{D}^{\textnormal{ext}}\big(R(\gamma_0)\big)$, which means that if $\pi^i_{\sigma\phi} P(\alpha) \cap R(\gamma_0) \neq \emptyset$, then $\pi^i_{\sigma\phi} P(\alpha) \cap R(\gamma_0) = \pi^i P(\alpha) \in \mathcal{D}\big(R(\gamma_0)\big)$. By the nestedness property and the fact that the dyadic rectangles have a finite chain of ancestors, see Lemma \ref{lem: dyadic lattice}\ref{item: dyadic lattice nestedness}\ref{item: dyadic lattice unique chain}, we can define the maximal subcollection $\mathcal{C}_H \subseteq \hat{\mathcal{C}}_H$. By maximality, we mean that $\mathcal{C}_H$ is a collection of pairwise disjoint rectangles such that for every $P(\alpha) \in \hat{C}_H$ with $0\leq \alpha \leq 1/2$ there exists $Q(\beta) \in \mathcal{C}_H$ with $0\leq \beta\leq 1/2$ such that $P(\alpha) \subseteq Q(\beta)$. 
    
    Now, for any $P(\alpha) \in \mathcal{C}_H$ with $0 \leq \alpha \leq 1/2$, there exists $S(\gamma) \in \mathcal{F}_{s_0,r}$ with $0 \leq \gamma \leq 1/2$ such that $P(\alpha) = \pi_{\sigma\phi}^{k}S(\gamma)$, where $k = (\tau-H)_+,\dots,\tau$ and $\tau = \tau_{s_0,\lambda,\sigma}\big(f,S(\gamma)\big)$. Since by Lemma \ref{lem: parameters}\ref{item: parameters 3} we have $\phi \in [\theta_1,\theta_2]$, by iterating the doubling property of Corollary \ref{cor: median doubling} using the interval $[\theta_1,\theta_2]$ and Lemma \ref{lem: median basics}\ref{item: median basics monotonicity} get us
    \begin{align*}
        M_{r_0}\big(f,P(\alpha)\big) &= M_{r_0}\big(f,\pi_{\sigma\phi}^{k}S(\gamma)\big) \leq C_{\textnormal{d}} M_{s_0}\big(f,\pi_{\sigma\phi}^{k+1}S(\gamma)\big) \\
        &\leq C_{\textnormal{d}} M_{r_0}\big(f,\pi_{\sigma\phi}^{k+1}S(\gamma)\big) \leq C_{\textnormal{d}}^{\tau -k} M_{r_0}\big(f,\pi_{\sigma\phi}^{\tau}S(\gamma)\big) \\
        &\leq C_{\textnormal{d}}^{\tau -k +1} M_{r_0}\big(f,\pi_{\sigma\theta_0}\pi_{\sigma\phi}^{\tau }S(\gamma)\big) \\
        &\leq C_{\textnormal{d}}^{H+1} \lambda \leq C_\iota \lambda,
    \end{align*}
    where we also used the definition of the stopping time \eqref{eq: stopping time} to introduce $\theta_0 \in [\theta_1,\theta_2]$. Since $\mathcal{C}_H$ is a pairwise disjoint cover of $F_H$, by Lemma \ref{lem: dyadic median}\ref{item: dyadic median 1} there exists $Q(\beta) \in \mathcal{C}_H$ with $0\leq \beta \leq 1/2$ such that $M_{r_0}\big(f,F_H\big) \leq M_{r_0}\big(f,Q(\beta)\big)$.
    Since $P(\alpha)$ was an arbitrary rectangle of $\mathcal{C}_H$, we may assume $P(\alpha) = Q(\beta)$, resulting in
    \begin{align*}
         M_{r_0}(f,F_h) \leq  M_{r_0}\big(f,P(\alpha)\big) \leq C_\iota\lambda,
    \end{align*}
    proving \eqref{eq: self improvement doubling}.
    
    We shall next prove that
    \begin{align}
        \big|R(\gamma_0)\setminus (E_r \cup F_h)\big| \leq (1-h)(1-r)|R(\gamma_0)|. \label{eq: self improvement Fh}
    \end{align}
    Start by observing that \eqref{eq: self improvement H estimate} and \eqref{eq: reverse median self improvement initial3} imply
    \begin{align*}
        \frac{\eta^{H+1}}{1-\eta+\eta^{H+1}}\frac{1-r}{1-s_0} &\leq \frac{1}{2}\frac{1-r}{1-s_0}\rho \leq \frac{1}{2}\frac{1-r}{1-s_0}\rho +\frac{1}{2}\rho(1-r) -KC_1^{-\mu} \\
        &\leq \frac{r_0-s_0}{1-s_0}(1-r) -KC_1^{-\mu}\\
        &= (1-h)(1-r) -KC_1^{-\mu}.
    \end{align*}
    Expand and reorder the terms, and introduce the factor of $|R(\gamma_0)|$ to obtain
    \begin{align*}
          \frac{\eta^{H+1}}{1-\eta+\eta^{H+1}}\frac{1-r}{1-s_0}|R(\gamma_0)| + \big(r + h(1-r) +KC_1^{-\mu}\big) |R(\gamma_0)| &\leq |R(\gamma_0)|.
    \end{align*}
    Using \eqref{eq: self improvement F upper estimate} on the left hand side, and for the right hand side apply the second of \eqref{eq: self improvement E and complement} together with the fact that $F \subseteq S$, giving
    \begin{align*}
         \frac{\eta^{H+1}}{1-\eta+\eta^{H+1}}|F| + \big(r + h(1-r) +KC_1^{-\mu}\big) |R(\gamma_0)| &\leq \big|E_r \cup \big(R(\gamma_0) \cap S\big)\big|.
    \end{align*}
    Apply \eqref{eq: self improvement SH subset F} on the left hand side and split the union on the right hand side into parts, resulting in
    \begin{align*}
          &\phantom{=}\frac{\eta^{H+1}}{1-\eta+\eta^{H+1}}\big|R(\gamma_0) \cap S\big| + \big(r + h(1-r) +KC_1^{-\mu}\big) |R(\gamma_0)| \\
          &\leq \big|R(\gamma_0)\cap S\big| + |E_r|-\big|E_r\cap \big(R(\gamma_0) \cap S\big)\big|,
    \end{align*}
    which after reordering and recalling that $S_H \subseteq S$ takes the form of
    \begin{align*}
        \begin{split}
        \big(r + h(1-r) +KC_1^{-\mu}\big) |R(\gamma_0)| &\leq \Big(1- \frac{\eta^{H+1}}{1-\eta+\eta^{H+1}}\Big)\big|R(\gamma_0)\cap S\big| \\
        &\phantom{=}+ |E_r|-\big|E_r \cap \big(R(\gamma_0) \cap S\big)\big|\\
        &\leq \frac{1-\eta}{1-\eta+\eta^{H+1}}|S| + |E_r|-\big|E_r \cap \big(R(\gamma_0) \cap S_H\big)\big|.
        \end{split}
    \end{align*}
    Finally, we apply \eqref{eq: self improvement S decay} and \eqref{eq: self improvement S interim space} to get
    \begin{align*}
        \big(r + h(1-r) +KC_1^{-\mu}\big) |R(\gamma_0)| &\leq |S_H| + |E_r|-\big|E_r\cap \big(R(\gamma_0) \cap S_H\big)\big| \\
        &= \big|S_H \setminus R(\gamma_0)\big| + \big|E_r \cup \big(R(\gamma_0) \cap S_H\big)\big| \\
        &\leq \big|S \setminus R(\gamma_0)\big| + |E_r \cup F_h| \\
        &\leq K C_1^{-\mu}|R(\gamma_0)| + |E_r \cup F_h|.
    \end{align*}
    After canceling the terms $K C_1^{-\mu}|R(\gamma_0)|$, we obtain
    \begin{align*}
        \big(r + h(1-r)\big) |R(\gamma_0)| &\leq |E_r \cup F_h|,
    \end{align*}
    which proves \eqref{eq: self improvement Fh} by considering the complement of $E_r \cup F_h$.

    Next, we find an estimate for a lower level set. Recall $\lambda = C_1 M_{s_0}\big(f,R^{\sigma\Phi}(\gamma_0)\big)$. We split the following lower level set into two parts as
    \begin{align}
        \begin{split}
        &\phantom{=}\big|R(\gamma_0)\cap \big\{(x,t) \in \Rn\,:\,f(x,t) \leq C_\iota \lambda \big\}\big| \\
        &= \big|F_h \cap \big\{(x,t) \in \Rn\,:\,f(x,t) \leq C_\iota \lambda\big\}\big| \\
        &\phantom{=}+ \big|\big(R(\gamma_0) \setminus F_h\big)\cap \big\{(x,t) \in \Rn\,:\,f(x,t) \leq C_\iota \lambda\big\}\big|.
        \end{split}\label{eq: self improvement two sets}
    \end{align}
    For the first term on the right hand side of \eqref{eq: self improvement two sets} we apply \eqref{eq: self improvement doubling} and Lemma \ref{lem: median basics}\ref{item: median basics median} to obtain
    \begin{align*}
        &\phantom{=}\big|F_h \cap \big\{(x,t) \in \Rn\,:\,f(x,t) \leq C_\iota \lambda\big\}\big| \\
        &\geq \big|F_h\cap \big\{(x,t) \in \Rn\,:\,f(x,t) \leq  M_{r_0}(f,F_h)\big\}\big| \geq r_0|F_h|.
    \end{align*}
    For the second term of the right hand side of \eqref{eq: self improvement two sets} we use the fact that $C_\iota \geq 1$, and then apply \eqref{eq: reverse median self improvement initial2} to obtain
    \begin{align*}
        &\phantom{=}\big|\big(R(\gamma_0) \setminus F_h \big)\cap \big\{(x,t) \in \Rn\,:\,f(x,t) \leq C_\iota \lambda\big\}\big| \\
        &\geq \big|\big(R(\gamma_0) \setminus F_h\big)\cap \big\{(x,t) \in \Rn\,:\,f(x,t) \leq \lambda\big\}\big|\\
        &\geq \big|\big(R(\gamma_0) \setminus F_h \big)\cap \big\{(x,t) \in \Rn\,:\,f(x,t) \leq M_r\big(f,R(\gamma_0)\big)\big\}\big|\\
        &= \big|\big(R(\gamma_0) \setminus F_h \big)\cap E_r \big|.
    \end{align*}
    We substitute the two estimates into \eqref{eq: self improvement two sets} and use the third of \eqref{eq: self improvement E and complement} for the last step, yielding
    \begin{align*}
        &\phantom{=}\big|R(\gamma_0)\cap \big\{(x,t) \in \Rn\,:\,f(x,t) \leq C_\iota \lambda\big\}\big| \\
        &\geq r_0|F_h| + \big|\big(R(\gamma_0) \setminus F_h \big)\cap E_r \big| \\
        &= r_0|R(\gamma_0)| - r_0 \big|R(\gamma_0)\setminus F_h\big| + \big|\big(R(\gamma_0) \setminus F_h \big)\cap E_r \big|\\
        &= r_0|R(\gamma_0)| - r_0\big|\big(R(\gamma_0) \setminus F_h \big)\setminus E_r\big| + (1-r_0)\big|\big(R(\gamma_0) \setminus F_h \big)\cap E_r \big| \\
        &\geq r_0|R(\gamma_0)| - r_0\big|R(\gamma_0) \setminus (F_h \cup E_r)\big| + (1-r_0)\big|\big(R(\gamma_0) \setminus F \big)\cap (E_r\cup N) \big| \\
        &= r_0|R(\gamma_0)| - r_0\big|R(\gamma_0) \setminus (F_h \cup E_r)\big| + (1-r_0)\big|R(\gamma_0) \setminus F\big|.
    \end{align*}
    To obtain a lower bound, we substitute \eqref{eq: self improvement Fh} and \eqref{eq: self improvement F lower estimate} resulting in
    \begin{align*}
        &\phantom{=}\big|R(\gamma_0)\cap \big\{(x,t) \in \Rn\,:\,f(x,t) \leq C_\iota \lambda\big\}\big| \\
        &\geq \Big(r_0 - r_0 (1-h)(1-r) + (r-s_0)\frac{1-r_0}{1-s_0}\Big)|R(\gamma_0)|\\
        &=\bigg(1 - \Big(\frac{1-r_0}{1-s_0} + r_0(1-h)\Big)(1-r)\bigg) |R(\gamma_0)| \\
        &=\Big(1-\big(r_0 +h(1-r_0)\big)(1-r)\Big)|R(\gamma_0)|.
    \end{align*}
    The above can be equivalently expressed using the complement by
    \begin{align}
        \big|R(\gamma_0)\cap \big\{(x,t) \in \Rn\,:\,f(x,t) > C_\iota \lambda\big\}\big| \leq  \big(r_0 +h(1-r_0)\big)(1-r)|R(\gamma_0)|. \label{eq: self improvement median estimate}
    \end{align}
    
    It holds that the coefficient of $1-r$ in \eqref{eq: self improvement median estimate} has a strict upper bound
    \begin{align*}
        r_0 + h(1-r_0) &= r_0 + (1-r_0)\Big(1-\frac{r_0-s_0}{1-s_0}\Big) \\
        &< r_0 + (1-r_0)\big(1-(r_0-s_0)\big) \\
        &= 1- (1-r_0)(r_0-s_0) \\
        &\leq 1- \rho (1-r_0) =c,
    \end{align*}
    where $c = c(\rho,r_0) \in (0,1)$. Define $r' \in (r,1)$ by
    \begin{align*}
        1-r' = c(1-r),
    \end{align*}
    and combine the above with the median estimate \eqref{eq: self improvement median estimate}, it follows that
    \begin{align*}
       \big|R(\gamma_0)\cap \big\{(x,t) \in \Rn\,:\,f(x,t) >C_\iota  \lambda \big\}\big| < (1-r')|R(\gamma_0)|,
    \end{align*}
    and by Lemma \ref{lem: median basics}\ref{item: median basics inf} we have 
    \begin{align*}
        M_{r'}\big(f,R(\gamma_0)\big) \leq C_\iota \lambda =C_\iota C_1 M_{s_0}\big(f,R^{\sigma\Phi}(\gamma_0)\big).
    \end{align*}
    To conclude the proof, we fix $C_\iota = \max\big\{ c^{-1/\mu}, C_{\textnormal{d}}^{H+1}\big\}$.
\end{proof}

The penultimate step is to iterate Lemma \ref{lem: reverse median self improvement}, which allows us to generate sequences of reverse median inequalities. Then, Theorem \ref{theo: omni} follows by extending the sequential reverse median inequalities to continous ranges.
\begin{lemma} \label{lem: reverse median iteration}
    Let $0<s_0<r_0<1$ and $|\theta|>1$ with $0<\rho\leq r_0-s_0<1$ and $\sigma = \textnormal{sgn}(\theta)$. Suppose there exists for a nonnegative and measurable $f$ a constant $C_0>0$ such that
    \begin{align}
        M_{r_0}\big(f,R(\gamma_0)\big) \leq C_0 M_{s_0}\big(f,R^{\theta}(\gamma_0)\big) \label{eq: reverse median iteration initial}
    \end{align}
    for every parabolic rectangle $R(\gamma_0)\subseteq\Rn$ with any $0 \leq \gamma_0 \leq 1/2$. Then, there exist constants $\alpha = \alpha(n,p,|\theta|,\rho,r_0,C_0) >0$, $C = C(n,p,|\theta|,\rho,r_0,C_0)$ and $c = c(\rho,r_0)>0$ and a sequence $\{r_i\}_{\in \N}$, $0<r_i<1$ such that $1-r_i = c(1-r_{i+1})$ with $r_i \rightarrow 1$ and
    \begin{align*}
        M_{r_i}\big(f,R(\gamma_0)\big) \leq \frac{C}{(1-r_i)^\alpha}M_{s_0}\big(f,R^{\sigma \Phi}(\gamma_0)\big).
    \end{align*}
    for every $i\in \N$ and for every parabolic rectangle $R(\gamma_0) \subseteq \Rn$ with any $0 \leq \gamma_0\leq1/2$.
\end{lemma}

\begin{proof}
    Let $0<s_0<r_0<1$ and $|\theta|>1$ with $0<\rho\leq r_0-s_0<1$ and $\sigma = \textnormal{sgn}(\theta)$. Consider the initial assumption \eqref{eq: reverse median iteration initial}. By Proposition \ref{prop: median chain} we can change the translation parameter $\theta$ in \eqref{eq: reverse median iteration initial} into the fixed $\Phi>1$, see Lemma \ref{lem: parameters}. Thus there exists a constant $C_1\geq 1$ such that
    \begin{align}
        M_{r_0}\big(f,R(\gamma_0)\big) \leq C_1 M_{s_0}\big(f,R^{\sigma\Phi}(\gamma_0)\big) \label{eq: reverse median iteration Phi inequality}
    \end{align}
    for every $R(\gamma_0) \in \Rn$ with any $0\leq \gamma_0 \leq 1/2$. Without loss of generality, we may assume 
    \begin{align}
        KC_1^{-\mu} \leq \frac{1}{2}\rho(1-r_0), \label{eq: reverse median iteration base step CK}
    \end{align}
    by increasing $C_1$, if necessary, where $\mu = \mu(n,p,|\theta|,\rho,C_0) >0$ and $K = K(n,p,|\theta|,\rho,C_0)>0$ are constants from Lemma \ref{lem: intermediate space}. This means that $C_1 = C_1(n,p,|\theta|,\rho,r_0,C_0)$.

    Using \eqref{eq: reverse median iteration initial}, \eqref{eq: reverse median iteration Phi inequality} and \eqref{eq: reverse median iteration base step CK} on Lemma \ref{lem: reverse median self improvement}, we obtain constants  $c_1 = c_1(\rho,r_0) \in (0,1)$ and $C_\iota = C_\iota(n,p,|\theta|,\rho,C_0)\geq c_1^{-1/\mu}$ such that
    \begin{align*}
        M_{r'}\big(f,R(\gamma_0)\big) \leq C_\iota C_1 M_{s_0}\big(f,R^{\sigma\Phi}(\gamma_0)\big)
    \end{align*}
    for every parabolic rectangle $R(\gamma_0) \subseteq \Rn$ with any $0 \leq \gamma_0\leq 1/2$, where $r_0<r'<1$ satisfies $1-r' = c_1(1-r_0)$.

    Fix a parabolic rectangle $R(\gamma_0) \subseteq \Rn$ with $0 \leq \gamma_0 \leq1/2$. We inductively generate a sequence $\{r_i\}_{i\in\N}$, $0 < r_i < 1$ such that 
    \begin{align}
        M_{r_i}\big(f,R(\gamma_0)\big) \leq C_\iota^{i}C_1 M_{s_0}\big(f,R^{\sigma\Phi}(\gamma_0)\big), \label{eq: reverse median iteration median induction}
    \end{align}
    where 
    \begin{align}
        K\big(C_\iota^{i}C_0\big)^{-\mu} \leq \frac{1}{2}\rho(1-r_i), \label{eq: reverse median iteration Ciota}
    \end{align}
    and
    \begin{align}
        1- r_{i} =c_1^i(1-r_0) \label{eq: reverse median iteration r induction}
    \end{align}
    for every $i \in \N$. The base case, that is, $i = 0$ is clear as such by \eqref{eq: reverse median iteration initial}, \eqref{eq: reverse median iteration base step CK} and the fact that $1- r_{0} =c_1^0(1-r_0)$.

    For the induction part, fix $i \in \N$ and define $C_1' = C_\iota^iC_1$. Apply Lemma \ref{lem: reverse median self improvement} using \eqref{eq: reverse median iteration initial}, \eqref{eq: reverse median iteration median induction} and \eqref{eq: reverse median iteration Ciota} as the setting. It follows that there exists constants $c' = c'(\rho,r_0)$ and $C_\iota'=C_\iota'(n,p,|\theta|,\rho,C_0) \geq c'^{-1/\mu}$ such that
    \begin{align*}
        M_{r'}\big(f,R(\gamma_0)\big) \leq C_\iota' C_1' M_{s_0}\big(f,R^{\sigma\Phi}(\gamma_0)\big),
    \end{align*}
    where $r_i<r'<1$ satisfies $1-r' = c'(1-r_i)$. However, since the dependencies of $C_\iota$ and $C_\iota'$ are the same and the constants are uniquely constructed in the previous lemmas, we must have $C_\iota'= C_\iota$. The same argument holds for $c_1$ and $c'$, implying $c' =c_1$. Therefore, by \eqref{eq: reverse median iteration r induction} we set
    \begin{align*}
        r_{i+1} = r' = 1 - c_1^{i+1}(1-r_0)
    \end{align*}
    and substituting $C_\iota' = C_\iota$ and $r_{i+1} = r'$ to the inequality above, we obtain
    \begin{align*}
        M_{r_{i+1}}\big(f,R(\gamma_0)\big) \leq C_\iota C_1' M_{s_0}\big(f,R^{\sigma\Phi}(\gamma_0)\big) \leq C_\iota^{i+1} C_1 M_{s_0} \big(f,R^{\sigma\Phi}\gamma_0)\big).
    \end{align*}
    Finally, using \eqref{eq: reverse median iteration Ciota} and the fact that $C_\iota \geq c_1^{-1/\mu}$, we have
    \begin{align*}
        K\big(C_\iota^{i+1}C_0\big)^{-\mu} &\leq C_\iota^{-\mu} \frac{1}{2}\rho(1-r_i) \leq \frac{1}{2}\rho c_1(1-r_i) \leq \frac{1}{2}\rho(1-r_{i+1}),
    \end{align*}
    which concludes the induction.

    From \eqref{eq: reverse median iteration r induction} we solve the index $i \in \N$ with respect to $r_0$ and $r_i$. We get
    \begin{align*}
        i = \log_{c_1} \Big(\frac{1-r_{i}}{1-r_0} \Big),
    \end{align*}
    which substituted into \eqref{eq: reverse median iteration median induction} results in
    \begin{align*}
        \begin{split}
        M_{r_{i}}\big(f,R(\gamma_0)\big) &\leq C_\iota^{i}C_1M_{s_0}\big(f,R^{\sigma\Phi}(\gamma_0)\big)\\
        &= \Big(\frac{1-r_{i}}{1-r_0}\Big)^{\log_{c_1} C_\iota} C_1 M_{s_0}\big(f,R^{\sigma\Phi}(\gamma_0)\big) \\
        &= \frac{C}{(1-r_i)^{\alpha}} M_{s_0}\big(f,R^{\sigma\Phi}(\gamma_0)\big)
        \end{split} 
    \end{align*}
    for every $i\in \N$, where $\alpha = -\log_{c_1} C_\iota >0$, $C = C_1(1-r_0)^{-\log_{c_1} C_\iota}>0$. On the other hand, by \eqref{eq: reverse median iteration r induction} we clearly have $r_i \rightarrow 1$ and $1-r_i = c_1^{-1}(1-r_{i+1}) = c(1-r_{i+1})$ for every every $i\in \N$, where $c = c_1^{-1} >0$, finishing the proof.
\end{proof}

Finally, we prove our second main result, that is Theorem \ref{theo: omni}. The next result is a more precise version Theorem \ref{theo: omni}, which is needed to extend our results to $\textnormal{PBLO}^-(\gamma)$ characterization. The proof of the following theorem uses Lemma \ref{lem: reverse median iteration} to both $f$ and $1/f$, to establish an estimate for both the larger $r$-median and smaller $s$-median. Moreover, the theorem also handles the limiting case of $s_0 = 0$, in which case the dependency of the variable $s$ disappears.

\begin{theorem} \label{theo: general reverse median inequality}
    Let $0\leq s_0<r_0<1$ and $\theta>1$ with $0 < \rho \leq r_0-s_0<1$. Suppose there exists for a nonnegative and measurable $f$ a constant $C_0>0$ such that
    \begin{align}
        M_{r_0}\big(f,R(\gamma_0)\big) \leq C_0 M_{s_0}\big(f,R^{\theta}(\gamma_0)\big) \label{eq: general reverse median inequality initial}
    \end{align}
    for every parabolic rectangle $R(\gamma_0)\subseteq\Rn$ with any $0 \leq \gamma_0 \leq 1/2$. Then, there exists constants $\alpha= \alpha(n,p,d,\theta,\rho,r_0,C_0) >0$, $\beta = \beta(n,p,d,\theta,\rho,s_0,C_0) >0$ and $C = C(n,p,\theta,r_0,s_0,C_0)$ such that if $0<s_0<r_0<1$, then
    \begin{align*}
        M_{r}\big(f,R(\gamma_0)\big) \leq \frac{C}{(1-r)^\alpha s^\beta} M_{s}\big(f,R^{\theta}(\gamma_0)\big) 
    \end{align*}
    for every $0<s<r<1$ and every parabolic rectangle $R(\gamma_0) \subseteq \Rn$ with any $0 \leq \gamma_0 \leq 1/2$, and if $0 = s_0 <r_0 <1$, then 
    \begin{align*}
        M_{r}\big(f,R(\gamma_0)\big) \leq \frac{C}{(1-r)^\alpha} M_{0}\big(f,R^{\theta}(\gamma_0)\big), 
    \end{align*}
    for every $0<r<1$ and every parabolic rectangle $R(\gamma_0) \subseteq \Rn$ with any $0 \leq \gamma_0 \leq 1/2$.
\end{theorem}

\begin{proof}

    Suppose $\theta>1$ and $0\leq s_0<r_0<1$ with $0<\rho\leq r_0-s_0<1$. If $0< s_0<r_0<1$ consider the initial assumption \eqref{eq: general reverse median inequality initial} for Lemma \ref{lem: reverse median iteration}. Thus, there exist constants $\alpha = \alpha(n,p,\theta,\rho,r_0,C_0) >0$, $C = C(n,p,\theta,\rho,r_0,C_0)$ and $c_1 = c_1(\rho,r_0)>0$ and a sequence $\{r_i\}_{\in \N}$, $0<r_i<1$ such that $1-r_i = c_1(1-r_{i+1})$ with $r_i \rightarrow 1$ and
    \begin{align}
        M_{r_i}\big(f,R(\gamma_0)\big) \leq \frac{C_1}{(1-r_i)^\alpha}M_{s_0}\big(f,R^{\Phi}(\gamma_0)\big) \label{eq: general reverse median inequality r sequence}
    \end{align}
    for every $i\in \N$ and for every parabolic rectangle $R(\gamma_0) \subseteq \Rn$ with any $0 \leq \gamma_0\leq 1/2$. We shall later use \eqref{eq: general reverse median inequality r sequence} to prove the first part of the statement.

    If $0=s_0<r_0<1$, consider then $0<\delta\leq r_0/2$ and fix $\rho = r_0/2 \leq r_0 - \delta$. We shall directly prove the second part of the statement. By Lemma \ref{lem: median basics}\ref{item: median basics monotonicity} we may write \eqref{eq: general reverse median inequality initial} as 
    \begin{align*}
        M_{r_0}\big(f,R(\gamma_0)\big) \leq C_0 M_{\delta}\big(f,R^{\theta}(\gamma_0)\big)
    \end{align*}
    for every parabolic rectangle $R(\gamma_0)\subseteq\Rn$ with any $0 \leq \gamma_0 \leq 1/2$. Performing the same steps as for \eqref{eq: general reverse median inequality r sequence}using the above results in
    \begin{align*}
        M_{r_i}\big(f,R(\gamma_0)\big) \leq \frac{C_1}{(1-r_i)^\alpha}M_{\delta}\big(f,R^{\Phi}(\gamma_0)\big),
    \end{align*}
    since the dependencies of $\alpha$ and $C_1$ do not include $s_0$ or $\delta$. Now, the upper semi-continuity of medians by Lemma \ref{lem: median basics}\ref{item: median basics limits} implies
    \begin{align*}
        M_{r_i}\big(f,R(\gamma_0)\big) \leq \limsup_{\delta \rightarrow 0}\frac{C_1}{(1-r_i)^\alpha}M_{\delta}\big(f,R^{\Phi}(\gamma_0)\big) \leq \frac{C_1}{(1-r_i)^\alpha}M_{0}\big(f,R^{\Phi}(\gamma_0)\big) 
    \end{align*}
    for every $i\in \N$ and for every parabolic rectangle $R(\gamma_0) \subseteq \Rn$ with any $0 \leq \gamma_0\leq 1/2$.
    
    Raise both sides of the previous to the power of $1/\alpha$ and apply Lemma \ref{lem: median basics}\ref{item: median basics composition} to obtain
    \begin{align*}
        M_{r_i}\big(f^{\frac{1}{\alpha}},R(\gamma_0)\big) \leq \frac{C_1^{\frac{1}{\alpha}}}{1-r_i}M_{0}\big(f^{\frac{1}{\alpha}},R^{\Phi}(\gamma_0)\big).
    \end{align*}
    Since the sequence $\{r_i\}_{i\in\N}$ is appropriate, that is, $r_i \rightarrow 1$, $1-r_i \leq c_1 (1-r_{i+1})$ and $r_i$ satisfies the above for every $i\in \N$, then $f^{1/\alpha}$ satisfies the median $(1,\Phi)$-condition by Corollary \ref{cor: truncation}. On the other hand, then $f^{1/\alpha}$ also satisfies the median $(1,\theta)$-condition by Corollary \ref{cor: median condition translation}, that is, there exists $C_2 = C_2 (n,p,\theta,r_0,s_0,C_1)>0$ such that
    \begin{align*}
        M_{r}\big(f^{\frac{1}{\alpha}},R(\gamma_0)\big) \leq \frac{C_2}{1-r} M_{0}\big(f^{\frac{1}{\alpha}},R^{\theta}(\gamma_0)\big), 
    \end{align*}
    for every $0<r<1$ and every parabolic rectangle $R(\gamma_0) \subseteq \Rn$ with any $0 \leq \gamma_0\leq 1/2$. Naturally, by Lemma \ref{lem: median basics}\ref{item: median basics composition} we also have
    \begin{align*}
        M_{r}\big(f,R(\gamma_0)\big) \leq \frac{C}{(1-r)^\alpha} M_{0}\big(f,R^{\theta}(\gamma_0)\big), 
    \end{align*}
    where $C = C_2^\alpha>0$, which proves the claim for $0= s_0 <r _0 <1$.

    For the case $0<s_0<r_0<1$ define $s_0' = (2s_0+r_0)/3 $ and $r_0' = (s_0+2r_0)/3$ such that $s_0<s_0'<r_0'<r_0$, and a sequence $\{\Tilde{r}_i\}_{i\in\N}$ by $\Tilde{r}_i = r_i$ for $i\geq 1$ and $\Tilde{r}_0 = r_0'$. It follows from the definition of $\Tilde{r}_i$ that we may define
    \begin{align*}
        c_2 = \frac{1-\Tilde{r}_0}{1-\Tilde{r}_1} = c_1\frac{3- s_0 -2r_0}{3(1-r_0)} = c_1 \Big(1 + \frac{1}{3}\frac{r_0-s_0}{1-r_{0}}\Big) \geq c_1,
    \end{align*}
    and clearly $1-\Tilde{r}_i \leq c_2(1-\Tilde{r}_{i+1})$ for every $i \in \N$. Moreover, $\Tilde{r}_i \rightarrow 1$ since $r_i \rightarrow 1$. Apply Lemma \ref{lem: median basics}\ref{item: median basics monotonicity} to \eqref{eq: general reverse median inequality r sequence} so that
    \begin{align*}
        M_{\Tilde{r}_0}\big(f,R(\gamma_0)\big)\leq M_{r_0}\big(f,R(\gamma_0)\big) &\leq \frac{C_1}{(1-r_0)^\alpha}M_{s_0}\big(f,R^{\Phi}(\gamma_0)\big) \\
        &= \frac{C_1(1-r_0')^\alpha}{(1-r_0)^\alpha(1-r_0')^\alpha}M_{s_0}\big(f,R^{\Phi}(\gamma_0)\big) \\
        &\leq \frac{C_2}{(1-\Tilde{r}_0)^\alpha}M_{s_0'}\big(f,R^{\Phi}(\gamma_0)\big),
    \end{align*}
    where $C_2 = C_1\big((1-r_0')(1-r_0)^{-1}\big)^\alpha \geq C_1$. Thus, by the previous reasoning and by \eqref{eq: general reverse median inequality r sequence} our new sequence $\{\Tilde{r}_i\}_{i\in\N}$ also satisfies
    \begin{align}
        M_{\Tilde{r}_i}\big(f,R(\gamma_0)\big) \leq \frac{C_2}{(1-\Tilde{r}_i)^\alpha}M_{s_0'}\big(f,R^{\Phi}(\gamma_0)\big) \label{eq: general reverse median inequality r sequence 2}
    \end{align}
   for every $i\in \N$ and for every parabolic rectangle $R(\gamma_0) \subseteq \Rn$ with any $0 \leq \gamma_0\leq1/2$.

    Then, let us consider the function $1/f$. By raising \eqref{eq: general reverse median inequality initial} to the power of $-1$ and applying Lemma \ref{lem: median basics}\ref{item: median basics composition decreasing}, we obtain
    \begin{align*}
        M_{1-s_0'}\big(1/f,R^\theta(\gamma_0)\big) \leq C_0 M_{1-r_0}\big(1/f,R(\gamma_0)\big).
    \end{align*}
    Moreover, we substitute $\hat{r}_0 = 1- s_0'$ and $\hat{s}_0 = 1 - r_0$, while observing that $ \hat{s}_0 < \hat{r}_0$. Thus, we can write
    \begin{align}
        M_{\hat{r}_0}\big(1/f,P(\gamma_0)\big) \leq C_0 M_{\hat{s}_0}\big(1/f,P^{-\theta}(\gamma_0)\big), \label{eq: general reverse median inequality initial 1/f}
    \end{align}
    for every parabolic rectangle $P(\gamma_0) \subseteq \Rn$ with any $0\leq \gamma_0 \leq 1/2$ by considering the substitution $P(\gamma_0) = R^\theta(\gamma_0)$ and $P^{-\theta}(\gamma_0) = R(\gamma_0)$. 
    
    Denote $\hat{\rho} = \hat{r}_0-\hat{s}_0 \in (0,1)$. Then, apply Lemma \ref{lem: reverse median iteration} using \eqref{eq: general reverse median inequality initial 1/f} as the setting to obtain constants $\beta = \beta(n,p,\theta,\hat{\rho},\hat{r}_0,C_0) >0$, $C_3 = C_3(n,p,\theta,\hat{\rho},\hat{r}_0,C_0)$ and $c_3 = c_3(\hat{\rho},\hat{r}_0)>0$ and a sequence $\{\hat{r}_i\}_{\in \N}$, $0<\hat{r}_i<1$ such that $1-\hat{r}_i = c_3(1-\hat{r}_{i+1})$ with $\hat{r}_i \rightarrow 1$ and
    \begin{align*}
        M_{\hat{r}_i}\big(1/f,P(\gamma_0)\big) \leq \frac{C_3}{(1-\hat{r}_i)^\beta}M_{\hat{s}_0}\big(1/f,P^{-\Phi}(\gamma_0)\big).
    \end{align*}
    for every $i \in \N$ and for every parabolic rectangle $P(\gamma_0) \subseteq \Rn$ with any $0 \leq \gamma_0 \leq 1/2$. Raise the above to the power of $-1$ and apply Lemma \ref{lem: median basics}\ref{item: median basics composition decreasing} to obtain
    \begin{align*}
        M_{1-\hat{s}_0'}\big(f,P^{-\Phi}(\gamma_0)\big) \leq \frac{C_3}{(1-\hat{r}_i)^\beta}M_{1-\hat{r}_i}\big(f,P(\gamma_0)\big),
    \end{align*}
    where $\hat{s}_0' = (\hat{s}_0+\hat{r}_0)/2 \in (\hat{s}_0,\hat{r}_0)$. We revert our substitutions to obtain a more suitable version of the above by observing
    \begin{align*}
        1-\hat{s}_0' &= 1 - \frac{\hat{s}_0 + \hat{r}_0}{2} = 1 - \frac{1-r_0}{2}- \frac{1-s_0'}{2} \\
        &= \frac{r_0}{2}+ \frac{2s_0 + r_0}{6} = \frac{s_0 + 2r_0}{3} \\
        &= r_0' = \Tilde{r}_0
    \end{align*}
    and setting $\Tilde{s}_i = 1- \hat{r}_i$, $R(\gamma_0) = P^{-\Phi} $ and $R^{\Phi}(\gamma_0) = P(\gamma_0)$, which yields
    \begin{align}
        M_{\Tilde{r}_0}\big(f,R(\gamma_0)\big) \leq \frac{C_3}{\Tilde{s}_i^\beta}M_{\Tilde{s}_i}\big(f,R^{\Phi}(\gamma_0)\big), \label{eq: general reverse median inequality s sequence}
    \end{align}
    for every $i \in \N$ and for every parabolic rectangle $R(\gamma_0) \subseteq \Rn$ with any $0\leq \gamma_0 \leq 1/2$.

    Consider then \eqref{eq: general reverse median inequality r sequence 2} with $\Tilde{s}_0 = s_0'$ substituted and \eqref{eq: general reverse median inequality s sequence} and raise both sides to the power of $1/\alpha$. We get by Lemma \ref{lem: median basics}\ref{item: median basics monotonicity} that
    \begin{align*}
        M_{\Tilde{r}_{i}}\big(f^{\frac{1}{\alpha}},(\gamma_0)\big) &\leq \frac{C_2^{\frac{1}{\alpha}}}{1-r_i} M_{\Tilde{s}_0}\big(f^\frac{1}{\alpha},R^{\Phi}(\gamma_0)\big)
    \end{align*}
 and
    \begin{align*}
        M_{\Tilde{r}_0}\big(f^{\frac{1}{\alpha}},R(\gamma_0)\big) \leq  \frac{C_3^{\frac{1}{\alpha}}}{\Tilde{s}_i^{q-1}} M_{\Tilde{s}_i}\big(f^{\frac{1}{\alpha}},R^{\Phi}(\gamma_0)\big),
    \end{align*}
    for every $i \in \N$ and for every parabolic rectangle $R(\gamma_0) \subseteq \Rn$ with any $0\leq \gamma_0 \leq 1/2$, where $q = \beta/\alpha +1 \geq 1$. Moreover, the sequence $\{\Tilde{r}_i\}_{i\in \N}$ satisfies $1-\Tilde{r_i} \leq c_2 (1-\Tilde{r}_{i+1})$ and $\Tilde{r}_i \rightarrow 1$ for every $i \in \N$, while the sequence $\{\Tilde{s}_i\}_{i\in \N}$ satisfies 
    \begin{align*}
        \Tilde{s}_i = 1-\hat{r}_i = c_3(1-\hat{r}_{i+1}) = c_3\Tilde{s}_{i+1}
    \end{align*}
    and also $\Tilde{s}_i \rightarrow 0$. Thus, the sequences are appropriate for Corollary \ref{cor: truncation}, which implies that $f^{1/\alpha}$ satisfies the median $(q,\Phi)$-condition.
    
    By Corollary \ref{cor: median condition translation} then $f^{1/\alpha}$ satisfies the median $(q,\theta)$-condition, that is there exists a constant $C_4 = C_4(n,p,\theta,r_0,s_0,C_0)>0$ such that 
    \begin{align*}
        M_{r}\big(f^{\frac{1}{\alpha}},R(\gamma_0)\big) \leq \frac{C_4}{(1-r)s^{q-1}}M_s\big(f^\frac{1}{\alpha},R^\theta(\gamma_0)\big)
    \end{align*}
    for every $0<s<r<1$ and for every parabolic rectangle $R(\gamma_0) \subseteq \Rn$ with any $0\leq \gamma_0 \leq 1/2$. Consequently, by Lemma \ref{lem: median basics}\ref{item: median basics monotonicity} we also have then
    \begin{align*}
        M_{r}\big(f,R(\gamma_0)\big) \leq \frac{C}{(1-r)^\alpha s^\beta}M_s\big(f,R^\theta(\gamma_0)\big),
    \end{align*}
    where $C = C_4^\alpha >0$, finishing the proof.
\end{proof}

\section{Parabolic $A_\infty$, BMO and BLO characterizations} \label{sec: BMO characterization}

In this final section, we finish proving Theorem \ref{theo: main Aq}, by considering the case of $A_\infty^+(\gamma)$, while we also prove Theorem \ref{theo: main BMO} and Theorem \ref{theo: main BLO}, that is, the $\textnormal{PBMO}^-(\gamma)$ and $\textnormal{PBLO}^-(\gamma)$ characterizations via the parabolic reverse median inequality. All of these results follow from Theorem \ref{theo: general reverse median inequality}.

We start with proving Theorem \ref{theo: main Aq} for the case of $A_\infty^+(\gamma)$. For the definition of the median $(\infty,\theta)$-condition, see Definition \ref{def: median condition Ainfty}.

\begin{theorem} \label{theo: Ainfty characterization}
    Let $0<\gamma <1$ and $\theta>1$. Then $w \in A_\infty^+(\gamma)$ if and only if $w^{1+\delta}$ satisfies the median $(\infty,\theta)$-condition for some $\delta >0$.
\end{theorem}

\begin{proof}
    Let $0<\gamma <1$ and $\theta>1$. The first direction follows easily. Since $w \in A_\infty^+(\gamma)$, then by the definition there exists $1\leq q<\infty$ such that $w \in A_q^+(\gamma)$. Without loss of generality may also assume $g >1$, since $A_1^+(\gamma) \subseteq A_{1+\varepsilon}^+(\gamma)$ for any $\varepsilon >0$. By Theorem \ref{theo: Aq characterization} then there exists some $\delta>0$ such that $w^{1+\delta}$ satisfies the median $(q,\theta)$-condition. Fix $0<s_0<1$ and by the median $(q,\theta)$-condition there exists a constant $C_0>0$ such that
    \begin{align*}
        M_r\big(w^{1+\delta},R(\gamma_0)\big) \leq \frac{C_0}{(1-r)s_0^{q-1}}M_{s_0}\big(w^{1+\delta},R^\theta(\gamma_0)\big)  =\frac{C}{1-r}M_{s_0}\big(w^{1+\delta},R^\theta(\gamma_0)\big)
    \end{align*}
    for every $s_0<r<1$ and for every parabolic rectangle $R(\gamma_0) \subseteq \Rn$ with any $0\leq \gamma_0\leq1/2$, where $C = C_0 s_0^{1-q}>0$. This proves that $w^{1+\delta}$ satisfies the median $(\infty,\theta)$-condition.

    For the second direction, suppose $w^{1+\delta}$ satisfies the median $(\infty,\theta)$-condition for some $\delta >0$. By Definition \ref{def: median condition Ainfty} there exists $0<s_0<1$ and a constant $C_1>0$ such that 
    \begin{align}
         M_{r}\big(w^{1+\delta},R(\gamma_0)\big) \leq \frac{C_1}{1-r} M_{s_0}\big(w^{1+\delta},R^\theta(\gamma_0)\big) \label{eq: Ainfty characterization r}
    \end{align}
    for every $0<s_0<r<1$ and every parabolic rectangle $R(\gamma_0) \subseteq \Rn$ with any $0 \leq \gamma_0\leq 1/2$. In particular, by fixing $0<s_0<r_0<1$ we obtain 
    \begin{align}
         M_{r_0}\big(w^{1+\delta},R(\gamma_0)\big) \leq \frac{C_1}{1-r_0} M_{s_0}\big(w^{1+\delta},R^\theta(\gamma_0)\big) = C_0 M_{s_0}\big(w^{1+\delta},R^\theta(\gamma_0)\big), \label{eq: Ainfty characterization reverse median inequality}
    \end{align}
    where $C_0 =C_1(1-r_0)^{-1}$. On the other hand, applying \eqref{eq: Ainfty characterization reverse median inequality} on Theorem \ref{theo: general reverse median inequality} gives us constants $\alpha,\beta,C_2 >0$ such that
    \begin{align}
         M_{r}\big(w^{1+\delta},R(\gamma_0)\big) \leq \frac{C_2}{(1-r)^\alpha s^\beta} M_{s}\big(w^{1+\delta},R^\theta(\gamma_0)\big) \label{eq: Ainfty characterization s}
    \end{align}
    for every $0<s<r<1$ and every parabolic rectangle $R(\gamma_0) \subseteq \Rn$ with any $0 \leq \gamma_0\leq 1/2$.

    Define sequences $\{r_i\}_{i\in\N}$, $r_i = 1 - 2^{-i}(1-r_0)$ and $\{s_i\}_{i\in \N}$, $s_i = 2^{-i}s_0$. It  follows that $r_i \rightarrow1$ and $s_i \rightarrow 0$, while by \eqref{eq: Ainfty characterization r}
    we have
    \begin{align}
        M_{r_i}\big(w^{1+\delta},R(\gamma_0)\big) \leq \frac{C_1}{1-r_i} M_{s_0}\big(w^{1+\delta},R^\theta(\gamma_0)\big)
    \end{align}
    and by \eqref{eq: Ainfty characterization s} we have 
    \begin{align*}
        M_{r_0}\big(w^{1+\delta},R(\gamma_0)\big) \leq \frac{C_2}{(1-r_0)^\alpha s_i^\beta} M_{s_i}\big(w^{1+\delta},R^\theta(\gamma_0)\big) = \frac{C_3}{s_i^{q-1}} M_{s_i}\big(w^{1+\delta},R^\theta(\gamma_0)\big),
    \end{align*}
    for every $i \in \N$ and every parabolic rectangle $R(\gamma_0) \subseteq \Rn$ with any $0\leq \gamma_0 \leq 1/2$, where $C_3 = C_2(1-r_0)^{-\alpha}<0$ and $q = \beta +1 > 1$. By Corollary \ref{cor: truncation} then $w^{1+\delta}$ satisfies the median $(q,\theta)$-condition. On the other hand, by Theorem \ref{theo: Aq characterization} then $w \in A_q^+(\gamma) \subseteq A_\infty^+(\gamma)$, finishing the proof.
\end{proof}

We finish our work by showing that the $\textnormal{PBMO}^-(\gamma)$ and $\textnormal{PBLO}^-(\gamma)$ characterizations of Theorem \ref{theo: main BMO} and Theorem \ref{theo: main BLO} also follow from Theorem \ref{theo: general reverse median inequality}. We use the Coifman--Rochberg -type characterization results in our proof, see Proposition \ref{prop: BMO coifman}. 

\begin{theorem} \label{theo: PBMO characterization}
    Suppose $f$ is nonnegative and measurable, $0<s_0<r_0<1$, $0<\gamma<1$ and $\theta>1$. Then, $\ln f \in \textnormal{PBMO}^-(\gamma)$ if and only if there exists a constant $C_0>0$ such that
    \begin{align}
        M_{r_0}\big(f,R(\gamma_0)\big) \leq C_0 M_{s_0}\big(f,R^{\theta}(\gamma_0)\big) \label{eq: PBMO characterization initial}
    \end{align}
    for every parabolic rectangle $R(\gamma_0)\subseteq\Rn$ with $0 \leq \gamma_0 \leq 1/2$. Moreover, $\ln f \in \textnormal{PBLO}^-(\gamma)$ if and only if \eqref{eq: PBMO characterization initial} holds for $s_0 = 0$.
\end{theorem}

\begin{proof}
    Let $0< s_0<r_0<1$ and $\theta>1$. The first direction is easy. If $\ln f \in \textnormal{PBMO}^-(\gamma)$ for $0<\gamma<1$, then by Proposition \ref{prop: BMO coifman} there exists $\lambda >0$  such that $f^{1/\lambda} \in A_q^+(\gamma)$ for $1<q<\infty$. Then, by Proposition \ref{prop: Aq => median condition} the function $f^{1/\lambda}$ satisfies the median $(q,\theta)$-condition. Now by Definition \ref{def: median condition}, there exists a constant $C>0$ such that
    \begin{align*}
        M_{r_0}\big(f^{1/\lambda},R(\gamma_0)\big) \leq \frac{C}{(1-r_0)s_0^{q-1}}M_{s_0}\big(f^{1/\lambda},R^\theta(\gamma_0)\big),
    \end{align*}
    which by Lemma \ref{lem: median basics}\ref{item: median basics composition} is equivalent with
    \begin{align*}
        M_{r_0}\big(f,R(\gamma_0)\big) \leq \bigg(\frac{C}{(1-r_0)s_0^{q-1}}\bigg)^\lambda M_{s_0}\big(f,R^\theta(\gamma_0)\big) = C_0 M_{s_0}\big(f,R^\theta(\gamma_0)\big),
    \end{align*}
    for every parabolic rectangle $R(\gamma_0) \subseteq \Rn$ with any $0 \leq \gamma_0 \leq 1/2$, where the constant $C_0 = \big(C(1-r_0)^{-1}s_0^{1-q}\big)^\lambda>0$. This proves \eqref{eq: PBMO characterization initial} in the case of $\textnormal{PBMO}^-(\gamma)$.

    If $\ln f \in \textnormal{PBLO}^-(\gamma)$, then the same argument leads to
    \begin{align*}
        M_{r_0}\big(f,R(\gamma_0)\big) \leq  C_0 M_{0}\big(f,R^\theta(\gamma_0)\big)
    \end{align*}
    for every parabolic rectangle $R(\gamma_0) \subseteq \Rn$ with any $0 \leq \gamma_0 \leq 1/2$, where the constant $C_0 = \big(C(1-r_0)^{-1}\big)^\lambda>0$. This proves \eqref{eq: PBMO characterization initial} in the case of $\textnormal{PBLO}^-(\gamma)$ and finishes the first direction.

    For the second direction, let us study the $\textnormal{PBMO}^-(\gamma)$ case first. Suppose $f$ satisfies \eqref{eq: PBMO characterization initial} for $0< s_0<r_0<1$ and $\theta>1$. Now, by Theorem \ref{theo: general reverse median inequality} there exists constants $C_1,\alpha,\beta>0$ such that
    \begin{align*}
        M_{r}\big(f,R(\gamma_0)\big) \leq \frac{C_1}{(1-r)^\alpha s^\beta} M_{s}\big(f,R^{\theta}(\gamma_0)\big) 
    \end{align*}
    for every $0<s<r<1$ and every parabolic rectangle $R(\gamma_0) \subseteq \Rn$ with any $0 \leq \gamma_0 \leq 1/2$. By Lemma \ref{lem: median basics}\ref{item: median basics composition} we can raise both sides to the power of $1/\alpha$ to obtain 
    \begin{align*}
        M_{r}\big(f^{\frac{1}{\alpha}},R(\gamma_0)\big) \leq \frac{C_2}{(1-r) s^{q-1}} M_{s}\big(f^{\frac{1}{\alpha}},R^{\theta}(\gamma_0)\big),
    \end{align*}
    where $C_2 = C_1^{1/\alpha}$ and $q = \beta/\alpha +1$. Now, $f^{1/\alpha}$ satisfies the median $(q,\theta)$-condition by Definition \ref{def: median condition}, which by Theorem \ref{theo: Aq characterization} implies that $f^{1/\alpha-\varepsilon} \in A_q^+(\gamma)$ for some $0<\varepsilon < 1/\alpha$. By Proposition \ref{prop: BMO coifman} then $\ln f^{1/\alpha- \varepsilon} \in \textnormal{PBMO}^-(\gamma)$, which also means that $\ln f \in \textnormal{PBMO}^-(\gamma)$, since $\textnormal{PBMO}^-(\gamma)$ is closed under positive constant multipliers.

    If $f$ satisfies \eqref{eq: PBMO characterization initial} with $0=s_0<r_0<1$, then the same argument yields with Theorem \ref{theo: general reverse median inequality}
    \begin{align*}
        M_{r}\big(f^{\frac{1}{\alpha}},R(\gamma_0)\big) \leq \frac{C_2}{1-r} M_{0}\big(f^{\frac{1}{\alpha}},R^{\theta}(\gamma_0)\big),
    \end{align*}
    for every $0<r<1$ and every parabolic rectangle $R(\gamma_0) \subseteq \Rn$ with any $0 \leq \gamma_0 \leq 1/2$, where $C_2 = C_1^{1/\alpha}$. Similarly, $f^{1/\alpha}$ now satisfies the median $(1,\theta)$-condition by Definition \ref{def: median condition A1}, which by Theorem \ref{theo: Aq characterization} implies that $f^{1/\alpha-\varepsilon} \in A_1^+(\gamma)$. By Proposition \ref{prop: BMO coifman} then $\ln f^{1/\alpha- \varepsilon} \in \textnormal{PBLO}^-(\gamma)$, which also means that $\ln f \in \textnormal{PBLO}^-(\gamma)$, since $\textnormal{PBLO}^-(\gamma)$ is  closed under positive constant multipliers, finishing the proof.
\end{proof}

\bibliographystyle{abbrv}

\bibliography{references}

\end{document}